\documentclass[12pt,oneside,reqno]{amsart}
\usepackage{graphicx}
\usepackage{indentfirst,csquotes}

\usepackage[margin=3cm]{geometry} % 3cm from edge to edge of the whole text
\usepackage{amssymb,amsthm,amsmath}
\usepackage{xcolor,paralist,hyperref,%titlesec
fancyhdr,etoolbox}
\usepackage{hyperref}

\newtheorem{theorem}{Theorem}[section] %all theorem, proposition, corollary, ect. environments are labled by sections
\newtheorem{thmx}{Theorem}
\newtheorem{lemma}[theorem]{Lemma}
\newtheorem{proposition}[theorem]{Proposition}
\newtheorem{corollary}[theorem]{Corollary}

\theoremstyle{definition} % makes text in roman
\newtheorem{example}[theorem]{Example}
\newtheorem{definition}[theorem]{Definition}

\numberwithin{equation}{section} % numbers equations by section

\hypersetup{ colorlinks=true, linkcolor=black, filecolor=black, urlcolor=black }

\usepackage{mathrsfs}
\usepackage{mathtools}
\usepackage{mathdots}
\usepackage{stmaryrd}
\usepackage[all,cmtip]{xy}
\usepackage{stackengine} % stacks text above each other
\newcommand{\Mod}[1]{\ (\mathrm{mod}\ #1)}
\usepackage{stackengine} %stackanchor

\usepackage{array}
\usepackage{xcolor,paralist,hyperref}

\usepackage{float} % here for H placement parameter (forced here float placement, used for tables)

\newtheorem{question}[theorem]{Question}

\newtheorem{remark}[theorem]{Remark}

\def\Z{\operatorname{\mathbb{Z}}}
\def\Q{\operatorname{\mathbb{Q}}}

\def\fpt{\operatorname{fpt}}

\begin{document}
\title{Bounds for the $F$-pure Threshold of Cogenerated Determinantal Rings} %%%%%%%%%%%%
\author{Justin Fong}
\address{Department of Mathematics \\ University of San Francisco \\ San Francisco \\ CA \\ USA}
\email{fong9@usfca.edu}

\let\thefootnote\relax

%%%%%%%%%%%%%%%%%%%%%%%%%%%%%%%%%%%%%%%%%%%%%%%
\begin{abstract}
    We give explicit bounds for the $F$-pure threshold of the homogeneous maximal ideal of determinantal rings determined by cogenerated ideals for generic, antisymmetric, and symmetric matrices of indeterminates. We also obtain new formulas for the $a$-invariant of these determinantal rings, which is a crucial step in obtaining the bounds. This is made possible through the underlying combinatorial structure of these rings as algebras with straightening laws on posets or dosets, hence the formulas for the $a$-invariant, and the bounds of the $F$-pure threshold, are in terms of combinatorial data. 
\end{abstract} 
%%%%%%%%%%%%%%%%%%%%%%%%%%%%%%%%%%%%%%%%%%%%%%%

\maketitle
\tableofcontents

\section{Introduction}
The $F$-pure threshold is a numerical invariant associated to rings in positive characteristic, and is a fundamental tool used to study singularities via the Frobenius map. It was first introduced in \cite{MR2097584} as the positive characteristic analogue of the \emph{log-canonical threshold} in characteristic zero, a numerical invariant that measures how severe a singularity is on a variety. The $F$-pure threshold is defined as follows: Let $S=\Bbbk[x_1,\dots,x_n]$ be a polynomial ring over an $F$-finite field $\Bbbk$ of characteristic $p>0$ with homogeneous maximal   ideal $\mathfrak{m}_S=(x_1,\dots,x_n)$, and $I$ be a homogeneous ideal such that $R=S/I$ is an $F$-pure domain. For any ideal $J$ define its $p^e$-th bracket power $J^{[p^e]}=(j^{p^e}: j\in J)$. Given a homogeneous ideal $\mathfrak{a}$ of $R$ with preimage $J$ in $S$, for each integer $e\ge1$, define 
\[\nu_e(\mathfrak{a}) := \max\left\{r\in\Z_{\ge0} : J^r(I^{[p^e]}:_SI)\nsubseteq \mathfrak{m}_S^{[p^e]} \right\}.\]

\begin{definition}
The \emph{$F$-pure threshold} of $\mathfrak{a}\subset R$ is defined as the limit
\[\fpt(\mathfrak{a}):=\lim_{e\to\infty}\frac{\nu_e(\mathfrak{a})}{p^e}.\] 
When $\mathfrak{a}=\mathfrak{m}$ is the homogeneous (or irrelevant) maximal  ideal of $R$, we simply call $\fpt(\mathfrak{m})$ the \emph{$F$-pure threshold of $R$}.
\end{definition}

Calculations of the $F$-pure threshold for several examples of rings and ideals exist in the literature, however this invariant remains difficult to compute. In this paper, we are interested in bounding the $F$-pure threshold for a special class of graded rings determined by determinantal ideals cogenerated by an element. 

We introduce the general notion of an ideal cogenerated by a subset of a poset. Let $\Pi$ be a poset with partial order $\ge$, and let $\Sigma\subseteq\Pi$ be a subset. The \emph{ideal cogenerated by $\Sigma$} in $\Pi$ is defined as the poset ideal
\begin{equation}\label{equ: cogenerated ideal}
    \{\xi\in\Pi\mid\xi\not\ge\sigma\ \text{for every $\sigma\in\Sigma$}\}.
\end{equation}
See \cite{MR986492}. When $|\Sigma|=1$, where $|\cdot|$ denotes the cardinality of a set, (\ref{equ: cogenerated ideal}) is called a \emph{one-cogenerated ideal}. An interesting example of a ring determined by a one-cogenerated ideal is a \emph{Schubert cycle} (see \cite{MR986492}). The $F$-pure threshold for Schubert cycles have been computed in \cite{MR4967075}. We apply the same ideas of that paper to obtain explicit bounds for determinantal rings determined by one-cogenerated ideals.

We briefly introduce the determinantal rings that are of interest to this paper. Consider the three cases: \textbf{(G)} $X$ is a generic matrix, $\Pi$ is the set of all minors of $X$, and $\sigma$ is a minor; \textbf{(A)} $X$ is antisymmetric, $\Pi$ is the set of all Pfaffians of $X$, and $\sigma$ is a Pfaffian; \textbf{(S)} $X$ is symmetric, $\Pi$ is the set of all doset minors of $X$, and $\sigma$ is the set of row indices of a doset minor. Let $\Bbbk$ be a field, and $\Bbbk[X]$ be the polynomial ring whose variables are the entries of $X$. When $\Sigma=\{\sigma\}$, the set (\ref{equ: cogenerated ideal}) generates an ideal $I(X;\sigma)$ in $\Bbbk[X]$ called the \emph{determinantal ideal cogenerated by $\sigma$}. In this paper, we call the quotient ring $\Bbbk[X]/I(X;\sigma)$, denoted by $R(X;\sigma)$, the \emph{cogenerated determinantal ring} associated to $\sigma$. A more detailed definition of $R(X;\sigma)$ for each case of $X$ is given in Section \ref{sec: cogenerated det rings}.  

A crucial step in determining the bounds for the $F$-pure threshold of the rings $R(X;\sigma)$ is the calculation of their $a$-invariant. Closed formulas for the $a$-invariant of $R(X;\sigma)$ were obtained in \cite{MR1369695} for the generic case, and in \cite{MR1902527} for the antisymmetric case. In our work, we give alternative formulas of the $a$-invariant for both of these cases using the structure of $R(X;\sigma)$ as a graded algebra with straightening laws via the principal chain of the ring's underlying poset. We also obtain a closed formula for the $a$-invariant of $R(X;\sigma)$ when $X$ is symmetric, a result that has not appeared in the literature before. This is achieved using the ideas in \cite{MR1255876}, along with the fact that $R(X;\sigma)$ is a graded graded algebra with straightening laws on a doset. Our results are summarized as follows. 

\begin{thmx}[Corollaries \ref{cor: generic determinant a-invariant chain formula}, \ref{cor: (A) a-invariant pfaffian}, \ref{cor: a-invariant, symmetric cogenerated}]\label{thm: summarized a-invariants}
    Let $R=R(X;\sigma)$ be the cogenerated determinantal ring. The $a$-invariant $a(R)$ of $R$ for each of the three types of matrices $X$ are as follows:
    \begin{enumerate}
        \item [\textbf{(G)}] Let $\sigma=[a_1,\dots,a_r|b_1,\dots,b_r]$ be a minor of an $m\times n$ generic matrix $X$ and let $\sigma=
        [\beta_0,\dots,\beta_s|\beta_0^*,\dots,\beta_t^*]$ be its decomposition into blocks of consecutive integers. Then 
        \[a(R)=-\sum_{j=1}^\gamma f_\sigma(j).\]

        \item [\textbf{(A)}] Let $\sigma=[a_1,\dots,a_{2t}]$ be a Pfaffian of an $n\times n$ antisymmetric matrix $X$ and let $\sigma=
        [\beta_0,\dots,\beta_s]$ be its decomposition into blocks of consecutive integers. Then 
        \[a(R)=-\sum_{j=1}^\kappa f_\sigma(j).\]

        \item [\textbf{(S)}] Let $\sigma=\{a_1,\dots,a_t\}$, where $1\le a_1<\cdots<a_t\le n$, be the set of row indices of a doset minor of an $n\times n$ symmetric matrix $X$. Then 
        \[a(R) = \binom{t}{2} - \sum_{i=1}^t\max\left\{\left\lfloor\frac{n-a_m}{2}\right\rfloor+m\ \middle|\ i\le m\le t\right\}.\]
    \end{enumerate}
\end{thmx}

It is a well known fact for general standard graded rings $R$ that the value $-a(R)$, where $a(R)$ is the $a$-invariant of $R$, is an upper bound for $\fpt(\mathfrak{m})$ of $R$ \cite[Theorem 4.3]{MR3778235}. In this article, we provide a tighter upper bound, as well as a lower bound, for the $F$-pure threshold $\fpt(\mathfrak{m})$ of the cogenerated determinantal ring $R(X;\sigma)$ in the case when $X$ is a generic matrix or an antisymmetric matrix. We also use these bounds to obtain exact values for $\fpt(\mathfrak{m})$ in some examples. When $X$ is symmetric, in a particular case, we obtain an exact formula for the $F$-pure threshold of $R(X;\sigma)$, generalizing the result in \cite{MR5035170}. Our main results are summarized as follows. 

\begin{thmx}[Theorems \ref{thm: (G) bounds for fpt}, \ref{thm: (A) bounds for fpt}, \& Proposition \ref{prop: (S) fpt single block}]\label{thm: summary of fpt results}
    Suppose the underlying field $\Bbbk$ of $R=R(X;\sigma)$ is $F$-finite of characteristic $p>0$, and let $\mathfrak{m}$ be the homogeneous maximal ideal of $R$. The $F$-pure threshold of $R$ for each of the three types of matrices $X$ is bounded as follows: 
    \begin{enumerate}
        \item [\textbf{(G)}] 
        \[r\gamma' \le \fpt(\mathfrak{m}) \le r\gamma-\sum_{j=1}^{\gamma-\gamma'}f_\delta(j;\mathbf{x},\mathbf{y},k).\]

        \item [\textbf{(A)}] 
        \[t\kappa'\le\fpt(\mathfrak{m})\le t\kappa-\sum_{j=1}^{\kappa-\kappa'}f_\pi(j;\mathbf{z}).\]

        \item [\textbf{(S)}] Let $\sigma=\{a_1,\dots,a_t\}$ be a consecutive sequence of row indices. Then
        \[\fpt(\mathfrak{m}) =
        \begin{cases}
            \binom{t+1}{2} & \text{if $a_t=n$,} \\
            \frac{t(n-a_t+t)}{2} & \text{if $a_t<n$.}
        \end{cases}\]
    \end{enumerate}
\end{thmx}

This article is organized as follows. Section \ref{sec: preliminaries} contains preliminary results, while Section \ref{sec: cogenerated det rings} records the notations and conventions of $R(X;\sigma)$ for each of the three types of matrices $X$ we are interested in. In Section \ref{sec: the a-invariant} we prove each $a$-invariant formula stated in Theorem \ref{thm: summarized a-invariants} using the combinatorial structure of the rings $R(X;\sigma)$ via the principal chain of the ring's underlying poset or doset. We give an algorithmic construction of the principal chain in each of the three cases of $R(X;\sigma)$, which leads to an inductive proof of their $a$-invariant formulas. In Section \ref{sec: the graded canonical module} we use the $a$-invariant formulas from Section \ref{sec: the a-invariant} to determine the graded canonical module of $R(X;\sigma)$ for both the generic and antisymmetric cases, an important step needed to deduced the bounds of the $F$-pure threshold. Finally, in Section \ref{sec: the F-pure threshold} we prove Theorem \ref{thm: summary of fpt results}, and calculate the $F$-pure threshold in special cases. The paper ends with some open questions. 

%%%%%%%%%%%%%%%%%%%%%%%%%%%%%%%%%%%%%%%%%%%%%%%%%%%%%%%%%%%%%%%%%%%%%%%%
\subsection*{Acknowledgments}
The author would like to thank Mitsuhiro Miyazaki for sharing ideas and providing guidance on the generic matrix case, which inspired the author to extend the problem to the antisymmetric case. The author found experiments with \texttt{Macaulay2} \cite{M2} helpful in formulating and verifying the statements of this paper. The author also used the AI model Claude Sonnet 5.5 by Anthropic to help conceive formulas, refine mathematical statements, provide proof assistance, grammar correction, and literature searches. This article is hand-typed, and all mathematical ideas and effort is the author's own. The author takes full responsibility for the contents of this paper. 

%%%%%%%%%%%%%%%%%%%%%%%%%%%%%%%%%%%%%%%%%%%%%%%%%%%%%%%%%%%%%%%%%%%%%%%%
\section{Preliminaries}\label{sec: preliminaries}
Let $R$ be a positively graded Noetherian normal domain and $S$ denote the set of nonzero homogeneous elements of $R$. Then $S^{-1}R$ is a $\Z$-graded ring. Let $I$ be a graded fractional ideal in $S^{-1}R$. Then $I$ is said to be \emph{divisorial} if $I=R:_{S^{-1}R}(R:_{S^{-1}R} I)$, i.e., $I$ is reflexive as an $R$-module. The set of divisorial ideals of $R$, denoted $\mathrm{div}(R)$, form a group by the operation $I\cdot J=R:_{S^{-1}R}(R:_{S^{-1}R} IJ)$. For $n\in\Z$ we denote $I^{(n)}$ as the $n$-th power of $I$ in $\mathrm{div}(R)$. If $I\subsetneq R$ and $n>0$, then $I^{(n)}$ is the $n$-th symbolic power of $I$. Moreover, if $R$ is Cohen-Macaulay and $R_0$ is a field, then the graded canonical module $\omega$ can be realized as a graded fractional ideal of $R$. Since $\omega$ is reflexive, $\omega$ is divisorial. We call $\omega^{(-1)}$ the \emph{anticanonical ideal}. 

The main theorem we use to bound the $F$-pure threshold of the rings studied in this paper is the following. 

\begin{theorem}\cite[Theorem 4.1]{MR3719471}\label{thm: fpt as limit}
    Let $S$ be an $n$-dimensional standard graded polynomial ring over an $F$-finite field $\Bbbk$ of characteristic $p>0$. Let $I$ be a homogeneous ideal such that $R=S/I$ is an $F$-pure normal domain, and let $\omega$ be the graded canonical module of $R$. For each integer $e\ge1$, suppose $\omega^{(1-p^e)}$ is generated in degrees $-d_1^{(e)}<\cdots<-d_{r_e}^{(e)}$. Then $\nu_e(\mathfrak{m})\in\{d_1^{(e)},\dots,d_{r_e}^{(e)}\}$.
\end{theorem}

The following statement verifies that the determinantal ring $R(X;\sigma)$, for each of the three types of matrices $X$, is strongly $F$-regular in positive characteristic, hence is $F$-pure as well. Thus, the $F$-pure threshold is defined for these rings. 

\begin{proposition}
    Let $X$ be either a generic matrix, an antisymmetric matrix, or a symmetric matrix of indeterminates and $\sigma$ be a minor, a Pfaﬃan, or the set of row indices of a doset minor, respectively. Suppose the underlying field $\Bbbk$ is $F$-finite of characteristic $p>0$. The ring $R(X;\sigma)$ is strongly $F$-regular.
\end{proposition}

\begin{proof}
    This follows from the fact that an open affine subvariety of a globally $F$-regular variety is itself strongly $F$-regular. In each of the three cases, we confirm that $R(X;\sigma)$ is the coordinate ring of an open affine subvariety of a projective variety. 
    \begin{enumerate}
        \item [\textbf{(G)}] For the generic case, by \cite[Theorem 5.5]{MR986492}, $R(X;\sigma)$ is the coordinate ring of an affine patch of a Schubert variety inside the classical Grassmannian.
    
        \item [\textbf{(A)}] For the antisymmetric  case, by \cite[Proposition 3.2.1]{MR2610290}, $R(X;\sigma)$ is the coordinate ring of an affine patch of a Schubert variety inside the orthogonal Grassmannian. 

        \item [\textbf{(S)}] For the symmetric case, by \cite[Proposition 3.9]{MR2238920}, $R(X;\sigma)$ is the coordinate ring of an affine patch of a Schubert variety inside the symplectic Grassmannian.
    \end{enumerate}
    Since generalized Schubert varieties are globally $F$-regular \cite[Theorem 2.2]{MR2188129}, it follows that $R(X;\sigma)$ is strongly $F$-regular in each case.
\end{proof}

%%%%%%%%%%%%%%%%%%%%%%%%%%%%%%%%%%%%%%%%%%%%%%%%%%%%%%%%%%%%%%%%%%%%%%
\subsection{Algebras with straightening laws}
For the definition and basic facts on \emph{algebras with straightening laws}, or ASL for short, as well as \emph{algebras with straightening laws on a doset}, or DASL for short, we refer to \cite{MR680936}, \cite{MR986492}, and \cite{MR2298637}.

Let $A$ be a graded ASL on a poset $\Pi$ over a ring $B$, $\Omega$ be a poset ideal of $\Pi$, and let $I=A\Omega$. Then $I$ (or $\Omega$) is \emph{straightening-closed} if every standard monomial $\mu$ that appears in the straightening representation of $\xi\nu=\sum_\mu a_\mu\mu$ for incomparable elements $\xi,\nu\in\Omega$ contains at least two factors in $\Omega$.

\begin{proposition}\cite[Proposition 2.7]{MR4967075}\label{prop: intersection of poset ideals - generators}
    Suppose $A$ is a graded ASL on a poset $\Pi$ over a commutative ring $B$. Let $\Omega_1,\dots,\Omega_n$ be straightening-closed poset ideals of $\Pi$, and set $I_i=A\Omega_i$ for $i=1,\dots,n$. For any integers $u_1,\dots,u_n\ge0$, the ideal $I=\bigcap_{i=1}^nI_i^{u_i}$ of $A$ is generated by
    \begin{equation}\label{equ: standard monomial set}
        \big\{\xi_1\xi_2\cdots\xi_u  : \xi_1\le\xi_2\le\dots\le\xi_u,\
        \xi_1,\xi_2,\dots,\xi_{u_i}\in\Omega_i \ \text{for $1\le i\le n$}\big\}
    \end{equation}
    where $u=\max\{u_1,\dots,u_n\}$. In particular, if $A$ is a homogeneous ASL, then $I$ is generated in degree $u$. 
\end{proposition}

\begin{corollary}\label{cor: power distributes over intersection}
    Continue the notations and assumptions of Proposition \ref{prop: intersection of poset ideals - generators}. 
    \begin{enumerate}
        \item [(1)] For any integer $m\ge0$, one has $I^m=\bigcap_{i=1}^nI_i^{mu_i}$.

        \item [(2)] Suppose $d$ and $D$ are the minimal and maximal generating degrees of $I$, respectively. Then the degree of each generator of $I^m$ is bounded between $md$ and $mD$.
    \end{enumerate}
\end{corollary}

\begin{proof}
    \begin{enumerate}
        \item [(1)] Since $I\subseteq I_i^{u_i}$, one has $I^m\subseteq (I_i^{u_i})^m=I_i^{mu_i}$ for each $1\le i\le n$. Taking the intersection then gives $I^m\subseteq\bigcap_{i=1}^nI_i^{mu_i}$. 
    
        To show the reverse containment, observe by Proposition \ref{prop: intersection of poset ideals - generators} that $\bigcap_{i=1}^nI_i^{mu_i}$ is generated by the standard monomials $\xi_1\cdots\xi_{mu}$ satisfying $\xi_1,\dots,\xi_{mu_i}\in\Omega_i$ for $1\le i\le n$. We show $\xi=\xi_1\cdots\xi_{mu}$ belongs to $I^m$. Define
        \[\eta_r = \prod_{k=0}^{u-1}\xi_{km+r}\]
        for $1\le r\le m$. Since $\{km+r\mid 0\le k\le u-1,\ 1\le r\le m\}=\{1,\dots,mu\}$ one has $\xi=\eta_1\cdots\eta_m$, and we just need to show each $\eta_r\in I$. Fix an $i$. For $0\le k\le u_i-1$, one has $km+r\le(u_i-1)m+m=mu_i$, and it follows $\xi_{km+r}\le\xi_{mu_i}\in\Omega_i$, hence $\xi_{km+r}\in\Omega_i$ (since $\Omega_i$ is a poset ideal). Therefore, the first $u_i$ factors of $\eta_r$ belong to $\Omega_i$
        for each $i$, thus $\eta_r\in I$. We conclude $\xi=\eta_1\cdots\eta_m\in I^m$, which proves $\bigcap_{i=1}^nI_i^{mu_i}\subseteq I^m$.

        \item [(2)] Every generator of $I^m$ is of the form $\eta_1\cdots\eta_m$ for some $\eta_1,\dots,\eta_m\in I$. Suppose $\xi=\xi_1\cdots\xi_u$ is a minimal generator of $I$ with smallest degree $d$, where $\xi_1\le\dots\le\xi_u$ and 
        $\xi_1,\dots,\xi_{u_i}\in\Omega_i$ for $1\le i\le n$. Then $\xi^m=\xi^m_1\cdots\xi^m_u$ is a generator of $I^m$, which is a standard monomial and satisfies $\xi_1,\dots,\xi_{mu_i}\in\Omega_i$ for $1\le i\le n$. Since the standard monomials form a $B$-basis for $I^m$, $\xi^m\ne0$, and hence $\xi^m$ is a minimal generator of $I^m$ with smallest degree $md$. Suppose $\eta\in I$ is a generator with maximal degree $D$. Then the largest possible degree of the generator $\eta^m$ of $I^m$ can only be at most $mD$.
    \end{enumerate}
\end{proof}

%%%%%%%%%%%%%%%%%%%%%%%%%%%%%%%%%%%%%%%%%%%%%%%%%%%%%%%%%%%%%%%%%%%%%%%%
\section{Cogenerated determinantal rings}\label{sec: cogenerated det rings}
In this section, we record the notations and conventions used throughout this paper for each instance of $R(X;\sigma)$ when $X$ is a generic matrix, an antisymmetric matrix, and a symmetric matrix of indeterminates. We closely follow the setup established in \cite{MR986492}, \cite{Baetica}, and \cite{MR1287250} for the respective type of $X$ mentioned. 

%%%%%%%%%%%%%%%%%%%%%%%%%%%%%%%%%%%%%%%%%%%%%%%%%%%%%%%%%%%%%%%%%%%%%%%%
\subsection{Generic matrices}
Let $X=(x_{ij})$ be a generic $m\times n$ matrix, and let $\Bbbk[X]=\Bbbk[x_{ij}\mid1\le i\le m,1\le j\le n]$ be the polynomial ring over $\Bbbk$. For $1\le r\le\min\{m,n\}$, and integers $1\le a_1<\cdots<a_r\le m,\ 1\le b_1<\cdots<b_r\le n$, let $\delta=[a_1,\dots,a_r|b_1,\dots,b_r]$ denote the $r$-minor of $X$ with row indices $a_1,\dots,a_r$ and column indices $b_1,\dots,b_r$. Let $\Delta(X)$ be the set of all minors of $X$. Given any two minors $[a_1,\dots,a_u|b_1,\dots,b_u]$ and $[c_1,\dots,c_v|d_1,\dots,d_v]$ from $\Delta(X)$, define the partial order on $\Delta(X)$ as
\begin{align*}
    & [a_1,\dots,a_u|b_1,\dots,b_u] \le [c_1,\dots,c_v|d_1,\dots,d_v] \\
     \Longleftrightarrow &\quad v\le u,\ \text{and}\ a_i\le c_i,\ b_i\le d_i\ \text{for all $1\le i\le v$.}
\end{align*}
For $\delta\in\Delta(X)$, define
\begin{align*}
    I(X;\delta) &:= \{\xi\in\Delta(X)\mid \xi\ngeq\delta\}\Bbbk[X], \\
    R(X;\delta) &:= \Bbbk[X]/I(X;\delta), \\
    \Delta(X;\delta) &:= \{\xi\in\Delta(X)\mid \xi\geq\delta\},
\end{align*}
where $I(X;\delta)$ is the \emph{determinantal ideal cogenerated by $\delta$},
$R(X;\delta)$ is the \emph{cogenerated determinantal ring associated to $\delta$}, and $\Delta(X;\delta)$ is a poset with the same natural order as $\Delta(X)$. The set $\Delta(X)$ is known to be a distributive lattice, hence the subset $\Delta(X;\delta)$ is a distributive lattice as well. When all indeterminates have degree 1, the ring $R(X;\delta)$ is a graded ASL on $\Delta(X;\delta)$. 

$\,$

\noindent\textbf{Blocks and gaps.} Let $\delta=[a_1,\dots,a_r|b_1,\dots,b_r]\in\Delta(X)$. For systematic reason set $a_{r+1}:=m+1$ and $b_{r+1}:=n+1$. We divide $\delta$ into \emph{blocks} and \emph{gaps} as follows: The row indices $[a_1,\dots,a_r]$ decomposes as $[a_1,\dots,a_r]=[\beta_0,\dots,\beta_s]$ where 
\[\beta_i = a_{k(i)+1},\dots,a_{k(i+1)} \enspace\text{for $0\le i\le s$,}\]
is a block of consecutive integers, with $k(0):=0$, $k(s+1):=r$, and $\beta_{s+1}:=\emptyset$. For each $0\le i\le s$, the gap between the blocks $\beta_i$ and $\beta_{i+1}$ is
\[\chi_i=a_{k(i+1)}+1,\dots,a_{k(i+1)+1}-1,\]
which is a sequence of consecutive integers between the last entry of $\beta_i$ and the first entry of $\beta_{i+1}$. One has $\chi_s=\emptyset$ if and only if $a_r=m$. Similarly, the column indices $[b_1,\dots,b_r]$ decomposes as $[b_1,\dots,b_r]=[\beta_0^*,\dots,\beta_t^*]$ where
\[\beta_i^* = b_{k^*(i)+1},\dots,b_{k^*(i+1)} \enspace\text{ for $0\le i\le t$,}\]
with $k^*(0):=0$, $k^*(t+1):=r$, and $\beta^*_{t+1}:=\emptyset$. For each $0\le i\le t$, the gap between the blocks $\beta^*_i$ and $\beta^*_{i+1}$ is
\[\chi^*_i=b_{k^*(i+1)}+1,\dots,b_{k^*(i+1)+1}-1,\]
where $\chi^*_t=\emptyset$ if and only if $b_r=n$. Thus, $\delta$ decomposes as the sequence $\delta=
[\beta_0,\dots,\beta_s|\beta_0^*,\dots,\beta_t^*]$ of blocks of consecutive integers. From now on, let $e_i:=k(i+1)$ and $e^*_i:=k^*(i+1)$ denote the last index of the blocks $\beta_i$ and $\beta^*_i$, respectively. Keep in mind $e_s=r$, $e^*_t=r$. Furthermore, let $w=s$ if $a_r<m$, and $w=s-1$ if $a_r=m$, and let $z=t$ if $b_r<n$, and $z=t-1$ if $b_r=n$. 

$\,$

\noindent\textbf{Minimal primes.} 
If $\Pi$ is an arbitrary poset, and $x,y\in\Pi$, then $y$ is a \emph{cover} of $x$ if $x<y$ and there is no $z\in\Pi$ such that $x<z<y$. An \emph{upper neighbor} $y$ of $x$ is an element of $\Pi$ that covers $x$.

The upper neighbors of $\delta$ in $\Delta(X;\delta)$ are described as follows: For each $1\le i\le w$, the upper neighbor $\zeta_i$ is obtained from $\delta$ by replacing $a_{e_i}$ with $a_{e_i}+1$, and for each $0\le i\le z$, the upper neighbor $\eta_i$ is obtained by replacing $b_{e^*_i}$ with $b_{e^*_i}+1$. In the case $a_r=m$ and $b_r=n$, one has an additional upper neighbor, $\vartheta=[a_1,\dots,a_{r-1}|b_1,\dots,b_{r-1}]$. The minimal primes of the principal ideal $\delta R(X;\delta)$ are
\begin{align*}
    P_i &:= I(X;\zeta_i)/I(X;\delta) \quad\text{for $0\le i\le w$}, \\
    Q_i &:= I(X;\eta_i)/I(X;\delta)  \quad\text{for $0\le i\le z$}, \\
    \mathfrak{P} &:= I(X;\vartheta)/I(X;\delta) \quad\text{when $a_r=m$ and $b_r=n$}.
\end{align*}
Consider the following poset ideal of $\Delta(X;\delta)$: 
\begin{equation}\label{equ: (G) minimal prime poset ideal}
    \Delta(X;\delta)\setminus\Delta(X;\zeta)=\{\xi\in\Delta(X;\delta) \mid\xi\ngeq\zeta\},
\end{equation}
where $\zeta\in\{\zeta_i,\eta_i,\vartheta\}$. The poset ideal (\ref{equ: (G) minimal prime poset ideal}) corresponding to $\zeta_i$, $\eta_i$, and $\vartheta$ are
\begin{align*}
    \Omega_i &:= \{[c_1,\dots,c_u|d_1,\dots,d_u]\in\Delta(X;\delta)\mid c_{e_i}=a_{e_i}\} \enspace\text{for $0\le i\le w$}, \\
    \Omega'_i &:= \{[c_1,\dots,c_u|d_1,\dots,d_u]\in\Delta(X;\delta)\mid d_{e^*_i}=b_{e^*_i}\}, \enspace\text{for $0\le i\le z$}, \\
    \Omega &:= \{[c_1,\dots,c_r|d_1,\dots,d_r]\in\Delta(X;\delta)\mid \text{$c_r=m$ and $d_r=n$}\},
\end{align*}
respectively. One has $P_i=R\Omega_i$ for $0\le i\le w$, $Q_i=R\Omega'_i$ for $0\le i\le z$, and $\mathfrak{P}=R\Omega$ where $R=R(X;\delta)$, i.e., the minimal primes of $\delta R(X;\delta)$ are generated by the poset ideals listed above. By \cite[Lemma 9.1]{MR986492}, each of the poset ideals $\Omega_i,\Omega'_i,\Omega$ are strightening-closed. Further, by \cite[Corollary 9.18]{MR986492}, one has $P_i^{(k)}=P_i^{k}$ for $0\le i\le s$, $Q_i^{(k)}=Q_i^{k}$ for $0\le i\le t$, and $\mathfrak{P}^{(k)}=\mathfrak{P}^{k}$ for all integers $k\ge0$. Since $\delta$ is a nonzero divisor in $R(X;\delta)$, each of the minimal primes are distinct of height one. By \cite[Propositions 5.2, 5.10]{MR986492},
\begin{equation}\label{equ: (G) intersection all min primes}
    \delta R(X;\delta) =
    \begin{cases}
        P_0\cap\cdots\cap P_w\cap Q_0\cap\cdots\cap Q_z & \text{if $a_r<m$ or $b_r<n$}, \\
        P_0\cap\cdots\cap P_w\cap Q_0\cap\cdots\cap Q_z\cap\mathfrak{P} & \text{if $a_r=m$ and $b_r=n$.}
    \end{cases}
\end{equation}

\begin{lemma}\label{lem: generic minimal primes degrees}
    $P_i$ is generated in degrees ranging from $e_i$ to $r$, $Q_i$ is generated in degrees ranging from $e^*_i$ to $r$, and $\mathfrak{P}$ is generated only in degree $r$. 
\end{lemma}

\begin{proof}
    For $P_i$ and $Q_i$, one sees in the descriptions of their generating sets $\Omega_i$ and $\Omega'_i$ that the size (or degree) $u$ of each generator belong in the range $e_i\le u\le r$ and $e^*_i\le u\le r$, respectively. For $P$, it is clear from the description of its generating set $\Omega$ that each generator has degree $r$. 
\end{proof}

$\,$

\noindent\textbf{Notations.} In the following discussion, we introduce additional notations used throughout this paper for the generic case.

For $\delta=[a_1,\dots,a_r|b_1,\dots,b_r]\in\Delta(X)$, define $E(\delta)$ and $E^*(\delta)$ as the sets consisting of the last index of each block of $[a_1,\dots,a_r]$ and $[b_1,\dots,b_r]$, respectively. That is, if $\delta=[\beta_0,\dots,\beta_s|\beta^*_0,\dots,\beta^*_t]$ is the block decomposition of $\delta$, 
\begin{align*}
    E(\delta) &:= \{e_i\mid 0\le i\le s\}, \enspace\text{and} \\
    E^*(\delta) &:= \{e^*_i\mid 0\le i\le t\}.
\end{align*}
For each $1\le\ell\le r$, define the integers
\begin{align*}
    \kappa_\delta(\ell) &:= m-a_\ell+2\ell-r, \enspace\text{and} \\
    \lambda_\delta(\ell) &:= n-b_\ell+2\ell-r.
\end{align*}
In particular, when $\ell=e_i\in E(\delta)$ and $\ell=e^*_i\in E^*(\delta)$, denote these integers by
\begin{align}
    \kappa_i &:=\kappa_\delta(e_i) \quad \text{for $0\le i\le s$}, \label{equ: (G) "canonical" kappa_i} \\
    \lambda_i &:=\lambda_\delta(e^*_i) \quad \text{for $0\le i\le t$}. \label{equ: (G) "canonical" lambda_i}
\end{align}

Let $\delta=[a_1,\dots,a_r|b_1,\dots,b_r]\in\Delta(X)$ and $\delta=[\beta_0,\dots,\beta_s|\beta_0^*,\dots,\beta_t^*]$ be its block decomposition. Let $x_0,\dots,x_w,y_0,\dots,y_z,k$ be arbitrary nonnegative integers and set $(\mathbf{x},\mathbf{y};k):=(x_0,\dots,x_w,y_0,\dots,y_z;k)$. Define the set 
\begin{equation}\label{equ: (G) general set of integers}
    S_\delta(\mathbf{x},\mathbf{y};k) := \{x_0,\dots,x_w,y_0,\dots,y_z\}\cup\{k\mid \text{$a_r=m$ and $b_r=n$}\},
\end{equation}
and denote its maximum and minimum as
\begin{equation}\label{equ: (G) max of general integers}
    \gamma_\delta(\mathbf{x},\mathbf{y};k):=\max S_\delta(\mathbf{x},\mathbf{y};k) \quad\text{and}\quad \gamma'_\delta(\mathbf{x},\mathbf{y};k):=\min S_\delta(\mathbf{x},\mathbf{y};k).
\end{equation}
Define the following ideal of $R(X;\delta)$:
\begin{equation}\label{equ: (G) general "canonical ideal"}
    I_\delta(\mathbf{x},\mathbf{y};k) :=
    \begin{cases}
        \bigcap_{i=0}^wP_i^{(x_i)}\cap\bigcap_{i=0}^zQ_i^{(y_i)} & \text{if $a_r<m$ or $b_r<n$}, \\
        \bigcap_{i=0}^wP_i^{(x_i)}\cap\bigcap_{i=0}^zQ_i^{(y_i)}\cap\mathfrak{P}^{(k)} & \text{if $a_r=m$ and $b_r=n$.}
    \end{cases}
\end{equation}
For each $1\le j\le \gamma_\delta(\mathbf{x},\mathbf{y};k)$, define 
\begin{equation}
    h_\delta(j;\mathbf{x},\mathbf{y}) := \max(\{e_i \mid 0\le i\le w,\ x_i\ge j\}\cup\{e^*_i \mid 0\le i\le z,\ y_i\ge j\}),
\end{equation}
and 
\begin{equation}\label{equ: (G) general max function f}
    f_\delta(j;\mathbf{x},\mathbf{y},k) := \begin{cases}
                h_\delta(j;\mathbf{x},\mathbf{y}) & \text{if $a_r<m$ or $b_r<n$}, \\
                \max\{h_\delta(j;\mathbf{x},\mathbf{y}), k \mid k\ge j\} & \text{if $a_r=m$ and $b_r=n$}.
              \end{cases}
\end{equation}
Note that we define the maximum of the empty set to be zero.

When $x_i=\kappa_i$ are (\ref{equ: (G) "canonical" kappa_i}) for $0\le i\le w$, $y_i=\lambda_i$ are (\ref{equ: (G) "canonical" lambda_i}) for $0\le i\le z$, and $k=r$ in $(\mathbf{x},\mathbf{y},k)$, we omit $\mathbf{x},\mathbf{y},k$ from the notations of $(\ref{equ: (G) general set of integers})-(\ref{equ: (G) general max function f})$ above.

%%%%%%%%%%%%%%%%%%%%%%%%%%%%%%%%%%%%%%%%%%%%%%%%%%%%%%%%%%%%%%%%%%%%%%%%
\subsection{Antisymmetric matrices}
Let $X=(x_{ij})$ be an $n\times n$ antisymmetric matrix of indeterminates, i.e., $x_{ij}=-x_{ji}$ for all $i>j$ and $x_{ii}=0$, and $\Bbbk[X]=\Bbbk[x_{ij}\mid1\le i<j\le n]$ be the polynomial ring over $\Bbbk$. It is known that $\det(X)=0$ when $n$ is odd, while for $n$ even there exists a polynomial $\mathrm{pf}(X)\in\Bbbk[X]$ such that $\mathrm{pf}(X)^2=\det(X)$, called the \emph{Pfaffian} of $X$. Denote a Pfaffian of $X$ by $\pi=[a_1,\dots,a_{2t}]$ where $1\le a_1<\dots<a_{2t}\le n$ are the row (or column) indices. Let $\Pi(X)$ be the set of all (even) sized Pfaﬃans of $X$, which is a poset under the natural order
\[[a_1,\dots,a_{2t}]\le[b_1,\dots,b_{2s}] \Leftrightarrow s\le t\ \text{and}\ a_i\le b_i \ \text{for $i=1,\dots,2s$}.\]
For $\pi\in\Pi(X)$, define
\begin{align*}
    I(X;\pi) &:= \{\xi\in\Pi(X)\mid \xi\ngeq\pi\}\Bbbk[X], \\
    R(X;\pi) &:= \Bbbk[X]/I(X;\pi), \\
    \Pi(X;\pi) &:= \{\xi\in\Pi(X)\mid \xi\geq\pi\},
\end{align*}
where $I(X;\pi)$ is the \emph{determinantal ideal cogenerated by $\pi$},
$R(X;\pi)$ is the \emph{cogenerated determinantal ring associated to $\pi$}, and $\Pi(X;\pi)$ is a poset with the same natural order as $\Pi(X)$. The set $\Pi(X)$ is known to be a distributive lattice, hence the subset $\Pi(X;\pi)$ is a distributive lattice as well. When all indeterminates have degree 1, the ring $R(X;\pi)$ is a graded ASL on $\Pi(X;\pi)$. 

$\,$

\noindent\textbf{Blocks and gaps.} Let $\pi=[a_1,\dots,a_{2t}]\in\Pi(X)$. For systematic reason set $a_{2t+1}:=n+1$. Let $\pi=[\beta_0,\dots,\beta_s]$ be the decomposition of $\pi$ into blocks of consecutive integers 
\[\beta_i = a_{k(i)+1},\dots,a_{k(i+1)} \enspace\text{for $0\le i\le s$,}\]
where $k(0):=0$, $k(s+1):=2t$, and $\beta_{s+1}:=\emptyset$. For each $0\le i\le s$, between the blocks $\beta_i$ and $\beta_{i+1}$ is the gap 
\[\chi_i=a_{k(i+1)}+1,\dots,a_{k(i+1)+1}-1,\]
where $\chi_s=\emptyset$ if and only if $a_{2t}=n$. From now on, let $e_i:=k(i+1)$ denote the last index of each block $\beta_i$ for $0\le i\le s$. Note $e_s=2t$. Furthermore, let $u=s$ if $a_{2t}<n$, and $u=s-1$ if $a_{2t}=n$.

$\,$

\noindent\textbf{Minimal primes.} For each $0\le i\le u$, one obtains an upper neighbor $\zeta_i$ of $\pi$ in $\Pi(X;\pi)$ by replacing $a_{e_i}$ with $a_{e_i}+1$. If $a_{2t}=n$
and $a_{2t-1}=n-1$ then one obtains an additional upper neighbor of $\pi$, $\zeta=[a_1,\dots,a_{2t-2}]$. In fact, $\zeta$ is an upper neighbor of $\pi$ if and only if $a_{2t}=n$
and $a_{2t-1}=n-1$. The minimal primes of the principal ideal $\pi R(X;\pi)$ are
\begin{align*}
    P_i &:= I(X;\zeta_i)/I(X;\pi) \quad\text{for $0\le i\le u$}, \\
    P &:= I(X;\zeta)/I(X;\pi) \quad\text{when $a_{2t}=n$ and $a_{2t-1}=n-1$}.
\end{align*}
Consider the following poset ideal of $\Pi(X;\pi)$:
\begin{equation}\label{equ: (A) poset ideal min prime}
    \Pi(X;\pi)\setminus\Pi(X;\vartheta)=\{\xi\in\Pi(X;\pi) \mid \xi\ngeq
\vartheta\},
\end{equation}
where $\vartheta\in\{\zeta_0,\dots,\zeta_u,\zeta\}$. The poset ideal (\ref{equ: (A) poset ideal min prime}) corresponding to $\zeta_i$ and $\zeta$ are
\begin{align*}
    \Omega_i &:= \{[b_1,\dots,b_{2s}]\in\Pi(X;\pi) \mid b_{e_i}=a_{e_i}\} \enspace\text{for $0\le i\le u$}, \\
    \Omega &:= \{[b_1,\dots,b_{2t}]\in\Pi(X;\pi) \mid \text{$b_{2t-1}=n-1$ and $b_{2t}=n$}\},
\end{align*}
respectively. One has $P_i=R\Omega_i$ for $0\le i\le u$, and $P=R\Omega$, where $R=R(X;\pi)$, i.e., the minimal primes of $\pi R(X;\pi)$ are generated by the order ideals listed above. By \cite[Lemma 1.1]{MR1879498}, the poset ideals $\Omega_0,\dots,\Omega_u,\Omega$ are straightening-closed. In addition, one has $P_i^{(k)}=P_i^k$ for $0\le i\le u$, and $P^{(k)}=P^k$ for all integers $k\ge0$, by \cite[Corollary 2.3]{MR1879498}. Since $\pi$ is a nonzero divisor in $R(X;\pi)$, the ideals $P_0,\dots,P_u,P$ are distinct of height one. Furthermore, by \cite[Corollary 1.8]{Baetica},
\begin{equation}\label{equ: (A) intersection all min primes}
    \pi R(X;\pi) =
    \begin{cases}
        P_0\cap\cdots\cap P_u & \text{if $a_{2t}<n$, or $a_{2t}=n$ and $a_{2t-1}<n-1$,} \\
        P_0\cap\cdots\cap P_u\cap P & \text{if $a_{2t}=n$ and $a_{2t-1}=n-1$.}
    \end{cases}
\end{equation}

\begin{lemma}\label{lem: (A) degree range of min primes}
    For each $0\le i\le u$, the minimal primes $P_i$ are generated in degrees ranging from $\lceil e_i/2\rceil$ to $t$, while $P$ is generated in degree $t$.
\end{lemma}

\begin{proof}
    The minimal prime $P_i$ is generated by the poset ideal $\Omega_i$ described previously. By the description of the elements of $\Omega_i$ observe $d\le 2s\le 2t$, where
    \[d := 
    \begin{cases}
        e_i & \text{if $e_i$ is even,} \\
        e_i+1 & \text{if $e_i$ is odd.}
    \end{cases}\]
    Thus, the degree of a generator $\xi\in\Omega_i$ is bounded as $d/2\le \deg\xi\le t$, where
    \[d/2 = 
    \begin{cases}
        e_i/2 & \text{if $e_i$ is even,} \\
        (e_i+1)/2 & \text{if $e_i$ is odd,}
    \end{cases}\]
    which is equal to $\lceil e_i/2\rceil$. On the other hand, $P$ is generated by the poset ideal $\Omega$, all of whose elements are of size $2t$. Therefore, $P$ is generated in degree $t$. 
\end{proof}

$\,$

\noindent\textbf{Notations.} In the following discussion, we introduce additional notations used throughout this paper for the antisymmetric case.

Define $E(\pi)$ to be the set consisting of the last index of each block of $\pi$. That is, if $\pi=[\beta_0,\dots,\beta_s]$ is the block decomposition of $\pi$, then
\[E(\pi) := \{e_i\mid 0\le i\le s\}.\]
For each $1\le\ell\le2t$, define the integers
\[\kappa_\pi(\ell):=n-a_\ell+2\ell-2t.\]
In particular, for $\ell=e_i\in E(\pi)$ we denote
\begin{equation}\label{equ: (A) "canonical" kappa_i's}
    \kappa_i:=\kappa_\pi(e_i) \enspace\text{for $0\le i\le s$.}
\end{equation}

Let $\pi=[a_1,\dots,a_{2t}]\in\Pi(X)$ and $\pi=[\beta_0,\dots,\beta_s]$ be its block decomposition. Let $z_0,\dots,z_u,z$ be arbitrary nonnegative integers, denote $\mathbf{z}:=(z_0,\dots,z_u;z)$, and define the set
\begin{equation}\label{equ: (A) general integer set}
    S_\pi(\mathbf{z}) := \{z_i\mid0\le i\le u\}\cup\{z \mid \text{$a_{2t}=n$ and $a_{2t-1}=n-1$}\}.
\end{equation}
Denote the maximum and minimum of this set by
\begin{equation}\label{equ: (A) max/min general integers}
    \kappa_\pi(\mathbf{z}) := \max S_\pi(\mathbf{z}) \quad\text{and}\quad \kappa'_\pi(\mathbf{z}) := \min S_\pi(\mathbf{z}).
\end{equation}
Define the following ideal of $R(X;\pi)$:
\begin{equation}\label{equ: (A) general "canonical ideal"}
    I_\pi(\mathbf{z}) := \begin{cases}
            \bigcap_{i=0}^uP_i^{(z_i)} & \text{if $a_{2t}<n$, or $a_{2t}=n$ and $a_{2t-1}<n-1$}, \\
            \bigcap_{i=0}^{s-1}P_i^{(z_i)}\cap P^{(z)} & \text{if $a_{2t}=n$ and $a_{2t-1}=n-1$}.
        \end{cases}
\end{equation}   
For each $1\le j\le \kappa_\pi(\mathbf{z})$, define 
\begin{align}
    & h_\pi(j;\mathbf{z}) := \max\{\lceil e_i/2\rceil \mid 0\le i\le u,\ z_i\ge j\}, \enspace\text{and} \\
    & f_\pi(j;\mathbf{z}) := \begin{cases}
                h_\pi(j;\mathbf{z}) & \text{if $a_{2t}<n$, or $a_{2t}=n$ and $a_{2t-1}<n-1$}, \\
                \max\{h_\pi(j;\mathbf{z}), t \mid z\ge j\} & \text{if $a_{2t}=n$ and $a_{2t-1}=n-1$},
              \end{cases} \label{equ: (A) function f(j), general integers}
\end{align}
where the maximum of the empty set is defined to be zero. 

When $z_i=\kappa_i$ are (\ref{equ: (A) "canonical" kappa_i's}) for $0\le i\le u$, and $z=2t-1$ in $\mathbf{z}$, we omit $\mathbf{z}$ from the notations in $(\ref{equ: (A) general integer set})-(\ref{equ: (A) function f(j), general integers})$ above.

%%%%%%%%%%%%%%%%%%%%%%%%%%%%%%%%%%%%%%%%%%%%%%%%%%%%%%%%%%%%%%%%%%%%%%%%
\subsection{Symmetric matrices}
Let $X=(x_{ij})$ be an $n\times n$ symmetric matrix of indeterminates, i.e., $x_{ij}=x_{ji}$ for all $i\ge j$, and let $\Bbbk[X]=\Bbbk[x_{ij}\mid1\le i\le j\le n]$ be the polynomial ring over $\Bbbk$. Let $H_n$ be the set of all nonempty subsets of $\{1,\dots,n\}$. Each $a\in H_n$ is expressed as $a=\{a_1,\dots,a_t\}$ with $1\le a_1<\cdots<a_t\le n$. For systematic reason set $a_{t+1}:=n+1$. The set $H_n$ is a poset with the partial order,
\[a=\{a_1,\dots,a_t\}\le b=\{b_1,\dots,b_s\} \Longleftrightarrow s\le t \ \text{and}\ a_i\le b_i \ \text{for $1\le i\le s$.} \]
Furthermore, $H_n$ is a distributive lattice. 

Let $a=\{a_1,\dots,a_t\}, b=\{b_1,\dots,b_t\}\in H_n$.
A minor $[a|b]$ of $X$ is called a \emph{doset minor} if $a\le b$ in $H_n$. Let $D(X)$ denote the set of all doset minors of $X$, which is a doset on $H_n$. For $\alpha\in H_n$, define
\begin{align*}
    I(X;\alpha) &:= \{[a|b]\in D(X) \mid a\ngeq\alpha\}\Bbbk[X], \\
    R(X;\alpha) &:= \Bbbk[X]/I(X;\alpha), \\
    \Delta(X;\alpha) &:= \{[a|b]\in D(X) \mid a\geq\alpha\},
\end{align*}
where $I(X;\alpha)$ is the \emph{determinantal ideal cogenerated by $\alpha$}, and $R(X;\alpha)$ is the \emph{cogenerated determinantal ring associated to $\alpha$}.

\begin{remark}\cite{MR1255876}\label{rmk: quotient DASL}
    Let $\mathcal{D}$ be a doset of a poset $\Pi$, and let $A$ be a DASL on $\mathcal{D}$. For a poset ideal $\Omega$ of $\Pi$, set $\mathcal{D}(\Omega):=\{(\alpha,\beta)\in\mathcal{D}\mid \alpha\in\Omega\}$. Then $\mathcal{D}\setminus\mathcal{D}(\Omega)$ is a doset of the poset $\Pi\setminus\Omega$, and the quotient ring $A/\mathcal{D}(\Omega)A$ is a DASL on $\mathcal{D}\setminus\mathcal{D}(\Omega)$.
\end{remark}

For $\alpha\in H_n$, define $\Omega_\alpha:=\{a\in H_n\mid a\ngeq\alpha\}$, which is a poset ideal of $H_n$.

\begin{proposition}\label{prop: (S) cogenerated ring is DASL}
    The set $\Delta(X;\alpha)$ is a doset on the poset $H_n\setminus\Omega_\alpha=\{a\in H_n\mid a\ge\alpha\}$. Furthermore, the ring $R(X;\alpha)$ is a DASL on $\Delta(X;\alpha)$. 
\end{proposition}

\begin{proof}
    Set $D=D(X)$. Then $D(\Omega_\alpha)=\{[a|b]\in D\mid a\ngeq\alpha\}$, and $D\setminus D(\Omega_\alpha)=\Delta(X;\alpha)$, which is a doset on $H_n\setminus\Omega_\alpha$. Since $I(X;\alpha)=D(\Omega_\alpha)\Bbbk[X]$, and the polynomial ring $\Bbbk[X]$ is a DASL on $D$ by \cite[Theorem 1.1]{MR1287250}, it follows that $R(X;\alpha)$ is a DASL on $\Delta(X;\alpha)$ by Remark \ref{rmk: quotient DASL}. 
\end{proof}

When the indeterminates have degree one, $R(X;\alpha)$ is a graded DASL.

\begin{remark}\cite{MR1287250}\label{rem: (S) cogen ideal alt. def.}
    The ideal $I(X;\alpha)$ is generated by all the $i$-minors of the first $(a_i-1)$ rows of $X$ with $1\le i\le t+1$.
\end{remark}

Let $\alpha=\{a_1,\dots,a_t\}\in H_n$. Let $\alpha=[\beta_1,\dots,\beta_r]$ be the decomposition of $\alpha$ into blocks of consecutive integers 
\[\beta_i=a_{k(i-1)+1},\dots,a_{k(i)} \enspace\text{for $1\le i\le r$,}\]
where $k(0):=0$, $k(r):=t$, and $\beta_{r+1}=\emptyset$. For each $1\le i\le r$, between the blocks $\beta_i$ and $\beta_{i+1}$ is the gap $\chi_i=a_{k(i)}+1,\dots,a_{k(i)+1}-1$, where $\chi_r=\emptyset$ if and only if $a_t=n$. For each $1\le i\le r$, one obtains an upper neighbor $\zeta_i$ from $\alpha$ in $H_n$ as follows: If $a_t<n$, then $\zeta_i$ is obtained by replacing $a_{k_i}$ with $a_{k_i}+1$. If $a_t=n$, then $\zeta_r$ is obtained by deleting $a_t$.

Let $f$ be the residue class of the doset minor $[\alpha|\alpha]$ in $R(X;\alpha)$. Define the ideals
\[P_i := I(X;\zeta_i)/I(X;\alpha) \quad\text{for $1\le i\le r$},\]
which are the minimal primes over the principal ideal $(f)=fR$ in $R=R(X;\alpha)$. We remark that unlike the generic and antisymmetric cases, the symbolic power of the minimal primes $P_i$ are not in general equal their ordinary power. 

%%%%%%%%%%%%%%%%%%%%%%%%%%%%%%%%%%%%%%%%%%%%%%%%%%%%%%%%%%%%%%%%%%%%%%%%%
\subsection{Summary for bounding the $F$-pure threshold}
Let $X$ be either a generic or an antisymmetric matrix of indeterminates, and let $\sigma$ be a minor $\delta$ or Pfaﬃan $\pi$ of $X$, respectively. Let $R=R(X;\sigma)$. We give an outline of obtaining the bounds of the $F$-pure threshold of $R$ for both cases. 
\begin{enumerate}
    \item Choose integers $h_1,\dots,h_l$ satisfying certain relations such that the canonical module $\omega$ of $R$ is isomorphic to the ideal
    \[I=\bigcap_{i=1}^l\mathfrak{p}_i^{(h_i)}\]
    without grading, where $\mathfrak{p}_i$ are the minimal primes of the principal ideal $\sigma R$. This follows from \cite[Theorem 8.14]{MR986492} for the generic case, and from \cite[Theorem 3.1]{MR1352542} for the antisymmetric case.
    
    \item Compute the $a$-invariant $a(R)$, and show that $-a(R)$ equals the minimal generating degree of $I$. As a consequence, $I$ is isomorphic to the canonical module $\omega$ as graded modules. 

    \item Set $h=\max\{h_i\}$. For $e\ge1$, it holds that $\sigma^{h(p^e-1)}\omega^{(1-p^e)}=\bigcap_{i=1}^l\mathfrak{p}_i^{((h-h_i)(p^e-1))}$, and we determine the minimum $g_{\min}^{(e)}$ and maximum $g_{\max}^{(e)}$ generating degrees of the intersection on the right-hand side of this equality. 

    \item For $e\ge1$, by Theorem \ref{thm: fpt as limit}, it follows that
    \[(p^e-1)h\deg\sigma-g_{\max}^{(e)}\le\nu_e(\mathfrak{m)}\le (p^e-1)h\deg\sigma-g_{\min}^{(e)}.\]
    If the limits $g_{\min}=\lim_{e\to\infty}g_{\min}^{(e)}/p^e$ and $g_{\max}=\lim_{e\to\infty}g_{\max}^{(e)}/p^e$ exists, then one has the following bounds for the $F$-pure threshold of $R$:
    \begin{equation}
        h\deg\sigma-g_{\max}\le\fpt(\mathfrak{m})\le h\deg\sigma-g_{\min}.
    \end{equation}
\end{enumerate}

%%%%%%%%%%%%%%%%%%%%%%%%%%%%%%%%%%%%%%%%%%%%%%%%%%%%%%%%%%%%%%%%%%%%%%%%
\section{The \texorpdfstring{$a$}{a}-invariant of cogenerated determinantal rings}\label{sec: the a-invariant}

In this section, we compute formulas for the $a$-invariant of the cogenerated determinantal ring $R(X;\sigma)$ in three cases: when $X$ is a generic matrix and $\sigma$ is a minor $\delta$; when $X$ is an antisymmetric matrix and $\sigma$ is a Pfaffian $\pi$; and when $X$ is a symmetric matrix and $\sigma$ is the set of row indices $\alpha$ of a doset minor. For the generic and antisymmetric cases of $R(X;\sigma)$, both rings are graded ASLs, hence we use the formula of Bruns and Herzog in \cite{MR1188581} to compute their $a$-invariant. As for the symmetric case, $R(X;\alpha)$ is a graded DASL, so we use the formula developed by Barile \cite{MR1255876} to calculate its $a$-invariant. The proof of the $a$-invariant formula for each case follows the same induction argument. We deal with each case separately.

Suppose $R$ a positively graded Cohen-Macaulay ring over a filed $R_0$ with canonical module $\omega_R$. The \emph{$a$-invariant} of $R$, as defined in \cite{MR494707}, is
\[a(R):=-\min\{i\in\Z\mid (\omega_R)_i\ne0\}.\]

The \emph{principal chain} of a distributive lattice $\Pi$ is a chain $\mathcal{P}(\Pi)=\xi_1,\dots,\xi_m$ formed inductively as follows: $\xi_1$ is the unique minimal element of $\Pi$. If $\xi_1,\xi_2,\dots,\xi_i$ is defined and $\xi_i$ is not the unique maximal element of $\Pi$,
\[\xi_{i+1}=\nu_1\sqcup\cdots\sqcup\nu_v,\]
where $\nu_1,\dots,\nu_v$ are elements which cover $\xi_i$, and $\sqcup$ denotes the join in $\Pi$. If $\xi_i$ is the maximal element of $\Pi$, then the inductive construction terminates and $\xi_1,\dots,\xi_i$ is the principal chain. The $a$-invariant of an ASL is determined by the principal chain as follows.

\begin{proposition}\cite[Theorem 1.1]{MR1188581}\label{prop: ASL a-invariant}
Let $A$ be a graded ASL on a distributive lattice $\Pi$ with principal chain $\mathcal{P}(\Pi)=\xi_1,\dots,\xi_m$. Then its $a$-invariant is given by
\[a(A) = -\sum_{i=1}^m\deg\xi_i.\]
\end{proposition}

We next define the principal chain for a doset. 

\begin{definition}\cite{MR1255876}
    A doset $\mathcal{D}$ is \emph{saturated} (with respect to a poset $\Pi$) if for all pairs of covers $\alpha,\beta\in\Pi$ of $\sigma\in\Pi$ one has
    \[(\sigma,\alpha)\in \mathcal{D} \enspace\Rightarrow\enspace (\beta, \alpha\sqcup \beta)\in \mathcal{D},\]
    where $\alpha\sqcup \beta$ is the join of $\alpha$ and $\beta$ in $\Pi$.
\end{definition}

\begin{definition}\cite{MR1255876}\label{def: doset principal chain}
    If $i\ge1$, recursively set
    \begin{align*}
        & \alpha_{2i} = 
        \begin{cases}
            \nu_1\sqcup\cdots\sqcup\nu_s, & \text{\stackanchor{where $\nu_1,\dots,\nu_s\in\Pi$ are the covers of $\alpha_{2i-1}$}{such that $(\alpha_{2i-1},\nu_j)\in \mathcal{D}$ for all $j=1,\dots,s$;}} \\
            \alpha_{2i-1}, & \text{if $\alpha_{2i-1}$ has no such covers;}
        \end{cases} \\\\
        &\alpha_{2i+1} = \sigma_1\sqcup\cdots\sqcup\sigma_t, \quad\text{where $\sigma_1,\dots,\sigma_t$ are the covers of $\alpha_{2i}$ in $\Pi$.}
    \end{align*}
    Since $\alpha_{2i-1}\le\alpha_{2i}\le\alpha_{2i+1}$, this construction must end after a finite number $2l$ of steps. One calls
    \[\mathcal{P}(\mathcal{D}) = (\alpha_1,\alpha_2),\dots,(\alpha_{2l-1},\alpha_{2l})\]
    the \emph{principal chain of the doset $\mathcal{D}$}. 
\end{definition}

The $a$-invariant of a DASL is determined by the principal chain $\mathcal{P}(\mathcal{D})$ as follows. 

\begin{proposition}\cite[Theorem 3.10]{MR1255876}\label{prop: doset algebra a-invariant}
    Let $\Pi$ be a distributive lattice and $\mathcal{D}$ a saturated, monotonely graded doset of $\Pi$ with principal chain $\mathcal{P}(\mathcal{D})=(\alpha_1,\alpha_2),\dots,(\alpha_{2l-1},\alpha_{2l})$. Furthermore, let $A$ be a DASL on $\mathcal{D}$ over a field $\Bbbk$. The $a$-invariant of $A$ is 
    \[a(A)=-\sum_{i=1}^l\deg(\alpha_{2i-1},\alpha_{2i}).\]
\end{proposition}

%%%%%%%%%%%%%%%%%%%%%%%%%%%%%%%%%%%%%%%%%%%%%%%%%%%%%%%%%%%%%%%%%%%%%%%%
\subsection{Generic matrices}
Suppose $X$ is an $m\times n$ generic matrix of indeterminates. 

\subsection*{Principal chain algorithm (G)}
Let $\delta=[a_1,\dots,a_r|b_1,\dots,b_r]\in\Delta(X)$ and $\delta=
[\beta_0,\dots,\beta_s|\beta_0^*,\dots,\beta_t^*]$ be its decomposition into a sequence of blocks of consecutive integers. The join $\zeta\sqcup\eta$ of two elements $\zeta=[c_1,\dots,c_u|d_1,\dots,d_u]$, $\eta=[e_1,\dots,e_v|f_1,\dots,f_v]$ in $\Delta(X;\delta)$ is $\zeta\sqcup\eta = \big[\max\{c_1,e_1\},\dots,\max\{c_v,e_v\}\mid\max\{d_1,f_1\},\dots,\max\{d_v,f_v\}\big]$ with with $v\le u$. We describe an algorithmic construction of the principal chain $\mathcal{P}(\Delta(X;\delta))=\xi_1,\dots,\xi_N$.
\begin{itemize}
    \item The only minimal element of $\Delta(X;\delta)$ is $\delta$, hence $\xi_1=\delta$ is the first element of $\mathcal{P}(\Delta(X;\delta))$. 

    \item Suppose $\xi_1,\dots,\xi_i$ is defined and $\xi_i\ne[m|n]$. Let $\xi_i=[\mu_0^{(i)},\dots,\mu_{s_i}^{(i)}| \nu_0^{(i)},\dots,\nu_{t_i}^{(i)}]$ be the block decomposition of $\xi_i$. Set $w_i=s_i$ if the last entry of $\mu_{s_i}^{(i)}$ is not $m$ and $w_i=s_i-1$ otherwise. Likewise, set $z_i=t_i$ if the last entry of $\nu_{t_i}^{(i)}$ is not $n$ and $z_i=t_i-1$ otherwise. Increase the last entry of each $\mu_0^{(i)},\dots,\mu_{w_i}^{(i)},\nu_0^{(i)},\dots,\nu_{z_i}^{(i)}$ by 1. 

    \item If the last entries of the blocks $\mu_{s_i}^{(i)}$ and $ \nu_{t_i}^{(i)}$ of $\xi_i$ are $m$ and $n$, respectively, delete both entries in $\xi_{i+1}$ if $\xi_{i+1}\ne[m|n]$, and continue the previous step. 
    
    \item The process stops after a finite number of steps when one reaches $[m|n]$, which is the only maximal element of $\Delta(X;\delta)$. Thus, $[m|n]$ will always be the final element of $\mathcal{P}(\Delta(X;\delta))$.
\end{itemize}

\begin{example}
    Let $m=5,\ n=7$ and $\delta=[1,3,4|1,4,5]\in\Delta(X)$. The principal chain of $\Delta(X;\delta)$ is
    \begin{align*}
        \delta=\xi_1 &= [1,\ 3,\ 4\mid 1,\ 4,\ 5], \\
        \xi_2 &= [\mathbf{2},\ 3,\ \mathbf{5}\mid \mathbf{2},\ 4,\ \mathbf{6}], \\
        \xi_3 &= [2,\ \mathbf{4},\ 5\mid \mathbf{3},\ \mathbf{5},\ \mathbf{7}], \\
        \xi_4 &= [\mathbf{3},\ \mathbf{5}\mid \mathbf{4},\ \mathbf{6}], \\
        \xi_5 &= [\mathbf{4},\ 5\mid \mathbf{5},\ \mathbf{7}], \\
        \xi_6 &= [\mathbf{5}\mid \mathbf{6}], \\
        \xi_7 &= [5\mid \mathbf{7}] 
    \end{align*}
    (boldface numbers are previous entries that increased by one).
\end{example}

Let $\delta=[a_1,\dots,a_r|b_1,\dots,b_r]\in\Delta(X)$ and $\delta=[\beta_0,\dots,\beta_s|\beta^*_0,\dots,\beta^*_t]$ be its block decomposition. Recall the sets of last indices of each block of $\delta$ are $E(\delta)=\{e_i\mid 0\le i\le s\}$ and $E^*(\delta) = \{e^*_i\mid 0\le i\le t\}$. Let $\epsilon=[\tilde{a}_1,\dots,\tilde{a}_l|\tilde{b}_1,\dots,\tilde{b}_l]$ be the element obtained from $\delta$ by principal chain algorithm \textbf{(G)}, where $l=r$ or $l=r-1$, and 
    \[
    \tilde{a}_j=
    \begin{cases}
        a_j+1 & \text{if $a_{j+1}-a_j>1$,} \\
        a_j & \text{otherwise,}
    \end{cases}
    \qquad
    \tilde{b}_j=
    \begin{cases}
        b_j+1 & \text{if $b_{j+1}-b_j>1$,} \\
        b_j & \text{otherwise.}
    \end{cases}
    \]
The set of last indices of each block of $\epsilon$ is as follows:
\begin{align}
    & E(\epsilon) = \bigcup_{i=0}^w\{e_i\mid \text{$|\chi_i|\ge2$, or $|\chi_i|=1$ and $|\beta_{i+1}|=1$}\}\cup\{e_i-1 \mid |\beta_i|\ge2\}\cup\{l\}, \label{equ: (G) row endpoints} \\
    & E^*(\epsilon) = \bigcup_{i=0}^z\{e^*_i\mid \text{$|\chi^*_i|\ge2$, or $|\chi^*_i|=1$ and $|\beta^*_{i+1}|=1$}\}\cup\{e^*_i-1 \mid |\beta^*_i|\ge2\}\cup\{l\}, \label{equ: (G) column endpoints}
\end{align}
where $l=r$ if $a_r<m$ or $b_r<n$, $l=r-1$ if $a_r=m$ and $b_r=n$, $w=s$ if $a_r<m$, $w=s-1$ if $a_r=m$, $z=t$ if $b_r<n$, $z=t-1$ if $b_r=n$. Observe that for each $e\in E(\epsilon)$, one has $\tilde{a}_e=a_{e_i}+1$ for $e=e_i$, and $\tilde{a}_e=a_{e_i-1}$ for $e=e_i-1$, while $\tilde{a}_r=m$ if and only if $a_r=m$. The same holds for the column indices $\tilde{b}_{e^*}$. 

Consider the maximum 
\begin{equation}\label{equ: (G) alternative maximum}
    \gamma_\delta=\max(\{\kappa_\delta(e_i)\mid0\le i\le s\}\cup\{\lambda_\delta(e^*_i)\mid0\le i\le t\}).
\end{equation}

\begin{remark}
    Note that since $\kappa_\delta(e_s)=m-a_r+r$, $\lambda_\delta(e^*_t)=n-b_r+r$, either $\kappa_\delta(e_s)\le\lambda_\delta(e^*_t)$ or $\lambda_\delta(e^*_t)\le\kappa_\delta(e_s)$ when $a_r=m$ or $b_r=n$, respectively, and $\kappa_\delta(e_s)=\lambda_\delta(e^*_t)=r$ when $a_r=m$ and $b_r=n$. Thus, (\ref{equ: (G) alternative maximum}) is equivalently 
    \[\gamma_\delta=\max(\{\kappa_\delta(e_i)\mid0\le i\le u\}\cup\{\lambda_\delta(e^*_i)\mid0\le i\le z\}\cup\{r\mid\text{$a_r=m$ and $b_r=n$}\}),\]
    which is the maximum in (\ref{equ: (G) max of general integers}) with $x_i=\kappa_\delta(e_i)$ for $0\le i\le u$, $y_i=\lambda_\delta(e^*_i)$ for $0\le i\le z$, and $k=r$. 
\end{remark}

Throughout this subsection, we use (\ref{equ: (G) alternative maximum}) as the definition of $\gamma_\delta$ for convenience. We set up some preliminary lemmas. 

\begin{lemma}\label{lem: (G) kappa, lambda minus one}
    Continue the setup established above. For $e\in E(\epsilon)$, $e^*\in E^*(\epsilon)$, one has the following.
    \begin{enumerate}
        \item [(i)] If $a_r<m$, then $\kappa_\epsilon(e_s)=\kappa_\delta(e_s)-1$ when $\tilde{a}_r<m$, and $\kappa_\epsilon(e_s)=\kappa_\delta(e_s)$ when $\tilde{a}_r=m$. If $b_r<n$, then $\lambda_\epsilon(e^*_t)=\lambda_\delta(e^*_t)-1$ when $\tilde{b}_r<n$, and $\lambda_\epsilon(e^*_t)=\lambda_\delta(e^*_t)$ when $\tilde{b}_r=n$.
        
        \item [(ii)] If $a_r<m$ or $b_r<n$, then $\kappa_\epsilon(e_i)=\kappa_\delta(e_i)-1$, $\kappa_\epsilon(e_i-1)=\kappa_\delta(e_i)-1$ for $0\le i\le s-1$, and $\lambda_\epsilon(e^*_i)=\lambda_\delta(e^*_i)-1$, $\lambda_\epsilon(e^*_i-1)=\lambda_\delta(e^*_i)-1$ for $0\le i\le t-1$. 

        \item [(iii)] Suppose $a_r=m$ and $b_r=n$. Then $\kappa_\epsilon(e_i)=\kappa_\delta(e_i)$ for $0\le i\le s$, $\kappa_\epsilon(e_i-1)=\kappa_\delta(e_i)$ for $0\le i\le s-1$, and $\lambda_\epsilon(e^*_i)=\lambda_\delta(e^*_i)$ for $0\le i\le t$, $\lambda_\epsilon(e^*_i-1)=\lambda_\delta(e^*_i)$ for $0\le i\le t-1$. In addition,
        \[
        \kappa_\epsilon(r-1)
        =
        \begin{cases}
            \kappa_\delta(e_{s-1}) & \text{if $|\beta_s|=1$}, \\
            \kappa_\delta(e_s) & \text{if $|\beta_s|\ge2$},
        \end{cases}
        \quad
        \lambda_\epsilon(r-1)
        =
        \begin{cases}
            \lambda_\delta(e^*_{t-1}) & \text{if $|\beta^*_t|=1$}, \\
            \lambda_\delta(e^*_t) & \text{if $|\beta^*_t|\ge2$}.
        \end{cases}
        \]
    \end{enumerate}
\end{lemma}

\begin{proof}
    It is enough to prove this for the integers $\kappa_\delta$ and $\kappa_\epsilon$. By definition, $\kappa_\delta(e_i)=m-a_{e_i}+2e_i-r$ for $e_i\in E(\delta)$, and $\kappa_\epsilon(e)=m-\tilde{a}_e+2e-l$ for $e\in E(\epsilon)$. 
    \begin{enumerate}
        \item [(i)] Suppose $a_r<m$. Then $l=r$ and $\tilde{a}_r=a_r+1$. Since $\kappa_\delta(e_s)=m-a_r+r$ and $\kappa_\epsilon(e_s)=m-\tilde{a}_r+r$, it follows $\kappa_\epsilon(e_s)=r=\kappa_\delta(e_s)$ when $\tilde{a}_r=m$, and $\kappa_\epsilon(e_s)=\kappa_\delta(e_s)-1$ otherwise.
    
        \item [(ii)] Suppose $a_r<m$ or $b_r<n$. Then $l=r$. Let $e\in E(\delta)$. 
        \begin{itemize}
            \item If $e=e_i$ for $0\le i\le s-1$, then $\tilde{a}_e=a_{e_i}+1$ and hence 
            \[\kappa_\epsilon(e) = m-(a_{e_i}+1)+2e_i-r=\kappa_\delta(e_i)-1.\]
                 
            \item If $e=e_i-1$ for $0\le i\le s-1$, then $\tilde{a}_{e}=a_{e_i-1}$. Since $a_{e_i-1}$ and $a_{e_i}$ are consecutive integers, $a_{e_i-1}+1=a_{e_i}$, and it follows  
            \[\kappa_\epsilon(e) 
                    = m-a_{e_i-1}+2(e_i-1)-r 
                    = m-(a_{e_i}-1)+2e_i-2-r 
                    = \kappa_\delta(e_i)-1.\]
        \end{itemize}

        \item [(iii)] Suppose $a_r=m$ and $b_r=n$. Then $l=r-1$. Let $e\in E(\delta)$.
        \begin{itemize}
            \item If $e=e_i$ for $0\le i\le s$, then $\tilde{a}_e=a_{e_i}+1$ and hence $\kappa_\epsilon(e) = m-(a_{e_i}+1)+2e_i-(r-1)=\kappa_\delta(e_i)$.
                
            \item If $e=e_i-1$ for $0\le i\le s-1$, then $\tilde{a}_{e}=a_{e_i-1}$. Since $a_{e_i-1}$ and $a_{e_i}$ are consecutive integers, $a_{e_i-1}+1=a_{e_i}$, and it follows 
            \[\kappa_\epsilon(e) 
                    = m-a_{e_i-1}+2(e_i-1)-(r-1) 
                    = m-(a_{e_i}-1)+2e_i-2-r+1 
                    =\kappa_\delta(e_i).\]
            \item Suppose $e=r-1$. If $|\beta_s|\ge2$, then $a_{r-1}=m-1$, and one has $\kappa_\epsilon(r-1)=m-(m-1)+2(r-1)-(r-1)=r=\kappa_\delta(e_s)$.

            If $|\beta_s|=1$, then $e_{s-1}=r-1$, and one has $\kappa_\epsilon(r-1)=m-a_{r-1}+r-2=\kappa_\delta(e_{s-1})$.
        \end{itemize}
    \end{enumerate}
\end{proof} 

\begin{lemma}\label{lem: (G) max of kappa, lambda for epsilon}
    Continue the same setup of Lemma \ref{lem: (G) kappa, lambda minus one}. Then
            \[
            \gamma_\epsilon = 
            \begin{cases}
                \gamma_\delta-1 & \text{if $a_r<m$ or $a_r<n$}, \\
                \gamma_\delta & \text{if $a_r=m$ and $a_r=n$.}
            \end{cases}
            \]
\end{lemma}

\begin{proof}
    \textbf{Case I:} Suppose $a_r<m$ and $b_r<n$. 
    
    Then $l=r$, $\gamma_\delta=\max(\{\kappa_\delta(e_i)\mid 0\le i\le s\}\cup\{\lambda_\delta(e^*_i)\mid 0\le i\le t\})$, and $w=s$ in (\ref{equ: (G) row endpoints}) and $z=t$ in (\ref{equ: (G) column endpoints}). There are four subcases concerning the values of $\kappa_\epsilon(e_s)$ and $\lambda_\epsilon(e^*_t)$ that we must consider.
    \begin{itemize}
        \item If $\tilde{a}_r<m$ and $\tilde{b}_r<n$, it follows from Lemma \ref{lem: (G) kappa, lambda minus one},
        \begin{align*}
            \gamma_\epsilon &= \max(\{\kappa_\epsilon(e)\mid e\in E(\epsilon)\}\cup\{\lambda_\epsilon(e^*)\mid e^*\in E^*(\epsilon)\}) \\
            &= \max(\{\kappa_\delta(e_i)-1\mid 0\le i\le s\}\cup\{\lambda_\delta(e^*_i)-1\mid 0\le i\le t\}) \\
            &= \gamma_\delta-1.
        \end{align*}

        \item If $\tilde{a}_r=m$ and $\tilde{b}_r<n$, then $a_r=m-1$ and hence $\kappa_\delta(e_s)=m-(m-1)+r=r+1$. Since $\kappa_\epsilon(e_s)=r=\kappa_\delta(e_s)-1$, it follows from Lemma \ref{lem: (G) kappa, lambda minus one} that $\gamma_\epsilon=\gamma_\delta-1$. 

        \item If $\tilde{a}_r<m$ and $\tilde{b}_r=n$, this is symmetric to the previous subcase.

        \item If $\tilde{a}_r=m$ and $\tilde{b}_r=n$, then $a_r=m-1$ and $b_r=n-1$, hence $\kappa_\delta(e_s)=r+1$ and $\lambda_\delta(e^*_t)=r+1$. Then $\kappa_\epsilon(e_s)=r=\kappa_\delta(e_s)-1$ and $\lambda_\epsilon(e^*_t)=r=\lambda_\delta(e^*_t)-1$. It follows from Lemma \ref{lem: (G) kappa, lambda minus one}, $\gamma_\epsilon=\gamma_\delta-1$. 
    \end{itemize}

    $\,$

    \textbf{Case II:} Suppose $a_r=m$ and $b_r<n$ (the case $a_r<m$ and $b_r=n$ is symmetric). 

    Then $l=r$, and $w=s-1$ in (\ref{equ: (G) row endpoints}) and $z=t$ in (\ref{equ: (G) column endpoints}). One has $\tilde{a}_r=m$, hence
    $\kappa_\epsilon(e_s)=r=\kappa_\delta(e_s)$. Since $\lambda_\delta(e^*_t)=n-b_r+r>\kappa_\delta(e_s)$, we may drop $\kappa_\delta(e_s)$ from $\gamma_\delta$, so $\gamma_\delta=\max(\{\kappa_\delta(e_i)\mid 0\le i\le s-1\}\cup\{\lambda_\delta(e^*_i)\mid 0\le i\le t\})$.
    \begin{itemize}
        \item If $\tilde{b}_r<n$, then $\lambda_\epsilon(e^*_t)=\lambda_\delta(e^*_t)-1$. Since we know $\lambda_\delta(e^*_t)>r$, i.e., $\lambda_\delta(e^*_t)\ge r+1$, it follows $\lambda_\epsilon(e^*_t)=\lambda_\delta(e^*_t)-1\ge r=\kappa_\epsilon(e_s)$, hence we may drop $\kappa_\epsilon(e_s)$ from $\gamma_\epsilon$. It follows from Lemma \ref{lem: (G) kappa, lambda minus one}, $\gamma_\epsilon=\gamma_\delta-1$.

        \item If $\tilde{b}_r=n$, then $\lambda_\epsilon(e^*_t)=r$. Since $b_r=n-1$, $\lambda_\delta(e^*_t)=n-(n-1)+r=r+1$, and it follows $\lambda_\epsilon(e^*_t)=\lambda_\delta(e^*_t)-1$, and $\kappa_\epsilon(e_s)=r=\lambda_\delta(e^*_t)-1$. By Lemma \ref{lem: (G) kappa, lambda minus one}, $\gamma_\epsilon=\gamma_\delta-1$.
    \end{itemize}

    $\,$

    \textbf{Case III:} Suppose $a_r=m$ and $b_r=n$. 
    
    Then $l=r-1$, and $w=s-1$ in (\ref{equ: (G) row endpoints}) and $z=t-1$ in (\ref{equ: (G) column endpoints}). It follows from Lemma \ref{lem: (G) kappa, lambda minus one}.(iii), $\gamma_\epsilon=\gamma_\delta$.
\end{proof}

For $\delta=[a_1,\dots,a_r|b_1,\dots,b_r]\in\Delta(X)$, let $\mathcal{P}(\Delta(X;\delta)) = \xi_1,\dots,\xi_N$ be the sequence of elements of $\Delta(X;\delta)$ obtained by principal chain algorithm \textbf{(G)}, and let $\tau(\delta):=\sum_{i=1}^N\deg\xi_i$. For each $1\le j\le\gamma_\delta$, consider
\begin{equation}\label{equ: (G) alternative f(j)}
    f_\delta(j) = \max(\{e_i\mid0\le i\le s,\ \kappa_\delta(e_i)\ge j\}\cup\{e^*_i\mid0\le i\le t,\ \lambda_\delta(e^*_i)\ge j\}),
\end{equation}
which is equivalent to (\ref{equ: (G) general max function f}) with $x_i=\kappa_\delta(e_i)$ for $0\le i\le u$, $y_i=\lambda_\delta(e^*_i)$ for $0\le i\le z$, and $k=r$.

\begin{theorem}\label{thm: (G) principal chain weighted sum}
    Let $\delta=[a_1,\dots,a_r|b_1,\dots,b_r]\in\Delta(X)$, with $\delta\ne[m|n]$. Then 
    \[\tau(\delta)=\sum_{j=1}^{\gamma_\delta}f_\delta(j).\]
\end{theorem}

\begin{proof}
     We prove this by induction on $N$, the number of elements of the principal chain $\mathcal{P}(\Delta(X;\delta))$. Since $\delta\ne[m|n]$, there are at least two elements $\delta$ and $[m|n]$ in $\mathcal{P}(\Delta(X;\delta))$ obtained from principal chain algorithm \textbf{(G)}. 
     
     When $N=2$, we have $\xi_1=\delta,\ \xi_2=[m|n]$. The possibilities for $\delta$ are $\delta=[m-1|n-1]$, $[m-1|n]$, or $[m|n-1]$. In each case, it is easy to see that $e_0=e_0^*=1$, $\kappa_\delta(e_0)=2$ or $\lambda_\delta(e^*_0)=2$, and $\gamma_\delta=2$, hence $f_\delta(1)+f_\delta(2)=2$, which is equal to $\tau(\delta)=\deg\delta+\deg[m|n]=1+1=2$. 

    Now, suppose $N>2$ and let $\epsilon=[\tilde{a}_1,\dots,\tilde{a}_l|\tilde{b}_1,\dots,\tilde{b}_l]$ (where $l=r$ or $l=r-1$) be the element obtained from $\delta$ by principal chain algorithm \textbf{(G)}. Then $\epsilon\ne[m|n]$, $\tau(\epsilon)=\tau(\delta)-\deg\delta=\tau(\delta)-r$, and $\tau(\epsilon)=\sum_{j=1}^{\gamma_\epsilon}f_\epsilon(j)$ by induction hypothesis. We show 
    \[\tau(\epsilon)+r=\sum_{j=1}^{\gamma_\delta}f_\delta(j).\]
    Let $\delta=[\beta_0,\dots,\beta_s|\beta^*_0,\dots,\beta^*_t]$ be the block decomposition of $\delta$. There are three main cases to consider, each with their own subcases (these are the same cases in the proof of Lemma \ref{lem: (G) max of kappa, lambda for epsilon}). 

    $\,$

    \textbf{Case I:} Suppose $a_r<m$ and $b_r<n$.

    Then $l=r$, and $w=s$ in (\ref{equ: (G) row endpoints}) and $z=t$ in (\ref{equ: (G) column endpoints}). By Lemma \ref{lem: (G) max of kappa, lambda for epsilon}, $\gamma_\epsilon=\gamma_\delta-1$ where $\gamma_\delta=\max\{\kappa_\delta(e_i)\mid0\le i\le s\}\cup\{\lambda_\delta(e^*_i)\mid0\le i\le t\}$. Consider the following subcases.  
    \begin{itemize}
        \item If $\tilde{a}_r<m$ and $\tilde{b}_r<n$, then by Lemma \ref{lem: (G) kappa, lambda minus one}.(ii),
        \begin{align*}
            f_\epsilon(j) &= \max(\{e \mid e\in E(\epsilon),\ \kappa_\epsilon(e)\ge j\}\cup\{e^* \mid e^*\in E^*(\epsilon),\ \lambda_\epsilon(e^*)\ge j\}) \\
            &= \max(\{e_i,e_i-1\mid0\le i\le s,\ \kappa_\delta(e_i)\ge j+1\}\cup\{e^*_i,e^*_i-1\mid0\le i\le t,\ \lambda_\delta(e^*_i)\ge j+1\}) \\
            &= f_\delta(j+1).
        \end{align*}
        Since $f_\epsilon(1)=r$, it follows 
        \[r+\tau(\epsilon)=f_\delta(1)+\sum_{j=1}^{\gamma_\delta-1}f_\delta(j+1)=\sum_{j=1}^{\gamma_\delta}f_\delta(j).\]

        \item If $\tilde{a}_r=m$ and $\tilde{b}_r<n$, recall that $\kappa_\delta(e_s)=r+1$ and $\kappa_\epsilon(e_s)=r$. Then $f_\delta(j)=r$ for $1\le j\le r+1$, and $f_\epsilon(j)=r$ for $1\le j\le r$, so one has 
        \[\sum_{j=1}^{\gamma_\delta}f_\delta(j)=r(r+1)+\sum_{j=r+2}^{\gamma_\delta}f_\delta(j)\]
        and 
        \[\tau(\epsilon)=r^2+\sum_{j=r+1}^{\gamma_\delta-1}f_\delta(j+1),\]
        respectively. It follows $\sum_{j=1}^{\gamma_\delta}f_\delta(j)-\tau(\epsilon)=r$. 

        \item If $\tilde{a}_r<m$ and $\tilde{b}_r=n$, this is symmetric to the previous subcase.

        \item If $\tilde{a}_r=m$ and $\tilde{b}_r=n$, then $\kappa_\delta(e_s)=\lambda_\delta(e^*_t)=r+1$ and $\kappa_\epsilon(e_s)=\lambda_\epsilon(e^*_t)=r$. This situation is similar to the second bullet point above, hence the same conclusion follows. 
        \end{itemize}

    $\,$

    \textbf{Case II:} Suppose $a_r=m$ and $b_r<n$ (the case $a_r<m$ and $b_r=n$ is symmetric).

    Then $l=r$, and $w=s-1$ in (\ref{equ: (G) row endpoints}) and $z=t$ in (\ref{equ: (G) column endpoints}). By Lemma \ref{lem: (G) max of kappa, lambda for epsilon}, $\gamma_\epsilon=\gamma_\delta-1$ where $\gamma_\delta=\max(\{\kappa_\delta(e_i)\mid 0\le i\le s-1\}\cup\{\lambda_\delta(e^*_i)\mid 0\le i\le t\})$. We have seen in the proof of Lemma \ref{lem: (G) max of kappa, lambda for epsilon} Case II that when either $\tilde{b}_r<n$ or $\tilde{b}_r=n$, one has $\lambda_\delta(e^*_t)\ge r+1$. Thus, $f_\delta(j)=r$ for $1\le j\le r+1$, and hence \[\sum_{j=1}^{\gamma_\delta}f_\delta(j)=r(r+1)+\sum_{j=r+2}^{\gamma_\delta}f_\delta(j).\]
    Since $\kappa_\epsilon(e_s)=r$, then 
    \[\tau(\epsilon)=r^2+\sum_{j=r+1}^{\gamma_\delta-1}f_\delta(j+1)\]
    and it follows $\sum_{j=1}^{\gamma_\delta}f_\delta(j)-\tau(\epsilon)=r$. 
    
    $\,$

    \textbf{Case III:} Suppose $a_r=m$ and $b_r=n$. 
    
    Then $l=r-1$, and $w=s-1$ in (\ref{equ: (G) row endpoints}) and $z=t-1$ in (\ref{equ: (G) column endpoints}). By Lemma \ref{lem: (G) max of kappa, lambda for epsilon}, $\gamma_\epsilon=\gamma_\delta$. Since $\kappa_\delta(e_s)=\lambda_\delta(e^*_t)=r$, then 
    \[\sum_{j=1}^{\gamma_\delta}f_\delta(j)=r^2+\sum_{j=r+1}^{\gamma_\delta}f_\delta(j).\]
    Since $\epsilon$ is of size $r-1$, the maximal value $f_\epsilon(j)$ can have is $r-1$, which corresponds to the integers $\kappa_\epsilon(r-1)$ and $\lambda_\epsilon(r-1)$. 

    If $|\beta_s|\ge2$, then $\kappa_\epsilon(r-1)=r$. If $|\beta_s|=1$, then $a_{r-1}\le m-2$, and hence $\kappa_\epsilon(r-1)=m-a_{r-1}+r-2\ge r$. Similarly, if $|\beta^*_t|\ge2$ or $|\beta^*_t|=1$, then $\lambda_\epsilon(r-1)\ge r$. In either of these cases, one has $f_\epsilon(j)=r-1$ for $1\le j\le r$, so 
    \[\tau(\epsilon)=r(r-1)+\sum_{j=r+1}^{\gamma_\delta}f_\delta(j),\]
    where $f_\epsilon(j)=f_\delta(j)$ by Lemma \ref{lem: (G) kappa, lambda minus one}.(iii). It follows $\sum_{j=1}^{\gamma_\delta}f_\delta(j)-\tau(\epsilon)=r$.
    \end{proof}

By Proposition \ref{prop: ASL a-invariant} and Theorem \ref{thm: (G) principal chain weighted sum}, we immediately get the following. 

\begin{corollary}\label{cor: generic determinant a-invariant chain formula}
    Let $\delta=[a_1,\dots,a_r|b_1,\dots,b_r]\in\Delta(X)$ and $\delta=[\beta_0,\dots,\beta_s|\beta_0^*,\dots,\beta_t^*]$ be its block decomposition. The $a$-invariant of $R(X;\delta)$ satisfies  
    \[-a(R(X;\delta)) = \sum_{j=1}^\gamma f_\delta(j),\]
    where $\gamma=\gamma_\delta$ is (\ref{equ: (G) alternative maximum}) and $f_\delta(j)$ is (\ref{equ: (G) alternative f(j)}). 
\end{corollary}

%%%%%%%%%%%%%%%%%%%%%%%%%%%%%%%%%%%%%%%%%%%%%%%%%%%%%%%%%%%%%%%%%%%%%%%%
\subsection{Antisymmetric matrices} 
Let $X$ be an $n\times n$ antisymmetric matrix of indeterminates. 

\subsection*{Principal chain algorithm (A)}
Let $\pi=[a_1,\dots,a_{2t}]\in\Pi(X)$ and $\pi=[\beta_0,\dots,\beta_s]$ be its block decomposition. The join $\zeta\sqcup\eta$ of two elements $\zeta=[b_1,\dots,b_{2s}], \eta=[c_1,\dots,c_{2t}]$ in $\Pi(X;\pi)$ is $\zeta\sqcup\eta = \big[\max\{b_1,c_1\},\dots,\max\{b_{2s},c_{2s}\}\big]$ with $s\le t$.
% \[\zeta\sqcup\eta = \big[\max\{b_1,c_1\},\dots,\max\{b_{2s},c_{2s}\}\big] \enspace\text{with $s\le t$.}\]
We describe an algorithm that constructs the principal chain $\mathcal{P}(\Pi(X;\pi))=\xi_1,\dots,\xi_m$.
\begin{itemize}
    \item The only minimal element of the poset $\Pi(X;\pi)$ is $\pi$, hence $\xi_1=\pi$ is the first element of the chain $\mathcal{P}(\Pi(X;\pi))  $.

    \item Suppose $\xi_1,\dots,\xi_i$ is defined and $\xi_i\ne[n-1,n]$. Let $\xi_i=[\beta_0^{(i)},\dots,\beta_{s_i}^{(i)}]$ be the block decomposition of $\xi_i$, and set $u_i=s_i$ if the last two entries of $\xi_i$ are not $n-1$ and $n$, and $u_i=s_i-1$ otherwise. Increase the last entry of each $\beta_j^{(i)}$ by 1 for $0\le j\le u_i$. 

    \item If the last two entries of the block $\beta_{s_i}^{(i)}$ of $\xi_i$ is $n-1$ and $n$, delete both entries from $\xi_{i+1}$ if $\xi_{i+1}\ne[n-1|n]$, and continue the previous step. 

    \item The process terminates after a finite number of steps once one reaches $[n-1,n]$, which is the only maximal element of $\Pi(X;\pi)$, hence $\xi_m=[n-1,n]$. 
\end{itemize}

\begin{example}
    Let $n=10$, and $\pi=[1,2,5,6,7,9]\in\Pi(X)$. The principal chain of $\Pi(X;\pi)$ is 
    \begin{align*}
        \pi=\xi_1 &= [1,2,5,6,7,9], \\
        \xi_2 &= [1,\mathbf{3},5,6,\mathbf{8},\mathbf{10}], \\
        \xi_3 &= [\mathbf{2},\mathbf{4},5,\mathbf{7},\mathbf{9},10], \\
        \xi_4 &= [\mathbf{3},4,\mathbf{6},\mathbf{8}], \\
        \xi_5 &= [3,\mathbf{5},\mathbf{7},\mathbf{9}], \\
        \xi_6 &= [\mathbf{4},\mathbf{6},\mathbf{8},\mathbf{10}], \\
        \xi_7 &= [\mathbf{5},\mathbf{7},\mathbf{9},10], \\
        \xi_8 &= [\mathbf{6},\mathbf{8}], \\
        \xi_9 &= [\mathbf{7},\mathbf{9}], \\
        \xi_{10} &= [\mathbf{8},\mathbf{9}], \\
        \xi_{11} &= [\mathbf{9},10] 
    \end{align*}
    (boldface numbers are previous entries that increased by one).
\end{example}

Let $\pi=[a_1,\dots,a_{2t}]\in\Pi(X)$ and $\pi=[\beta_0,\dots,\beta_s]$ be its block decomposition. One then has $E(\pi)=\{e_i\mid 0\le i\le s\}$, where $e_s=2t$. Let $\epsilon=[\tilde{a}_1,\dots,\tilde{a}_{2l}]$ be the element obtained from $\pi$ by principal chain algorithm \textbf{(A)}, where $l=t$ or $l=t-1$, and
\[\tilde{a}_j=
    \begin{cases}
        a_j+1 & \text{if $a_{j+1}-a_j>1$,} \\
        a_j & \text{otherwise}.
    \end{cases}\]
The set of last indices of each block of $\epsilon$ is as follows:
If $a_{2t}<n$, then $l=t$ and
\begin{equation}\label{equ: (A) endpoints of epsilon 1}
    E(\epsilon) = \bigcup_{i=0}^s\{e_i\mid \text{$|\chi_i|\ge2$, or $|\chi_i|=1$ and $|\beta_{i+1}|=1$}\}\cup\{e_i-1 \mid |\beta_i|\ge2\}\cup\{2t\}.
\end{equation}
If $a_{2t}=n$ and $a_{2t-1}<n-1$, then $l=t$ and
\begin{equation}\label{equ: (A) endpoints of epsilon 2}
    E(\epsilon) = \bigcup_{i=0}^{s-1}\{e_i\mid \text{$|\chi_i|\ge2$, or $|\chi_i|=1$ and $|\beta_{i+1}|=1$ with $i\ne s-1$}\}\cup\{e_i-1 \mid |\beta_i|\ge2\}\cup\{2t\}.
\end{equation}
If $a_{2t}=n$ and $a_{2t-1}=n-1$, then $l=t-1$ and
\begin{equation}\label{equ: (A) endpoints of epsilon 3}
    E(\epsilon) = \bigcup_{i=0}^{s-1}\{e_i\mid\text{$|\chi_i|\ge2$, or $|\chi_i|=1$ and $|\beta_{i+1}|=1$}\}\cup\{e_i-1 \mid |\beta_i|\ge2\}\cup\{2t-2\}.
\end{equation}
Observe that for each $e\in E(\epsilon)$, one has $\tilde{a}_e=a_{e_i}+1$ for $e=e_i$, and $\tilde{a}_e=a_{e_i-1}$ for $e=e_i-1$, while $\tilde{a}_{2t}=n$ if and only if $a_{2t}=n$. 

We establish some preliminary lemmas.

\begin{lemma}\label{lem: (A) kappa's of epsilon's endpoints}
     Assume the setup of the paragraph above. For $e\in E(\epsilon)$, one has the following:
    \begin{itemize}
        \item [(i)] If $a_{2t}<n$, or $a_{2t}=n$ and $a_{2t-1}<n-1$, then $\kappa_\epsilon(e_i)=\kappa_\pi(e_i)-1$, $\kappa_\epsilon(e_i-1)=\kappa_\pi(e_i)-1$ for $0\le i\le s$.

        \item [(ii)] Suppose $a_{2t}=n$ and $a_{2t-1}<n-1$. If $\tilde{a}_{2t-1}=n-1$, then in addition one has $2t-1=\kappa_\pi(e_{s-1})-1$.

        \item [(iii)] Suppose $a_{2t}=n$ and $a_{2t-1}=n-1$. If $|\beta_s|=2$, then $\kappa_\epsilon(e_i)=\kappa_\pi(e_i)+1$, $\kappa_\epsilon(e_i-1)=\kappa_\pi(e_i)+1$ for $0\le i\le s-1$. If $|\beta_s|\ge3$, then in addition $\kappa_\epsilon(2t-2)=(2t-1)+1$. 
    \end{itemize}
\end{lemma}

\begin{proof}
    Recall $\kappa_\pi(e_i)=n-a_{e_i}+2e_i-2t$ for $0\le i\le s$, and $\kappa_\epsilon(e)=n-\tilde{a}_e+2e-2l$ for $e\in E(\epsilon)$.
    \begin{itemize}
        \item [(i)] Suppose $a_{2t}<n$. Then $l=t$, and $E(\epsilon)$ is (\ref{equ: (A) endpoints of epsilon 1}). Note that if $\tilde{a}_{2t}=n$, then $\kappa_\pi(e_s)=\kappa_\pi(2t)=2t$, hence 
        \begin{itemize}
            \item [$\bullet$] If $e=e_i$, then $\tilde{a}_e=a_{e_i}+1$ and hence $\kappa_\epsilon(e) = n-(a_{e_i}+1)+2e_i-2t=\kappa_\pi(e_i)-1$.
                
            \item [$\bullet$] If $e=e_i-1$, then $\tilde{a}_{e}=a_{e_i-1}$. Since $a_{e_i-1}$ and $a_{e_i}$ are consecutive integers, $a_{e_i-1}+1=a_{e_i}$, it follows that 
                \[\kappa_\epsilon(e) 
                    = n-a_{e_i-1}+2(e_i-1)-2t 
                    = n-(a_{e_i}-1)+2e_i-2-2t 
                    = \kappa_\pi(e_i)-1.\]
        \end{itemize}

        \item[(ii)] Suppose $a_{2t}=n$ and $a_{2t-1}<n-1$. When $\tilde{a}_{2t-1}=n-1$ and $e_{s-1}=2t-1\in E(\epsilon)$, which occurs when $a_{2t-1}=n-2$ and $|\chi_{s-1}|\ge2$, then $\kappa_\pi(e_{s-1})=2t \Rightarrow \kappa_\pi(e_{s-1})-1=2t-1$.

        \item[(iii)] Suppose $a_{2t}=n$ and $a_{2t-1}=n-1$. 
        
        Then $l=t-1$, and $E(\epsilon)$ is (\ref{equ: (A) endpoints of epsilon 3}). Let $e\in E(\epsilon)\setminus\{2t-2\}$.
        \begin{itemize}
            \item [$\bullet$] If $e=e_i$, then $\tilde{a}_e=a_{e_i}+1$, and $\kappa_\epsilon(e)=n-(a_{e_i}+1)+2e_i-2(t-1)=\kappa_\pi(e_i)+1$.
                    
            \item [$\bullet$] If $e=e_i-1$, then $\tilde{a}_e=a_{e_i-1}$, and since $a_{e_i}=a_{e_i-1}+1$, one has
            \[\kappa_\epsilon(e) = n-a_{e_i-1}+2(e_i-1)-2(t-1) 
                    = n-(a_{e_i}-1)+2e_i-2t
                    = \kappa_\pi(e_i)+1.\]

            \item [$\bullet$] Now, let $e=2t-2$. If $|\beta_s|=2$, then $e_{s-1}=2t-2$ and we have seen previously that $\kappa_\epsilon(e_{s-1})=\kappa_\pi(e_{s-1})+1$. If $|\beta_s|\ge3$, then $\tilde{a}_{2t-2}=n-2$, and it follows $\kappa_\epsilon(2t-2)=n-(n-2)+2(2t-2)-(2t-2)=(2t-1)+1$.
        \end{itemize}
    \end{itemize}
\end{proof}

Recall the maximum in (\ref{equ: (A) max/min general integers}) for integers $z_i=\kappa_\pi(e_i)$, $z=2t-1$ is
\begin{equation}\label{equ: (A) alternative maximum}
    \kappa_\pi = \max(\{\kappa_\pi(e_i)\mid 0\le i\le u\}\cup\{2t-1\mid\text{if $a_{2t}=n$ and $a_{2t-1}=n-1$}\}),
\end{equation}
where $u=s$ if $a_{2t}<n$, and $u=s-1$ if $a_{2t}=n$.

\begin{lemma}\label{lem: (A) max of epsilon set}
    Continue the same setup of Lemma \ref{lem: (A) kappa's of epsilon's endpoints}. Then
            \[
            \kappa_\epsilon = 
            \begin{cases}
                \kappa_\pi-1 & \text{if $a_{2t}<n$, or $a_{2t}=n$ and $a_{2t-1}<n-1$}, \\
                \kappa_\pi+1 & \text{if $a_{2t}=n$ and $a_{2t-1}=n-1$.}
            \end{cases}
            \]
\end{lemma}

\begin{proof}
    \textbf{Case I:} Suppose $a_{2t}<n$. 
    
    Then $l=t$, $\kappa_\pi=\max\{\kappa_\pi(e_i)\mid 0\le i\le s\}$, and $E(\epsilon)$ is as in (\ref{equ: (A) endpoints of epsilon 1}). There are two possibilities for the last two entries of $\epsilon$ to consider.
    \begin{itemize}
        \item If $\tilde{a}_{2t}<n$, then by Lemma \ref{lem: (A) kappa's of epsilon's endpoints}, $\kappa_\epsilon(e_i)=\kappa_\pi(e_i)-1, \kappa_\epsilon(e_i-1)=\kappa_\pi(e_i)-1$ for $0\le i\le s$, so it follows $\kappa_\epsilon=\max\{\kappa_\epsilon(e)\mid e\in E(\epsilon)\}=\kappa_\pi-1$.

        \item If $\tilde{a}_{2t}=n$ and $\tilde{a}_{2t-1}<n-1$, then $a_{2t}=n-1$, hence $\kappa_\pi(e_s)=\kappa_\pi(2t)=2t+1$. Since $2t-1\in E(\epsilon)$, we determine $\kappa_\epsilon(2t-1)$. 
        
        If $|\beta_s|=1$, then $e_{s-1}=2t-1$ and $\tilde{a}_{2t-1}\le n-2 \Rightarrow a_{2t-1}\le n-3$, hence
        \[\kappa_\pi(e_{s-1})=n-a_{2t-1}+2(2t-1)-2t\ge 2t+1=\kappa_\pi(e_s).\]
        Thus, we may drop $\kappa_\pi(e_s)$ from $\kappa_\pi$, and it follows $\kappa_\epsilon=\kappa_\pi-1$.

        If $|\beta_s|\ge2$, then $e_s-1=2t-1$ and we have seen before $\kappa_\epsilon(e_s-1)=\kappa_\pi(e_s)-1$. It follows $\kappa_\epsilon=\kappa_\pi-1$.
    \end{itemize}

    $\,$

    \textbf{Case II:} Suppose $a_{2t}=n$ and $a_{2t-1}<n-1$. 
    
    Then $l=t$, $\kappa_\pi=\max\{\kappa_\pi(e_i)\mid 0\le i\le s-1\}$, and $E(\epsilon)$ is as in (\ref{equ: (A) endpoints of epsilon 2}).
    \begin{itemize}
        \item If $\tilde{a}_{2t}=n$ and $\tilde{a}_{2t-1}<n-1$, then by Lemma \ref{lem: (A) kappa's of epsilon's endpoints} it follows $\kappa_\epsilon=\max\{\kappa_\epsilon(e)\mid e\in E(\epsilon)\setminus\{2t\}\}=\kappa_\pi-1$. 
        
        \item If $\tilde{a}_{2t}=n$ and $\tilde{a}_{2t-1}=n-1$, then $\kappa_\epsilon=\max\{\kappa_\epsilon(e), 2t-1\mid e\in E(\epsilon)\setminus\{2t\}\}$. By Lemma \ref{lem: (A) kappa's of epsilon's endpoints}.(ii), $2t-1=\kappa_\pi(e_{s-1})-1$, and it follows 
        \[\kappa_\epsilon=\max\{\kappa_\pi(e_i)-1,\kappa_\pi(e_{s-1})-1\mid 0\le i\le s-1\}=\kappa_\pi-1.\]
    \end{itemize}

    \textbf{Case III:} Suppose $a_{2t}=n$ and $a_{2t-1}=n-1$. 

    Then $l=t-1$, $\kappa_\pi=\max\{\kappa_\pi(e_i), 2t-1\mid 0\le i\le s-1\}$, and $E(\epsilon)$ is as in (\ref{equ: (A) endpoints of epsilon 3}). 
    \begin{itemize}
        \item If $|\beta_s|\ge3$, then $\kappa_\epsilon(2t-2)=(2t-1)+1$ and by Lemma \ref{lem: (A) kappa's of epsilon's endpoints}, $\kappa_\epsilon=\kappa_\pi+1$. 

        \item If $|\beta_s|=2$, then $e_{s-1}=2t-2$ and $a_{2t-2}\le n-3$, hence
        \[\kappa_\pi(e_{s-1}) = n-a_{2t-2}+2(2t-2)-2t 
            \ge 2t-1.\]
        Thus, we may drop $2t-1$ from $\kappa_\pi$, i.e., $\kappa_\pi=\max\{\kappa_\pi(e_i)\mid0\le i\le s-1\}$. In addition, one has $\kappa_\epsilon(2t-2)=\kappa_\epsilon(e_{s-1})=\kappa_{s-1}+1$, and it follows $\kappa_\epsilon=\kappa_\pi+1$.
    \end{itemize}
\end{proof}

Let $\pi=[a_1,\dots,a_{2t}]\in\Pi(X)$, and $\mathcal{P}(\Pi(X;\pi)) = \xi_1,\dots,\xi_m$ be the sequence of elements obtained from principal chain algorithm \textbf{(A)}. Denote $\tau(\pi):=\sum_{i=1}^m\deg\xi_i$.

For each $1\le j\le \kappa_\pi$, let 
\[h_\pi(j) = \max\{\lceil e_i/2\rceil \mid 0\le i\le u,\ \kappa_\pi(e_i)\ge j\}, \enspace\text{and}\]
\begin{equation}\label{equ: (A) alternative f(j)}
    f_\pi(j) = \begin{cases}
                h_\pi(j) & \text{if $a_{2t}<n$, or $a_{2t}=n$ and $a_{2t-1}<n-1$}, \\
                \max\{h_\pi(j), t \mid 2t-1\ge j\} & \text{if $a_{2t}=n$ and $a_{2t-1}=n-1$}, 
                \end{cases}
\end{equation}
which is (\ref{equ: (A) function f(j), general integers}) with $z_i=\kappa_\pi(e_i)$ for $0\le i\le u$, and $z=2t-1$.

\begin{theorem}\label{thm: (A) principal chain weighted sum}
    Let $\pi=[a_1,\dots,a_{2t}]\in\Pi(X)$, with $\pi\ne[n-1,n]$. Then
    \[\tau(\pi)=\sum_{j=1}^{\kappa_\pi}f_\pi(j).\] 
\end{theorem}

\begin{proof}
    We prove by induction on the length $m$ of the principal chain $\mathcal{P}(\Pi(X;\pi))$. Since $\pi\ne[n-1,n]$, there are at least two elements $\pi$ and $[n-1,n]$ of $\mathcal{P}(\Pi(X;\pi))$ obtained from principal chain algorithm \textbf{(A)}. 
    
    We begin with case $m=2$, so $\xi_1=\pi$ and $\xi_2=[n-1,n]$. We must have $\pi=[n-2,n]=[\beta_0,\beta_1]$, so $e_0=1$, $\kappa_\pi=\kappa_\pi(e_0)=2$, and hence $f_\pi(1)=f_\pi(2)=\lceil e_0/2\rceil=1$. Thus $f_\pi(1)+f_\pi(2)=2$, which is equal to $\tau(\pi)=\deg\xi_1+\deg\xi_2=1+1=2$.

    Next, suppose $m>2$ and let $\epsilon=[\tilde{a}_1,\dots,\tilde{a}_{2l}]$ (where $l=t$ or $l=t-1$) be the next element obtained from $\pi$ by principal chain algorithm \textbf{(A)}. Then $\pi\ne[n-1,n]$, $\tau(\epsilon)=\tau(\pi)-\deg\pi=\tau(\pi)-t$, and $\tau(\epsilon) = \sum_{j=1}^{\kappa_\epsilon} f_\epsilon(j)$ by induction hypothesis. We show 
    \[t+\tau(\epsilon)=\sum_{j=1}^{\kappa_\pi} f_\pi(j).\]
    Let $\pi=[\beta_0,\dots,\beta_s]$ be the block decomposition of $\pi$. There are three main cases to consider, each with their own subcases (these are the same cases that appear in the proof of Lemma \ref{lem: (A) max of epsilon set}). 

    $\,$

    \textbf{Case I:} Suppose $a_{2t}<n$. 

    Then $l=t$, $E(\pi)=\{e_i\mid 0\le i\le s\}$, and $E(\epsilon)$ is (\ref{equ: (A) endpoints of epsilon 1}). By Lemma \ref{lem: (A) max of epsilon set}, $\kappa_\epsilon=\kappa_\pi-1$ where $\kappa_\pi=\max\{\kappa_\pi(e_i)\mid 0\le i\le s\}$. Furthermore, for each $1\le j\le\kappa_\pi$, one has 
    \[f_\pi(j)=h_\pi(j)=\max\{\lceil e_i/2\rceil \mid 0\le i\le s,\ \kappa_\pi(e_i)\ge j\}.\]
    There are two possibilities of $\epsilon$ to consider.
    \begin{itemize}
        \item If $\tilde{a}_{2t}<n$, then $f_\epsilon(j)=h_\epsilon(j)$ for $1\le j\le\kappa_\pi-1$. By Lemma \ref{lem: (A) kappa's of epsilon's endpoints},
        \begin{align*}
            f_\epsilon(j) &= \max\{\lceil e/2\rceil \mid e\in E(\epsilon),\ \kappa_\epsilon(e)\ge j\} \\
            &= \max\{\lceil e_i/2\rceil, \lceil e_i-1/2\rceil \mid 0\le i\le s,\ \kappa_\pi(e_i)\ge j+1\} \\
            &= f_\pi(j+1),
        \end{align*}
        for $1\le j\le\kappa_\pi-1$. Since $t=f_\pi(1)$, it follows 
        \[t+\tau(\epsilon)=f_\pi(1)+\sum_{j=1}^{\kappa_\pi-1}f_\pi(j+1)=\sum_{j=1}^{\kappa_\pi}f_\pi(j).\]
    
        \item If $\tilde{a}_{2t}=n$ and $\tilde{a}_{2t-1}<n-1$, then consider the following cases.

        If $|\beta_s|=1$, then since $\kappa_\pi(e_{s-1})\ge\kappa_\pi(e_s)$, we have seen $\kappa_\pi=\max\{\kappa_\pi(e_i)\mid 0\le i\le s-1\}$. By Lemma \ref{lem: (A) kappa's of epsilon's endpoints}, $\kappa_\epsilon(e_i)=\kappa_\pi(e_i)-1$, $\kappa_\epsilon(e_i-1)=\kappa_\pi(e_i)-1$ for $0\le i\le s-1$, and the same conclusion follows.

        If $|\beta_s|\ge2$, then $\kappa_\epsilon(e_i)=\kappa_\pi(e_i)-1$, $\kappa_\epsilon(e_i-1)=\kappa_\pi(e_i)-1$ for $0\le i\le s$.

        In both cases, the argument is the same as the previous bullet point. 
    \end{itemize}

    $\,$

    \textbf{Case II:} Suppose $a_{2t}=n$ and $a_{2t-1}<n-1$. 

    Then $l=t$, $E(\pi)=\{e_i\mid 0\le i\le s-1\}$, and $E(\epsilon)$ is (\ref{equ: (A) endpoints of epsilon 2}). By Lemma \ref{lem: (A) max of epsilon set}, $\kappa_\epsilon=\kappa_\pi-1$ where $\kappa_\pi=\max\{\kappa_\pi(e_i)\mid 0\le i\le s-1\}$. For each $1\le j\le\kappa_\pi$, one has 
    \[f_\pi(j)=h_\pi(j)=\max\{\lceil e_i/2\rceil \mid 0\le i\le s-1,\ \kappa_\pi(e_i)\ge j\}.\]
    Consider the following subcases.
    \begin{itemize}
        \item If $\tilde{a}_{2t}=n$ and $\tilde{a}_{2t-1}<n-1$, the argument is the same as the first bullet point of Case I above. 

        \item If $\tilde{a}_{2t}=n$ and $\tilde{a}_{2t-1}=n-1$, then $a_{2t-1}=n-2$. Thus, $\kappa_\pi(e_{s-1})=2t$, which is associated to $\lceil e_{s-1}/2\rceil=\lceil(2t-1)/2\rceil=t$, hence 
        \[\sum_{j=1}^{\kappa_\pi}f_\pi(j) = 2t^2+\sum_{j=2t+1}^{\kappa_\pi}f_\pi(j).\]
        On the other hand, $f_\epsilon(j)=\max\{h_\epsilon(j), t \mid 2t-1\ge j\}$, where $h_\epsilon(j)=\max\{\lceil e/2\rceil \mid e\in E(\epsilon)\setminus\{2t\},\ \kappa_\epsilon(e)\ge j\}=f_\pi(j+1)$ by Lemma \ref{lem: (A) kappa's of epsilon's endpoints}, hence
        \[\tau(\epsilon)=t(2t-1)+\sum_{j=2t+1}^{\kappa_\pi-1}f_\pi(j+1).\]
        It follows $\sum_{j=1}^{\kappa_\pi}f_\pi(j)-\tau(\epsilon)=t$. 
    \end{itemize}

    $\,$

    \textbf{Case III:} Suppose $a_{2t}=n$ and $a_{2t-1}=n-1$. 

    Then $l=t-1$, $E(\pi)=\{e_i\mid 0\le i\le s-1\}$, and $E(\epsilon)$ is (\ref{equ: (A) endpoints of epsilon 3}). By Lemma \ref{lem: (A) max of epsilon set}, $\kappa_\epsilon=\kappa_\pi+1$ where $\kappa_\pi=\max\{\kappa_\pi(e_i), 2t-1\mid 0\le i\le s-1\}$. For each $1\le j\le\kappa_\pi$, one has $f_\pi(j)=\max\{h_\pi(j), t \mid 2t-1\ge j\}$, where $h_\pi(j)=\max\{\lceil e_i/2\rceil \mid 0\le i\le s-1,\ \kappa_\pi(e_i)\ge j\}$, hence 
    \[\sum_{j=1}^{\kappa_\pi}f_\pi(j)=t(2t-1)+\sum_{j=2t}^{\kappa_\pi}h_\pi(j).\]
    We have $f_\epsilon(j)=h_\epsilon(j)=\max\{\lceil e/2\rceil \mid e\in E(\epsilon),\ \kappa_\epsilon(e)\ge j\}$. Note that the maximal value of $f_\epsilon(j)$ in this case is $t-1$. By Lemma \ref{lem: (A) kappa's of epsilon's endpoints}, we have $\kappa_\epsilon(e_i)=\kappa_\pi(e_i)+1$, $\kappa_\epsilon(e_i-1)=\kappa_\pi(e_i)+1$ for $0\le i\le s-1$. There are two subcases to consider. 
    \begin{itemize}
        \item If $|\beta_s|\ge3$, then $\kappa_\epsilon(2t-2)=2t$, which corresponds to $\lceil (2t-2)/2\rceil=t-1$. Then $f_\epsilon(j)=t-1$ for $1\le j\le 2t$, and 
        \begin{align*}
             f_\epsilon(j) &= \max\{\lceil e/2\rceil \mid e\in E(\epsilon)\setminus\{2t-2\},\ \kappa_\epsilon(e)\ge j\} \\
             &= \max\{\lceil e_i/2\rceil \mid 0\le i\le s-1,\ \kappa_\pi(e_i)\ge j-1\} \\
             &= h_\pi(j-1)
         \end{align*}
        for $2t+1\le j\le \kappa_\pi+1$. Therefore, 
        \[\tau(\epsilon)=2t(t-1)+\sum_{j=2t+1}^{\kappa_\pi+1}h_\pi(j-1),\]
        and it follows $\sum_{j=1}^{\kappa_\pi}f_\pi(j)-\tau(\epsilon)=t$.

        $\,$

        \item If $|\beta_s|=2$, then $e_{s-1}=2t-2$ and $\lceil e_{s-1}/2\rceil=t-1$, which is associated to $\kappa_\pi(e_{s-1})$ where $\kappa_\pi(e_{s-1})\ge 2t-1$. By Lemma \ref{lem: (A) kappa's of epsilon's endpoints}, 
        \[f_\epsilon(j)=\max\{\lceil e_i/2\rceil \mid 0\le i\le s-1,\ \kappa_\pi(e_i)\ge j-1\}=h_\pi(j-1).\]
        For integers $j$ such that $2t-1\ge j \Leftrightarrow \kappa_\pi(e_{s-1})\ge j$, one has $f_\epsilon(j)=t-1$ for $1\le j\le 2t-1$, and $f_\epsilon(j)=h_\pi(j-1)$ for $2t\le j\le \kappa_\pi$. Reindexing $m=j-1$, and noting that $h_\pi(0)=t-1$, one has
        \begin{align*}
            \tau(\epsilon) = \sum_{j=1}^{\kappa_\pi+1}f_\epsilon(j) = \sum_{m=0}^{\kappa_\pi}h_\pi(m) 
            &= (t-1)+(2t-1)(t-1)+\sum_{m=2t}^{\kappa_\pi}h_\pi(m) \\
            &= 2t(t-1)+\sum_{m=2t}^{\kappa_\pi}h_\pi(m).
        \end{align*}
        Therefore, $\sum_{j=1}^{\kappa_\pi}f_\pi(j)-\tau(\epsilon)=t(2t-1)-2t(t-1)=t$.
    \end{itemize}
\end{proof}

One immediately obtains the following from Proposition \ref{prop: ASL a-invariant} and Theorem \ref{thm: (A) principal chain weighted sum}.

\begin{corollary}\label{cor: (A) a-invariant pfaffian}
    Let $\pi=[a_1,\dots,a_{2t}]\in\Pi(X)$ and $\pi=[\beta_0,\dots,\beta_s]$ be its block decomposition. The $a$-invariant of $R(X;\pi)$ satisfies 
    \[-a(R(X;\pi))=\sum_{j=1}^\kappa f_\pi(j),\]
    where $\kappa=\kappa_\pi$ is (\ref{equ: (A) alternative maximum}) and $f_\pi(j)$ is (\ref{equ: (A) alternative f(j)}). 
\end{corollary}

%%%%%%%%%%%%%%%%%%%%%%%%%%%%%%%%%%%%%%%%%%%%%%%%%%%%%%%%%%%%%%%%%%%%%%
\subsection{Symmetric matrices}
Let $X$ be an $n\times n$ symmetric matrix of indeterminates. 

\subsection*{Principal chain algorithm (S)}
Let $\alpha=\{a_1,\dots,a_t\}\in H_n$ and $\alpha=[\beta_1,\dots,\beta_r]$ be its block decomposition. The join $\zeta\sqcup\eta$ of two elements $\zeta=\{b_1,\dots,b_s\}, \eta=\{c_1,\dots,c_t\}$ in $H_n$ is $\zeta\sqcup\eta=\big[\max\{b_1,c_1\},\dots,\max\{b_s,c_s\}\big]$ with $s\le t$. Using Definition \ref{def: doset principal chain}, we describe an algorithm that constructs the principal chain $\mathcal{P}(\Delta(X;\alpha))=[\alpha_1|\alpha_2],\dots,[\alpha_{2l-1}|\alpha_{2l}]$ as follows:

\begin{itemize}
    \item  Set $\alpha_1=\alpha$, which is the only minimal element of the poset $H_n\setminus\Omega_\alpha$. Increase the last entry of each block $\beta_j$ for $1\le j\le r$ of $\alpha$ by 1. One obtains $\alpha_2$ in $H_n$ by Definition \ref{def: doset principal chain}, hence $[\alpha_1|\alpha_2]$ is the first element of $\mathcal{P}(\Delta(X;\alpha))$.

    \item Suppose $[\alpha_1|\alpha_2],\dots,[\alpha_{2i-1}|\alpha_{2i}]$ is defined, and $[\alpha_{2i-1}|\alpha_{2i}]\ne[n-1|n],[n|n]$. Let $\alpha_{2i}=[\mu_1^{(i)},\dots,\mu_{r_i}^{(i)}]$ be the block decomposition of the set of column indices $\alpha_{2i}\in H_n$. Set $u_i=r_i$ if the last entry of $\mu_{r_i}^{(i)}$ is not $n$ and $u_i=r_i-1$ otherwise. Increase the last entry of each $\mu_j^{(i)}$ by 1 for $1\le j\le u_i$, and delete the last entry of $\mu_{r_i}^{(i)}$ if it is $n$. 

    \item By Definition \ref{def: doset principal chain}, one obtains the set of row indices $\alpha_{2i+1}$ of the next doset minor in the principal chain from $\alpha_{2i}$ in the previous step. Let $\alpha_{2i+1}=[\nu_1^{(i+1)},\dots,\nu_{s_{i+1}}^{(i+1)}]$ be its block decomposition and set $v_{i+1}=s_{i+1}$ if the last entry of the block $\nu_{s_{i+1}}^{(i+1)}$ is not $n$ and $v_{i+1}=s_{i+1}-1$ otherwise. Increase the last entry of each $\nu_j^{(i+1)}$ by 1 for $1\le j\le v_{i+1}$.

    \item This process stops after a finite number of steps until one reaches 
    \[[\alpha_{2l-1}|\alpha_{2l}]=[n-1|n],\text{or $[n|n]$},\]
    which is the last element of $\mathcal{P}(\Delta(X;\alpha))$.
\end{itemize}

\begin{example}
    Suppose $n=8$ and $\alpha=\alpha_1=\{1,2,3,5,6\}$. The principal chain of $\Delta(X;\alpha)$ is 
    \begin{align*}
        [\alpha_1\mid\alpha_2] &= [1,\ 2,\ 3,\ 5,\ 6 \mid 1,\ 2,\ \mathbf{4},\ 5,\ \mathbf{7}], \\
        [\alpha_3\mid\alpha_4] &= [1,\ \mathbf{3},\ 4,\ \mathbf{6},\ \mathbf{8} \mid \mathbf{2},\ 3,\ \mathbf{5},\ \mathbf{7},\ 8], \\
        [\alpha_5\mid\alpha_6] &= [2,\ \mathbf{4},\ \mathbf{6},\ 7 \mid \mathbf{3},\ \mathbf{5},\ 6,\ \mathbf{8}], \\
        [\alpha_7\mid\alpha_8] &= [\mathbf{4},\ 5,\ \mathbf{7} \mid 4,\ \mathbf{6},\ \mathbf{8}], \\
        [\alpha_9\mid\alpha_{10}] &= [\mathbf{5},\ \mathbf{7} \mid \mathbf{6},\ \mathbf{8}], \\
        [\alpha_{11}\mid\alpha_{12}] &= [\mathbf{7} \mid \mathbf{8}]
    \end{align*}
    (boldface number are previous entries that increased by one).    
\end{example}

We introduce some preliminary lemmas, the first of which is straightforward to prove.

\begin{lemma}\label{lem: increase by 1 or 2}
    Let $a\in\{1,2,\dots,n\}$. Then
    \begin{enumerate}
        \item[(i)] 
        \[\left\lfloor\frac{n-(a+2)}{2}\right\rfloor = \left\lfloor\frac{n-a}{2}\right\rfloor-1, \enspace\text{and}\]

        \item[(ii)] 
        \[\left\lfloor\frac{n-(a+1)}{2}\right\rfloor = 
        \begin{cases}
            \left\lfloor\frac{n-a}{2}\right\rfloor-1 & \text{if $n-a\equiv0\Mod{2}$,} \\
            \left\lfloor\frac{n-a}{2}\right\rfloor & \text{if $n-a\not\equiv0\Mod{2}$.}
        \end{cases}\]
    \end{enumerate}
\end{lemma}

%%%%%%%%%%%%%%%%%%%%%%%%%%%%%%%%%%%%%%%%%%%%%%%%%%%%%%%
\iffalse
\begin{proof}
    \begin{enumerate}
        \item [(i)] One has
        \[\left\lfloor\frac{n-(a+2)}{2}\right\rfloor = \left\lfloor\frac{n-a}{2}-1\right\rfloor= \left\lfloor\frac{n-a}{2}\right\rfloor-1.\]
    
        \item [(ii)] If $n-a\equiv0\Mod{2}$, then $n-a=2k$ for some $k\in\Z$, and it follows that
        \[\left\lfloor\frac{n-(a+1)}{2}\right\rfloor = \left\lfloor k-\frac{1}{2}\right\rfloor=k-\left\lceil\frac{1}{2}\right\rceil=k-1=\left\lfloor\frac{n-a}{2}\right\rfloor-1.\]
        
        If $n-a\not\equiv0\Mod{2}$, then $n-a=2k+1$ for some $k\in\Z$. One has $\left\lfloor\frac{n-(a+1)}{2}\right\rfloor=k$ and $\left\lfloor\frac{n-a}{2}\right\rfloor=\left\lfloor k+\frac{1}{2}\right\rfloor=k$.
    \end{enumerate}
\end{proof}
\fi
%%%%%%%%%%%%%%%%%%%%%%%%%%%%%%%%%%%%%%%%%%%%%%%%%%%%%%

$\,$

Let $\alpha=\{a_1,\dots,a_t\}\in H_n$, and set the following notations:
\begin{equation}
    M(\alpha,m):=\left\lfloor\frac{n-a_m}{2}\right\rfloor+m,
\end{equation}
for $1\le m\le t$, and
\begin{equation}
    M_i(\alpha) := \max\big\{M(\alpha,m)\mid i\le m\le t\big\}
\end{equation}
for $1\le i\le t$.

\begin{lemma}\label{lem: maximum of blocks}
    If $\alpha=\{a_1,a_2,\dots,a_r\}$ is a block of consecutive integers with $1\le a_1<a_2<\cdots<a_r\le n$, then $M(\alpha,r)\ge\cdots\ge M(\alpha,2)\ge M(\alpha,1)$. In particular, $M_i(\alpha) = M(\alpha,r)$ for $1\le i\le r$.
\end{lemma}

\begin{proof}
    For $0\le i\le r-1$, it is enough to show $M(\alpha,i+1)\ge M(\alpha,i)$. Since $\alpha$ is a block of consecutive integers, $a_{i+1}=a_i+1$ for each $i$. Then $M(\alpha,i+1)=\lfloor(n-(a_i+1))/2\rfloor+(i+1)$, and by Lemma \ref{lem: increase by 1 or 2}.(ii),
    \[M(\alpha,i+1) = 
        \begin{cases}
            \left\lfloor(n-a_i)/2\right\rfloor+i & \text{if $n-a_i\equiv0\Mod{2}$,} \\
            \left\lfloor(n-a_i)/2\right\rfloor+(i+1) & \text{if $n-a_i\not\equiv0\Mod{2}$.}
        \end{cases}\]
    Therefore, it follows $M(\alpha,i+1)\ge M(\alpha,i)$. The second statement is now obvious. 
\end{proof}

Let $\epsilon=\{b_1,\dots,b_u\}\in H_n$ be the set of row indices of a doset minor obtained from $\alpha$ by principal chain algorithm \textbf{(S)}, where $u=t$ if $a_t<n$, and $u=t-1$ if $a_t=n$. Then $\alpha_1=\alpha$ and $\alpha_3=\epsilon$. Let $\alpha=[\beta_1,\dots,\beta_r]$ be the block decomposition of $\alpha$, where $\beta_j=a_{k(j-1)+1},\dots,a_{k(j)}$ for $1\le j\le r$. Let $e_j:=k(j)$ denote the last entry of the block $\beta_j$ of $\alpha$, for $1\le j\le r$, and let $E(\alpha):=\{e_j\mid1\le j\le r\}$ be the set of the last index of each block $\beta_j$ of $\alpha$. By the principal chain algorithm \textbf{(S)}, $\epsilon$ is obtained from $\alpha$ by increasing the last entry $a_{e_j}$ of each block $\beta_j$ by at most 2, and the second to last entry $a_{e_j-1}$ of $\beta_j$ by at most 1 if $|\beta_j|\ge2$, while all other entries of $\alpha$ remain the same. Therefore, $b_{e_j}\in\{a_{e_j}+1,\ a_{e_j}+2\}$ and $b_{e_j-1}\in\{a_{e_j-1}+1,a_{e_j-1}\}$ for $1\le j\le r$. 
    
\begin{lemma}\label{lem: (S) max epsilon drcrease by one}
    Continue the set up and notations of the previous paragraph. For each $1\le i\le t$, one has $M_i(\epsilon) = M_i(\alpha)-1$.
\end{lemma}

\begin{proof}
    By Lemma \ref{lem: maximum of blocks}, for each $1\le i\le t$, one has
    \[M_i(\alpha) = \max\big\{M(\alpha,e_j)\mid e_j\ge i,\ 1\le j\le r\big\},\]
    i.e., $M_i(\alpha)$ only depends on the last entry of each block $\beta_j$ to the right of the $i$-th entry of $\alpha$. 

    Recall that for each $e_j\in E(\alpha)$, the corresponding entry of $\epsilon$ is $b_{e_j}\in\{a_{e_j}+1,\ a_{e_j}+2\}$, so by Lemma \ref{lem: increase by 1 or 2} one has the following possibilities:
    \begin{itemize}
        \item If $b_{e_j}=a_{e_j}+2$, then $M(\epsilon,e_j)=M(\alpha,e_j)-1$.

        \item If $b_{e_j}=a_{e_j}+1$, then 
        \[M(\epsilon,e_j) =
            \begin{cases}
                M(\alpha,e_j)-1 & \text{if $n-a_{e_j}\equiv0\Mod{2}$}, \\
                M(\alpha,e_j) & \text{if $n-a_{e_j}\not\equiv0\Mod{2}$.}
            \end{cases}\] 
    \end{itemize}
    From this it follows,
    \begin{align*}
        M_i(\epsilon)+1 &= \max\big\{M(\epsilon,m)+1\mid i\le m\le t\big\} \\
        &\ge \max\big\{M(\epsilon,e_j)+1\mid e_j\ge i,\ 1\le j\le r\big\} \\
        &= \max\big\{M(\alpha,e_j), M(\alpha,e_j)+1 \mid e_j\ge i,\ 1\le j\le r\big\} \\
        &\ge M_i(\alpha).
    \end{align*}
    Therefore, $M_i(\epsilon)\ge M_i(\alpha)-1$ for each $i$.

    Next, we show $M_i(\epsilon)\le M_i(\alpha)-1$. By Lemma \ref{lem: maximum of blocks}, 
    \[M_i(\epsilon)=\max\{M(\epsilon,e)\mid e\ge i,\ e\in E(\epsilon)\},\]
    where $E(\epsilon)$ is the set of the last index of each block of $\epsilon$. The possible indices $E(\epsilon)$ contain are among $e_j$, $e_j-1$, $e_j-2$ for $1\le j\le r$. We show for each $e\in E(\epsilon)$ there exists an $e'\in E(\alpha)$ such that $M(\epsilon,e)\le M(\alpha,e')-1$.

    (1) If $e=e_j-2$, then $b_e=a_{e_j-2}$. Since $a_{e_j}=a_{e_j-2}+2$, one has $b_e=a_{e_j}-2$, and 
    \begin{align*}
        M(\epsilon,e) = \left\lfloor\frac{n-(a_{e_j}-2)}{2}\right\rfloor+(e_j-2) 
        = \left\lfloor\frac{n-a_{e_j}}{2}+1\right\rfloor+e_j-2
        = M(\alpha,e_j)-1.
    \end{align*}

    (2) If $e=e_j-1$, then $b_e\in\{a_{e_j-1}+1,a_{e_j-1}\}$.
    \begin{itemize}
        \item If $b_e=a_{e_j-1}+1$, note that $a_{e_j}=a_{e_j-1}+1$. Then
        \[M(\epsilon,e) = \left\lfloor\frac{n-(a_{e_j-1}+1)}{2}\right\rfloor+(e_j-1) = \left\lfloor\frac{n-a_{e_j}}{2}\right\rfloor+e_j-1 = M(\alpha,e_j)-1.\]
        
        \item If $b_e=a_{e_j-1}$, this only happens when $j=r$ (so $e_r=t$) and $u=t-1$ (that is $a_t=n$), hence $b_e=a_{t-1}=n-1$. Since $M(\alpha,t)=t$, one has
        \[M(\epsilon,e) = \left\lfloor\frac{n-a_{t-1}}{2}\right\rfloor+(t-1) = \left\lfloor\frac{1}{2}\right\rfloor+(t-1) = M(\alpha,t)-1.\]
    \end{itemize}

    (3) If $e=e_j$, then $b_e\in\{a_{e_j}+2,a_{e_j}+1\}$.
    \begin{itemize}
        \item If $b_e=a_{e_j}+2$, then $M(\epsilon,e)=M(\alpha,e_j)-1$ by Lemma \ref{lem: increase by 1 or 2}.

        \item If $b_e=a_{e_j}+1$, then $M(\epsilon,e)=M(\alpha,e_j)-1$ when $n-a_{e_j}\equiv0\Mod{2}$, by Lemma \ref{lem: increase by 1 or 2}.(i). 
        
        Now suppose $n-a_{e_j}\not\equiv0\Mod{2}$. By Lemma \ref{lem: increase by 1 or 2}, $M(\epsilon,e_j)=M(\alpha,e_j)$. Observe that for $b_{e_j}=a_{e_j}+2$ to occur, one must have $|\chi_j|=1$ and $|\beta_{j+1}|\ge2$ with $1\le j\le r-1$. That is, $\chi_j=a_{e_j}+1$, and $\beta_{j+1}=a_{e_j+1},a_{e_j+2},\dots,a_{e_{j+1}}$ where $e_{j+1}\ge e_j+2$. Then since $a_{e_j+2}=a_{e_j}+3$, one has
        \begin{align*}
            M(\alpha,e_j+2) &= \left\lfloor\frac{n-(a_{e_j}+3)}{2}\right\rfloor+(e_j+2) \\
            &= \left\lfloor\frac{n-(a_{e_j}+1)}{2}\right\rfloor-1+(e_j+2) \\
            &= \left\lfloor\frac{n-a_{e_j}}{2}\right\rfloor+e_j+1,\quad\text{by Lemma \ref{lem: increase by 1 or 2}.(ii)} \\
            &= M(\alpha,e_j)+1.
        \end{align*}
        Therefore, we have $M(\epsilon,e_j)+1=M(\alpha,e_j+2)$. By Lemma \ref{lem: maximum of blocks}, $M(\alpha,e_j+2)\le M(\alpha,e_{j+1})$, hence it follows $M(\epsilon,e_j)\le M(\alpha,e_{j+1})-1$.
    \end{itemize}
    Therefore, it follows $M_i(\epsilon)\le M_i(\alpha)-1$. 
\end{proof}

Let $\alpha=\{a_1,\dots,a_t\}\in H_n$ and $\mathcal{P}(\Delta(X;\alpha)) = [\alpha_1|\alpha_2],\dots,[\alpha_{2l-1}|\alpha_{2l}]$ be the sequence of elements obtained from principal chain algorithm \textbf{(S)}. Consider the following weighted sum of this principal chain: $\tau(\alpha):=\sum_{i=1}^l\deg[\alpha_{2i-1}|\alpha_{2i}]$.

\begin{theorem}\label{thm: weighted sum of doset chain}
    Let $\alpha=\{a_1,\dots,a_t\}\in H_n$, with $\alpha\ne\{n\},\{n-1\}$. Then 
    \[\tau(\alpha) = \sum_{i=1}^tM_i(\alpha) - \binom{t}{2}.\]
\end{theorem}

\begin{proof}
    We prove this by induction on $l$, the length of the principal chain $\mathcal{P}(\Delta(X;\alpha))$. Since $\alpha\ne\{n\},\{n-1\}$, there are at least two elements $[\alpha_1|\alpha_2]$ and $[\alpha_3|\alpha_4]$ of $\mathcal{P}(\Delta(X;\alpha))$ obtained from principal chain algorithm \textbf{(S)}, where $\alpha_1=\alpha$. 
    
    Suppose $l=2$. Then $[\alpha_3|\alpha_4]=[n-1|n]$ or $[n|n]$, hence $t=1$. If $[\alpha_3|\alpha_4]=[n-1|n]$, then $[\alpha_1|\alpha_2]=[n-3|n-2]$ and $M(a,1)=\lfloor(n-(n-3))/2\rfloor+1=2$.
    If $[\alpha_3|\alpha_4]=[n|n]$, then $[\alpha_1|\alpha_2]=[n-2|n-1]$ and $M(a,1)=\lfloor(n-(n-2))/2\rfloor+1=2$.
    Note $\binom{1}{2}=0$ by convention. In both cases, $\tau(\alpha)=\deg[\alpha_1|\alpha_2]+\deg[\alpha_3|\alpha_4]=1+1=2$, which equals $M_1(\alpha)=M(a,1)$.

    Suppose $l>2$, and let $\epsilon=\alpha_3$ be the element obtained from $\alpha=\alpha_1$ by principal chain algorithm \textbf{(S)}. Write $\epsilon=\{b_1,\dots,b_u\}$, where $u=t$ or $u=t-1$. Then $\epsilon\ne\{n-1\},\{n\}$, $\tau(\epsilon)=\tau(\alpha)-\deg[\alpha_1|\alpha_2]=\tau(\alpha)-t$, and
    \[\tau(\epsilon) = \sum_{i=1}^uM_i(\epsilon) - \binom{u}{2}\]
    by the induction hypothesis. 

    If $u=t$, it follows from Lemma \ref{lem: (S) max epsilon drcrease by one},
    \[\tau(\alpha)=\tau(\epsilon)+t = \sum_{i=1}^tM_i(\epsilon) - \binom{t}{2}+t= \sum_{i=1}^tM_i(\alpha) - \binom{t}{2}.\]

    If $u=t-1$, note that $M_t(\alpha)=\lfloor\frac{n-a_t}{2}\rfloor+t=t$. It again follows from Lemma \ref{lem: (S) max epsilon drcrease by one},
     \begin{align*}
         \tau(\alpha) = \tau(\epsilon)+t 
         &= \sum_{i=1}^{t-1}M_i(\epsilon) - \binom{t-1}{2} + t \\
         &= \sum_{i=1}^tM_i(\alpha) -t+1 - \binom{t-1}{2}\\
         &= \sum_{i=1}^tM_i(\alpha) - \binom{t}{2}.
     \end{align*}  
\end{proof}

Let $D$ be a doset on an arbitrary poset $\Pi$. For any subset $\Lambda\subseteq\Pi$, let $D_\Lambda:=D\cap(\Lambda\times\Lambda)$, which is a doset of $\Lambda$. 

\begin{lemma}\cite[Lemma 3.5]{MR1255876}\label{lem: doset w.r.t subset}
    If $D$ is saturated and $\Lambda$ is a distributive sublattice of $\Pi$, then $D_\Lambda$ is also saturated. 
\end{lemma}

\begin{proposition}\label{prop: doset of alpha is saturated}
    The poset $H_n\setminus\Omega_\alpha$ is a distributive lattice. The set $\Delta(X;\alpha)$ is a monotonely graded saturated doset.
\end{proposition}

\begin{proof}
    Recall $H_n\setminus\Omega_\alpha=\{a\in H_n\mid a\ge\alpha\}$. Since $H_n$ is a distributive lattice, it follows that $H_n\setminus\Omega_\alpha$ is a distributive sublattice of $H_n$, proving the first statement. For the second statement, observe that $\Delta(X;\alpha)=D(X)_{H_n\setminus\Omega_\alpha}$. Since $D(X)$ is saturated (with respect to $H_n$) by \cite[Proposition 4.2]{MR1255876}, it follows from Lemma \ref{lem: doset w.r.t subset} that $\Delta(X;\alpha)$ is saturated (with respect to $H_n\setminus\Omega_\alpha$). The set $D(X)$ is monotonely graded by \cite[Proposition 4.1]{MR1255876}, hence it follows $\Delta(X;\alpha)$ is as well. 
\end{proof}

We immediately obtain the following from Propositions \ref{prop: (S) cogenerated ring is DASL}, \ref{prop: doset of alpha is saturated}, \ref{prop: doset algebra a-invariant}, and Theorem \ref{thm: weighted sum of doset chain}.

\begin{corollary}\label{cor: a-invariant, symmetric cogenerated}
    Let $\alpha=\{a_1,\dots,a_t\}\in H_n$. The $a$-invariant of $R(X;\alpha)$ satisfies 
    \[-a(R(X;\alpha)) = \sum_{i=1}^t\max\left\{\left\lfloor\frac{n-a_m}{2}\right\rfloor+m\ \middle|\ i\le m\le t\right\} - \binom{t}{2}.\]
\end{corollary}

%%%%%%%%%%%%%%%%%%%%%%%%%%%%%%%%%%%%%%%%%%%%%%%%%%%%%%%%%%%%%%%%%%%%%%%%
\section{The graded canonical module}\label{sec: the graded canonical module}
In this section, we determine the graded canonical module of both $R(X;\delta)$ and $R(X;\pi)$ for $X$ a generic matrix and an antisymmetric matrix, respectively. We first determine the minimal and maximal generating degrees of both the ideals $I_\delta(\mathbf{x},\mathbf{y};k)$ (\ref{equ: (G) general "canonical ideal"}) of $R(X;\delta)$, and $I_\pi(\mathbf{z})$ (\ref{equ: (A) general "canonical ideal"}) of $R(X;\pi)$. 

%%%%%%%%%%%%%%%%%%%%%%%%%%%%%%%%%%%%%%%%%%%%%%%%%%%%%%%%%%%%%%%%%%%%%%%%
\subsection{Generic case}
For any integer $1\le d\le r$, define the \emph{$d$-th truncation} of $\delta$ as
\begin{equation}\label{equ: (G) truncation of minor}
    \theta(d):=[a_1,\dots,a_d|b_1,\dots,b_d].
\end{equation}
Clearly, $\theta(d)\in\Delta(X;\delta)$. Notice that $\theta(r)=\delta$. By the definition of the partial order on $\Delta(X;\delta)$, one has $\theta(d_1)\le\theta(d_2)$ if and only if $d_2\le d_1$.

\begin{lemma}\label{lem: truncated minors in min primes}
    $\theta(d)\in P_i \Longleftrightarrow d\ge e_i$, and $\theta(d)\in Q_i \Longleftrightarrow d\ge e^*_i$. 
\end{lemma}

\begin{proof}
    First, recall that $e_i$-th entry of the upper neighbor $\zeta_i$ of $\delta$ is $a_{e_i}+1$. 
    
    If $d<e_i$, then each corresponding row entry $a_i$ of $\pi(d)$ is before the $e_i$-th entry $a_{e_i}+1$ of $\zeta_i$, so $\pi(d)>\zeta_i$ and hence $\pi(d)\notin P_i$. 
    
    If $d\ge e_i$, then the $e_i$-th entry of $\pi(d)$ is $a_{e_i}$ while the corresponding $e_i$-th entry of $\zeta_i$ is $a_{e_i}+1$, which is larger. Therefore, $\pi(d)$ is not comparable to $\zeta_i$, hence $\pi(d)\in P_i$. The argument is the same for $Q_i$.
\end{proof}

Recall the definitions and setting of $\gamma_\delta(\mathbf{x},\mathbf{y};k)$ (\ref{equ: (G) max of general integers}) and $f_\delta(j;\mathbf{x},\mathbf{y},k)$ (\ref{equ: (G) general max function f}).

\begin{proposition}\label{prop: min/max gen deg canonical ideal}
    The minimal generating degree of the ideal $I_\delta(\mathbf{x},\mathbf{y};k)$ (\ref{equ: (G) general "canonical ideal"}) is
    \[d_\delta(\mathbf{x},\mathbf{y};k) := \sum_{j=1}^{\gamma_\delta(\mathbf{x},\mathbf{y};k)}f_\delta(j;\mathbf{x},\mathbf{y},k),\]
    and its maximal generating degree is $r\cdot\gamma_\delta(\mathbf{x},\mathbf{y};k)$.
\end{proposition}

\begin{proof}
    To simplify notation, let $\gamma=\gamma_\delta(\mathbf{x},\mathbf{y};k)$, $f(j)=f_\delta(j;\mathbf{x},\mathbf{y},k)$, $d=d_\delta(\mathbf{x},\mathbf{y};k)$, and $I=I_\delta(\mathbf{x},\mathbf{y};k)$. By \cite[Corollary 9.18]{MR986492}, the symbolic power of each minimal prime $P_i, Q_i, \mathfrak{P}$ equals their ordinary power, and by \cite[Lemma 9.1]{MR986492}, each minimal prime is straightening-closed. Thus, by Proposition \ref{prop: intersection of poset ideals - generators}, $I$ is generated by the standard monomials $\xi=\xi_1\cdots\xi_\gamma$ (i.e., $\xi_1\le\cdots\le\xi_\gamma$) such that $\xi_1,\dots,\xi_{x_i}\in P_i$, $\xi_1,\dots,\xi_{y_i}\in Q_i$, and in addition $\xi_1,\dots,\xi_k\in\mathfrak{P}$ whenever $a_r=m$ and $b_r=n$. The degree of $\xi$ is $\deg\xi=\sum_{i=1}^\gamma\deg\xi_i$, where $\deg\xi_1\ge\deg\xi_2\ge\cdots\ge\deg\xi_\gamma$.
    
    By Lemma \ref{lem: generic minimal primes degrees}, the maximal degree of each generating element of $P_i, Q_i$, and $\mathfrak{P}$ is $r$, hence $r\gamma\ge\deg\xi$. A generator of $I$ that attains this upper bound is $\delta^\gamma$, hence $r\gamma$ is the maximal generating degree of this ideal. 

    Next, we show $d=\sum_{j=1}^\gamma f(j)$ is the minimal generating degree of $I$. Let $\xi_j$ be a factor of $\xi$ where $1\le j\le \gamma$. If $a_r<m$ or $b_r<n$, then $\xi_j\in P_i$ for $0\le i\le w$, and $\xi_j\in Q_i$ for $0\le i\le z$. By Lemma \ref{lem: generic minimal primes degrees}, $\deg\xi_j\ge e_i$, $\deg\xi_j\ge e^*_i$. Also, for $\xi_j\le\xi_{x_i}$, $\xi_j\le\xi_{y_i}$, it is clear that $x_i\ge j$, $y_i\ge j$. It follows from the definition of $f(j)$ that $\deg\xi_j\ge f(j)$ for each $1\le j\le \gamma$, and hence $\deg\xi=\sum_{i=1}^\gamma\deg\xi_i\ge d$. On the other hand, if $a_r=m$ and $b_r=n$, one has in addition $\xi_1,\dots,\xi_k\in\mathfrak{P}$, hence $\deg\xi_j=r$ for $1\le j\le k$. By the same argument, it follows $\deg\xi\ge d$. Therefore, $d$ is a lower bound for the generating degrees of $I$. Next, we show $f(1)\ge f(2)\ge\cdots\ge f(\gamma)$. For each $1\le j\le\gamma$, consider the sets
    \[S_j := \{e_i\mid 0\le i\le w,\ x_i\ge j\}\cup\{e^*_i\mid 0\le i\le z,\ y_i\ge j\}\]
    if $a_r<m$ or $b_r<n$, and $S'_j:=S_j \cup\{r\mid k\ge j\}$ if $a_r=m$ and $b_r=n$. Clearly, as $j$ increases one has $S_j\supseteq S_{j+1}$, hence it follows $f(j)=\max S_j\ge \max S_{j+1}=f(j+1)$ for each $j$. The same is true for the sets $S'_j$. Finally, we show there exists a generator of $I$ that attains the minimal degree $d=\sum_{j=1}^\gamma f(j)$. Let $\theta=\theta(f(1))\cdots\theta(f(\gamma))$ be the product of truncations of $\delta$ defined in (\ref{equ: (G) truncation of minor}), which is a standard monomial by $f(1)\ge\cdots\ge f(\gamma)$ (note that $1\le f(j)\le r$ for each $j$). We check that $\theta$ satisfies the conditions (\ref{equ: standard monomial set}) of the generating set of $I$. If $a_r<m$ or $b_r<n$, then by the definition of $f(j)$ one has $f(j)\ge e_i$ for $1\le j\le x_i$, and $f(j)\ge e^*_i$ for $1\le j\le y_i$, hence by
    Lemma \ref{lem: truncated minors in min primes} it follows $\theta(f(1)),\dots,\theta(f(x_i))\in P_i$ and $\theta(f(1)),\dots,\theta(f(y_i))\in Q_i$. For the case $a_r=m$ and $b_r=n$, one has in addition $f(j)=r$ for $1\le j\le k$, hence $\theta(f(1))=\cdots=\theta(f(k))=\delta\in\mathfrak{P}$. In each case, this shows that $\theta$ belongs to the generating set of $I$, which has $\deg\theta=d$.
\end{proof}

\begin{lemma}\label{lem: kappa & lambda new expression}
    The integers $\kappa_i$ (\ref{equ: (G) "canonical" kappa_i}) and $\lambda_i$ (\ref{equ: (G) "canonical" lambda_i}) may be rewritten as follows:
    \begin{align*}
        \kappa_i &= \sum_{j=0}^i|\beta_j|+\sum_{j=i}^w|\chi_j|\enspace\text{for $i=0,\dots,w$,}\\
            \lambda_i &= \sum_{j=0}^i|\beta_j^*|+\sum_{j=i}^z|\chi_j^*|\enspace\text{for $i=0,\dots,z$.} 
    \end{align*}
\end{lemma}

\begin{proof}
    It is enough to show this for $\kappa_i$. The key observation is that the last entry of the block $\beta_i$ is $a_{e_i}$, and the first entry of the preceding gap $\chi_i$ is $a_{e_i}+1$. Also, $\sum_{j=0}^i|\beta_j|=e_i$ and $\sum_{j=0}^s|\beta_j|=r$, so it follows that
    \begin{align*}
        \sum_{j=0}^i|\beta_j| + \sum_{j=i}^w|\chi_j| 
        &= e_i + \underbrace{\sum_{j=i}^w|\chi_j| + \sum_{j=i+1}^s|\beta_j|}_\text{$m-a_{e_i}$} - \sum_{j=i+1}^s|\beta_j| \\
        &= e_i + m - a_{e_i} \underbrace{- \sum_{j=i+1}^s|\beta_j|
        - \sum_{j=0}^i|\beta_j|}_\text{$-r$} + \underbrace{\sum_{j=0}^i|\beta_j|}_\text{$e_i$} \\
        &= m-a_{e_i}+2e_i-r \\
        &= \kappa_i.
    \end{align*}
\end{proof}

Denote the ideal (\ref{equ: (G) general "canonical ideal"}) for the integers $x_i=\kappa_i$, $y_i=\lambda_i$, and $k=r$ by $I_\delta$, i.e.,
\[I_\delta := \begin{cases}
        \bigcap_{i=0}^wP_i^{(\kappa_i)}\cap\bigcap_{i=0}^zQ_i^{(\lambda_i)} & \text{if $a_r<m$ or $b_r<n$}, \\
        \bigcap_{i=0}^wP_i^{(\kappa_i)}\cap\bigcap_{i=0}^zQ_i^{(\lambda_i)}\cap\mathfrak{P}^{(r)} & \text{if $a_r=m$ and $b_r=n$.}
         \end{cases}\]
The graded canonical module of $R(X;\delta)$ is stated as follows. 

\begin{corollary}\label{cor: (G) graded canonical module}
    The graded canonical module $\omega$ of $R(X;\delta)$ is 
    \[\bigcap_{i=0}^wP_i^{(\kappa_i)}\cap\bigcap_{i=0}^zQ_i^{(\lambda_i)}=\bigcap_{i=0}^wP_i^{\kappa_i}\cap\bigcap_{i=0}^zQ_i^{\lambda_i}\]
    if $a_r<m$ or $b_r<n$, and is
    \[\bigcap_{i=0}^wP_i^{(\kappa_i)}\cap\bigcap_{i=0}^zQ_i^{(\lambda_i)}\cap\mathfrak{P}^{(r)} = \bigcap_{i=0}^wP_i^{\kappa_i}\cap\bigcap_{i=0}^zQ_i^{\lambda_i}\cap\mathfrak{P}^{r},\]
    if $a_r=m$ and $b_r=n$.
\end{corollary}

\begin{proof}
    By Lemma \ref{lem: kappa & lambda new expression}, one has the following identities: $\kappa_{i-1}-\kappa_i=|\chi_{i-1}|-|\beta_i|$ for $i=1,\dots,w$, $\lambda_{i-1}-\lambda_i=|\chi^*_{i-1}|-|\beta^*_i|$ for $i=1,\dots,z$, $\lambda_z-\kappa_w=|\chi^*_z|-|\chi_w|$ if $a_r<m$, $b_r<n$, $\lambda_z-\kappa_w=(|\chi^*_z|+|\beta_{w+1}|)-|\chi_w|$ if $a_r=m$, $b_r<n$, $\lambda_z-\kappa_w=|\chi^*_z|-(|\beta^*_{z+1}|+|\chi_w|)$ if $a_r=m$, $b_r=n$, $r-\kappa_w=|\beta_{w+1}|-|\chi_w|$ if $a_r=m$ and $b_r=n$, $r-\lambda_z=|\beta^*_{z+1}|-|\chi^*_z|$ if $a_r=m$ and $b_r=n$. Therefore, by \cite[Theorem 8.14]{MR986492}, it follows that $I_\delta$ is isomorphic to the canonical module $\omega$ of $R(X;\delta)$ without grading. By \cite[Corollary 9.18]{MR986492}, $P_i^{(\kappa_i)}=P_i^{\kappa_i}$ for $0\le i\le w$, $Q_i^{(\lambda_i)}=Q_i^{\lambda_i}$ for $0\le i\le z$, $\mathfrak{P}^{(r)}=\mathfrak{P}^r$, hence by Proposition \ref{prop: min/max gen deg canonical ideal} the minimal generating degree of $I_\delta$ is $d_\delta = \sum_{j=1}^{\gamma_\delta} f_\delta(j)$,
    which by Corollary \ref{cor: generic determinant a-invariant chain formula} is equal to $-a(R(X;\delta))$. Thus, $\omega$ is isomorphic to $I_\delta$ as graded modules. 
\end{proof}

%%%%%%%%%%%%%%%%%%%%%%%%%%%%%%%%%%%%%%%%%%%%%%%%%%%%%%%%%%%%%%%%%%%%%%%%
\subsection{Antisymmetric case}
Let $\pi=[a_1,\dots,a_{2t}]\in\Pi(X)$. For any integer $1\le d\le t$, define the \emph{$d$-th truncation of $\pi$} as
\begin{equation}\label{equ: (A) truncation of pfaffian}
    \theta(d)=[a_1,\dots,a_{2d}],
\end{equation}
which is $\pi$ truncated at index $2d$. Note that $\theta(t)=\pi$. Clearly, $\theta(d)\in\Pi(X;\pi)$. By the definition of the partial order on $\Pi(X;\pi)$, one has $\theta(d_1)\le\theta(d_2)$ if and only if $d_2\le d_1$. 

\begin{lemma}\label{lem: (A) truncated pfaffian in min prime}
    One has $\theta(d)\in P_i \ \Longleftrightarrow \ d\ge\lceil e_i/2\rceil$, for each $0\le i\le s$. 
\end{lemma}

\begin{proof}
    Recall $\zeta_i=[a_1,\dots,a_{e_i}+1,\dots,a_{2t}]$. We prove both directions by the contrapositive. Suppose $d<\lceil e_i/2\rceil$. Then $2d<e_i$ if $e_i$ is even, and $2d<e_i+1$ if $e_i$ is odd. Then $2d\le2t$, and since $\theta(d)$ has the same entries as $\zeta_i$ before its $e_i$-th entry $a_{e_i}+1$, it follows that $\theta(d)>\zeta_i$, and hence $\theta(d)\notin P_i$. 

    Suppose $\theta(d)\notin P_i$. Then $\theta(d)>\zeta_i$ implies $2d<e_i$. If $e_i$ is even, $d<e_i/2$, and if $e_i$ is odd, $d<(e_i+1)/2$. In either case, we have $d<\lceil e_i/2\rceil$. 
\end{proof}

Recall the definitions and setting of $\kappa_\pi(\mathbf{z})$ (\ref{equ: (A) max/min general integers}) and $f_\pi(j;\mathbf{z})$ (\ref{equ: (A) function f(j), general integers}).

\begin{proposition}\label{prop: (A) generalized "canonical ideal"}
    The minimal generating degree of the ideal $I_\pi(\mathbf{z})$ (\ref{equ: (A) general "canonical ideal"}) is
    \[d_\pi(\mathbf{z}) := \sum_{j=1}^{\kappa_\pi(\mathbf{z})}f_\pi(j;\mathbf{z}),\]
    and its maximal generating degree is $t\cdot\kappa_\pi(\mathbf{z})$.
\end{proposition}

\begin{proof}
    By \cite[Corollary 2.3]{MR1879498}, the symbolic power of each minimal prime $P_0,\dots,P_s$, $P$ equals their ordinary power, and by \cite[Lemma 1.1]{MR1879498} each of these minimal primes is straightening-closed. Thus, by Proposition \ref{prop: intersection of poset ideals - generators}, $I_\pi(\mathbf{z})$ has (\ref{equ: standard monomial set}) as a generating set. The rest of this proof is the same as the generic case in Proposition \ref{prop: min/max gen deg canonical ideal}, where one instead uses Lemmas \ref{lem: (A) degree range of min primes}, \ref{lem: (A) truncated pfaffian in min prime}, and the truncations $\theta(f(j))$ of $\pi$ (\ref{equ: (A) truncation of pfaffian}), where $f(j)=f_\pi(j;\mathbf{z})$.    
\end{proof}

The proof of the following is similar to Lemma \ref{lem: kappa & lambda new expression}.

\begin{lemma}\label{lem: (A) kappa new expression (pfaffian)}
    For each $0\le i\le u$, the integers $\kappa_i$ (\ref{equ: (A) "canonical" kappa_i's}) may be expressed as
    \[\kappa_i = \sum_{j=0}^i|\beta_j|+\sum_{j=i}^u|\chi_j|.\]
\end{lemma}

Denote the ideal (\ref{equ: (A) general "canonical ideal"}) for the integers $z_i=\kappa_i$, $z=2t-1$ by $I_\pi$, i.e., 
\[I_\pi := \begin{cases}
            \bigcap_{i=0}^uP_i^{(\kappa_i)} & \text{if $a_{2t}<n$, or $a_{2t}=n$ and $a_{2t-1}<n-1$}, \\
            \bigcap_{i=0}^{s-1}P_i^{(\kappa_i)}\cap P^{(2t-1)} & \text{if $a_{2t}=n$ and $a_{2t-1}=n-1$}.
        \end{cases}\]
The graded canonical module of $R(X;\pi)$ is presented as follows.

\begin{corollary}\label{cor: (A) graded canonical module}
    The graded canonical module $\omega$ of $R(X;\pi)$ is 
    \[P_0^{(\kappa_0)}\cap\cdots\cap P_u^{(\kappa_u)} = P_0^{\kappa_0}\cap\cdots\cap P_u^{\kappa_u},\]
    if $a_{2t}<n$, or $a_{2t}=n$ and $a_{2t-1}<n-1$, and is
    \[P_0^{(\kappa_0)}\cap\cdots\cap P_{s-1}^{(\kappa_{s-1})}\cap P^{(2t-1)} = P_0^{\kappa_0}\cap\cdots\cap P_{s-1}^{\kappa_{s-1}}\cap P^{2t-1},\]
    if $a_{2t}=n$ and $a_{2t-1}=n-1$. 
\end{corollary}

\begin{proof}
    By Lemma \ref{lem: (A) kappa new expression (pfaffian)}, one has $\kappa_{i-1}-\kappa_i=|\chi_{i-1}|-|\beta_i|$ for $1\le i\le u$, when $a_{2t}<n$, or $a_{2t}=n$ and $a_{2t-1}<n-1$, and in addition $\kappa_{s-1}-(2t-1)=|\chi_{s-1}|-|\beta_s|+1$ when $a_{2t}=n$ and $a_{2t-1}=n-1$. Thus, it follows from \cite[Theorem 3.1]{MR1352542} that the canonical module $\omega$ of $R(X;\pi)$ is isomorphic to $I_\pi$ as modules without grading. By \cite[Corollary 2.3]{MR1879498}, $P_i^{(\kappa_i)}=P_i^{\kappa_i}$ for $0\le i\le u$, and $P^{(2t-1)}=P^{2t-1}$. It follows from Proposition \ref{prop: (A) generalized "canonical ideal"} that the minimal generating degree of $I_\pi$ is $\sum_{j=1}^{\kappa_\pi} f_\pi(j)$, which by Corollary \ref{cor: (A) a-invariant pfaffian} is equal to $-a(R(X;\pi))$. It follows that the canonical module $\omega$ of $R(X;\pi)$ is isomorphic to $I_\pi$ as graded modules.
\end{proof}

%%%%%%%%%%%%%%%%%%%%%%%%%%%%%%%%%%%%%%%%%%%%%%%%%%%%%%%%%%%%%%%%%%%%%%%%
\section{Bounds for the \texorpdfstring{$F$}{F}-pure threshold}\label{sec: the F-pure threshold}
In this section, we determine the degree range of the symbolic powers of the anticanonical module of $R(X;\delta)$ and $R(X;\pi)$, where $X$ is a generic matrix and an antisymmetric matrix, respectively. This is used to obtain the bounds for the $F$-pure threshold of both rings. When $X$ is symmetric, we obtain an exact formula for the $F$-pure threshold of $R(X;\alpha)$ for a special set of row indices $\alpha$ of a doset minor. 

%%%%%%%%%%%%%%%%%%%%%%%%%%%%%%%%%%%%%%%%%%%%%%%%%%%%%%%%%%%%%%%%%%%%%%%%
\subsection{Generic case}
Throughout this subsection, let $\delta=[a_1,\dots,a_r|b_1,\dots,b_r]\in\Delta(X)$ with block decomposition $\delta=[\beta_0,\dots,\beta_s|\beta^*_0,\dots,\beta^*_t]$, and let $\gamma:=\gamma_\delta$ and $\gamma':=\gamma'_\delta$ be the maximum and minimum of the set 
\[S_\delta=\{\kappa_0,\dots,\kappa_w,\lambda_0,\dots,\lambda_z\}\cup\{r\mid \text{$a_r=m$ and $b_r=n$}\},\]
respectively.

\begin{proposition}\label{prop: (G) degree bounds for power of anticanonical module}
    Let $\omega$ be the graded canonical module of $R(X;\delta)$, $N$ a positive integer, and $\xi$ be a minimal generator of $\omega^{(-N)}$ with $d=\deg\xi$. Then 
    \[N\big(d_\delta(\mathbf{x},\mathbf{y};k)-r\gamma\big) \le d\le -Nr\gamma',\]
    where $d_\delta(\mathbf{x},\mathbf{y};k)$ is the sum in Proposition \ref{prop: min/max gen deg canonical ideal} with $x_i=\gamma-\kappa_i$ for $0\le i\le w$ in $\mathbf{x}$, $y_i=\gamma-\lambda_i$ for $0\le i\le z$ in $\mathbf{y}$, and $k=\gamma-r$.
\end{proposition}

\begin{proof}
    Suppose $a_r<m$ or $b_r<n$. By Corollary \ref{cor: (G) graded canonical module}, the graded canonical module is $\omega=P_0^{(\kappa_0)}\cap\cdots\cap P_w^{(\kappa_w)}\cap Q_0^{(\lambda_0)}\cap\cdots\cap Q_w^{(\lambda_w)}$. Since $\delta R(X;\delta)=P_0\cap\cdots\cap P_w\cap Q_0\cap\cdots\cap Q_w$ by (\ref{equ: (G) intersection all min primes}), one has 
    \begin{equation}\label{equ: (G) special intersection ideal}
        \delta^{N\gamma}\omega^{(-N)} = \bigcap_{i=0}^wP_i^{(N(\gamma-\kappa_i))}\cap\bigcap_{i=0}^zQ_i^{(N(\gamma-\lambda_i))}.
    \end{equation}
    Since the powers $N(\gamma-\kappa_i)$, $N(\gamma-\lambda_i)$ are non-negative, by Corollary \ref{cor: power distributes over intersection} together with Proposition \ref{prop: min/max gen deg canonical ideal}, where $x_i=\gamma-\kappa_i$ in $\mathbf{x}$ and $y_i=\gamma-\lambda_i$ in $\mathbf{y}$, the minimal and maximal generating degrees of the right-hand side of (\ref{equ: (G) special intersection ideal}) are $N\cdot d_\delta(\mathbf{x},\mathbf{y};k)$ and $Nr\cdot\gamma_\delta(\mathbf{x},\mathbf{y};k)=Nr(\gamma-\gamma')$, respectively (note that $k$ plays no role in this case). 
    Since $\delta^{N\gamma}\xi$ is a generator of (\ref{equ: (G) special intersection ideal}), and $\deg\delta=r$, one has
    \begin{align*}
        & Nd_\delta(\mathbf{x},\mathbf{y};k) \le \deg(\delta^{N\gamma}\xi) \le Nr(\gamma-\gamma') \\
        \Rightarrow\ & Nd_\delta(\mathbf{x},\mathbf{y};k)-\deg\delta^{N\gamma} \le d \le Nr(\gamma-\gamma')-\deg\delta^{N\gamma} \\
        \Rightarrow\ & N\big(d_\delta(\mathbf{x},\mathbf{y};k)-r\gamma\big) \le d \le -Nr\gamma'.
    \end{align*}
    
    The case $a_r=m$ and $b_r=n$ is similar. 
\end{proof}

\begin{theorem}\label{thm: (G) bounds for fpt}
    Suppose the underlying field $\Bbbk$ of $R(X;\delta)$ is $F$-finite of characteristic $p>0$. One has the following bounds for the $F$-pure threshold of $R(X;\delta)$:
    \[r\gamma' \le \fpt(\mathfrak{m}) \le r\gamma -d_\delta(\mathbf{x},\mathbf{y};k),\]
    where $d_\delta(\mathbf{x},\mathbf{y};k)=\sum_{j=1}^{\gamma-\gamma'}f_\delta(j;\mathbf{x},\mathbf{y},k)$, and $f_\delta(j;\mathbf{x},\mathbf{y},k)$ is (\ref{equ: (G) general max function f}) with $x_i=\gamma-\kappa_i$ for $0\le i\le w$ in $\mathbf{x}$, $y_i=\gamma-\lambda_i$ for $0\le i\le z$ in $\mathbf{y}$, and $k=\gamma-r$. 
\end{theorem}

\begin{proof}
    Let $e\ge1$ be an integer. By Theorem \ref{thm: fpt as limit} and Proposition \ref{prop: (G) degree bounds for power of anticanonical module}, the generating degrees of $\omega^{(1-p^e)}$ are bounded between $(p^e-1)(d_\delta(\mathbf{x},\mathbf{y};k)-r\gamma)$ and $-(p^e-1)r\gamma$, i.e.,
    \[(p^e-1)r\gamma'\le\nu_e(\mathfrak{m})\le(p^e-1)(r\gamma-d_\delta(\mathbf{x},\mathbf{y};k)).\]
    Dividing the inequality through by $p^e$ and letting $e\to\infty$ gives the bounds.
\end{proof}

The following statement shows that the upper bound in Theorem \ref{thm: (G) bounds for fpt} is at most the negative of the $a$-invariant of $R(X;\delta)$, hence proving that we have obtained a tighter upper bound for the $F$-pure threshold. 

\begin{proposition}\label{prop: (G) upper fpt bound < a-inv.}
    Let $d_\delta(\mathbf{x},\mathbf{y};k)$ be as in Theorem \ref{thm: (G) bounds for fpt}. For any $\delta\in\Delta(X)$, one has 
    \[r\gamma-d_\delta(\mathbf{x},\mathbf{y};k)\le -a(R(X;\delta)).\]
\end{proposition}

\begin{proof}
    We show $r\gamma -d_\delta(\mathbf{x},\mathbf{y};k)\le \tau(\delta)$, where $\tau(\delta)=\sum_{j=1}^{\gamma} f_\delta(j)$ (see Theorem \ref{thm: (G) principal chain weighted sum}). First, we establish some notation. Let $\mathcal{P}$ be the set of pairs
    \[\mathcal{P}:=\{(e_i,\kappa_i)\mid0\le i\le w\}\cup\{(e^*_i,\lambda_i)\mid0\le i\le z\}\cup\{(r,r)\mid \text{$a_r=m$ and $b_r=n$}\}.\]
    Then $\gamma=\max\{c\mid(E,c)\in \mathcal{P}\}$, $\gamma'=\min\{c\mid(E,c)\in \mathcal{P}\}$, and note that $1\le E\le r$ for all $(E,c)\in \mathcal{P}$. For $1\le \ell\le r$, define 
    \begin{align*}
        h(\ell) &:= \max\{E\mid(E,c)\in \mathcal{P},\ c\ge\ell\}, \\
        g(\ell) &:= \max\{E\mid(E,c)\in \mathcal{P},\ c<\ell\},
    \end{align*}
    where the empty set is defined to be zero (note that the set defining $h(\ell)$ is never empty since it contains the pair $(r,\gamma)$). In this notation, $f_\delta(\ell)=h(\ell)$, hence one may rewrite $\tau(\delta)=\sum_{\ell=1}^{\gamma}h(\ell)$. 
    
    Next, we rewrite the sum $d_\delta(\mathbf{x},\mathbf{y};k)$ in terms of $g$. Since $x_i=\gamma-\kappa_i$ and $y_i=\gamma-\lambda_i$, one has $x_i\ge j \Longleftrightarrow \kappa_i\le\gamma-j$, and similarly $y_i\ge j \Longleftrightarrow \lambda_i\le\gamma-j$. In addition, since $k=\gamma-r$, then $k\ge j \Longleftrightarrow r\le\gamma-j$. It follows $f_\delta(j;\mathbf{x},\mathbf{y},k)=F(j)$, where 
    \[F(j):=\max\{E\mid(E,c)\in \mathcal{P},\ c\le\gamma-j\}.\]
    For $j>\gamma-\gamma'$, one has $\gamma-j<\gamma'$ and since $\gamma'\le c$ by definition of $\gamma'$, it follows $\gamma-j<c$, hence $F(j)=0$ for such $j$. Thus, we may extend $d_\delta(\mathbf{x},\mathbf{y};k)$ as
    \[d_\delta(\mathbf{x},\mathbf{y};k)=\sum_{j=1}^{\gamma-\gamma'}F(j)=\sum_{j=1}^{\gamma}F(j).\]
    For $1\le j\le\gamma$, let $\ell=\gamma+1-j$. Then $c\le\gamma-j=\ell-1<\ell$, hence $c<\ell$, so we have $F(j)=g(\ell)$ for $1\le\ell\le\gamma$. Therefore, $d_\delta(\mathbf{x},\mathbf{y};k)=\sum_{\ell=1}^{\gamma}g(\ell)$, and we have
    \[r\gamma -d_\delta(\mathbf{x},\mathbf{y};k)=\sum_{\ell=1}^{\gamma}(r-g(\ell)).\]

    To prove the inequality, it is enough to show $h(\ell)\ge r-g(\ell)$ for all $1\le\ell\le\gamma$. First, observe that it is always possible that $E=r$ for some pair $(E,c)\in \mathcal{P}$. If $a_r<m$, then $w=s$ and $e_s=r$, which corresponds to $c=\kappa_s$. If $b_r<n$, then $z=t$ and $e^*_t=r$, which corresponds to $c=\lambda_t$. If $a_r=m$ and $b_r=n$, clearly $(r,r)\in \mathcal{P}$. Now, choose $(r,c^*)\in \mathcal{P}$. 
    \begin{itemize}
        \item If $c^*<\ell$, then $g(\ell)\ge r$ by definition of $g$, and since $E\le r$, it is clear that $g(\ell)\le r$. Thus, $g(\ell)=r$, and one has $h(\ell)\ge 0=r-g(\ell)$.
        
        \item If $c^*\ge\ell$, then $h(\ell)\ge r$ by definition of $h$. Similarly, $h(\ell)\le r$, so one has $h(\ell)=r$. Since $g(\ell)\ge0$, it follows $r-g(\ell)\le r=h(\ell)$.
    \end{itemize}
    It follows that 
    \[r\gamma -d_\delta(\mathbf{x},\mathbf{y};k)=\sum_{\ell=1}^{\gamma}(r-g(\ell))\le\sum_{\ell}^\gamma h(\ell)=\tau(\delta).\]  
\end{proof}

\begin{corollary}\label{cor: (G) fpt bounds are equal}
    The bounds in Theorem \ref{thm: (G) bounds for fpt} are equal in the following cases. 
    \begin{enumerate}
        \item [(1)] If $a_r<m$ or $b_r<n$, then $(\gamma-\gamma')r=d_\delta(\mathbf{x},\mathbf{y};k)$ if and only if $\gamma'=\min\{\kappa_w,\lambda_z\}$.
        \item [(2)] If $a_r=m$ and $b_r=n$, then $(\gamma-\gamma')r=d_\delta(\mathbf{x},\mathbf{y};k)$ if and only if $\gamma'=r$.
    \end{enumerate}
\end{corollary}

\begin{proof}
    Simplify notation by letting $d_\delta=d_\delta(\mathbf{x},\mathbf{y};k)$ and $f_\delta(j)=f_\delta(j;\mathbf{x},\mathbf{y},k)$. Since $f_\delta(j)\le r$ for all $1\le j\le\gamma-\gamma'$, one has $d_\delta\le(\gamma-\gamma')r$. 
    \begin{enumerate}
        \item [(1)] Suppose $d_\delta=(\gamma-\gamma')r$. Then $f_\delta(j)=r$ for all $1\le j\le\gamma-\gamma'$. The only indices $e_i$ and $e^*_i$ that satisfy this are $e_s=r$ when $a_r<m$, or $e^*_t=r$ when $b_r<n$. Thus, $f_\delta(j)=r$ when $\gamma-\kappa_w\ge j$, or when $\gamma-\lambda_z\ge j$ for all $1\le j\le\gamma-\gamma'$. It follows, $\gamma-\kappa_w\ge\gamma-\gamma'$, or $\gamma-\lambda_z\ge\gamma-\gamma' \Longleftrightarrow\gamma'\ge\kappa_w$, or $\gamma'\ge\lambda_z$, and hence $\gamma'\ge\min\{\kappa_w,\lambda_z\}$. However, $\gamma'\le\kappa_w,\lambda_z$ by the definition of $\gamma'$, thus it follows that $\gamma'=\min\{\kappa_w,\lambda_z\}$.

        Suppose $\gamma'=\min\{\kappa_w,\lambda_z\}$. Then $\gamma'\ge\kappa_w$ and $\gamma'\ge\lambda_z$, hence  $\gamma-\kappa_w\ge\gamma-\gamma'$ and $\gamma-\lambda_z\ge\gamma-\gamma'$. Since $f_\delta(j)=r$ for $\gamma-\kappa_w\ge j$, or $\gamma-\lambda_z\ge j$, it follows that $d_\delta=(\gamma-\gamma')r$.
        
        \item [(2)] Suppose $d_\delta=(\gamma-\gamma')r$. Then $e_w<r$ and $e^*_z<r$, so $f_\delta(j)=r$ requires $k\ge j$ for all $1\le j\le\gamma-\gamma'$. This implies $\gamma-r=k\ge\gamma-\gamma'$, hence $\gamma'\ge r$. However, $\gamma'\le r$ by the definition of $\gamma'$, so it follows $\gamma'=r$. 

        Suppose $\gamma'=r$. Then since $f_\delta(j)=r$ for $k\ge j$, where $k=\gamma-r=\gamma-\gamma'$, it follows that $d_\delta=(\gamma-\gamma')r$.     
    \end{enumerate}
\end{proof}

From Theorem \ref{thm: (G) bounds for fpt} and Corollary \ref{cor: (G) fpt bounds are equal}, one immediately obtains the value $\fpt(\mathfrak{m})=r\gamma'$. We state this more precisely as follows.

\begin{corollary}
    Let $\delta\in\Delta(X)$ be a minor such that $\gamma'_\delta=\min\{\kappa_w,\lambda_z\}$ or $\gamma'_\delta=r$, as stated in Corollary \ref{cor: (G) fpt bounds are equal}, and let $\mathfrak{m}$ be the homogeneous maximal ideal of $R(X;\delta)$. Then
    \[\fpt(\mathfrak{m}) = 
    \begin{cases}
        \min\{r\kappa_w,\ r\lambda_z\} & \text{if $a_r<m$ or $b_r<n$,} \\
        r^2 & \text{if $a_r=m$ and $b_r=n$.}
    \end{cases}\]
\end{corollary}

\begin{example}
    Let $1\le r\le\min\{m,n\}$ and $\delta=[1,\dots,r-1|1,\dots,r-1]$. In this case, $R(X;\delta)$ is the classic determinantal ring $R_r(X)=\Bbbk[X]/I_r(X)$. Since $a_{r-1}=b_{r-1}=r-1<\min\{m,n\}$, it follows $\fpt(\mathfrak{m})=\min\{m,n\}(r-1)$, which is the value computed in \cite[Proposition 4.3]{MR3719471}.
\end{example}

\begin{example}
    Let $\delta=[a_1,\dots,a_r|1,\dots,r]$ where $a_i+1<a_{i+1}$ for $i=1,\dots,r-1$ and $m-a_r\ge n-r$. Let $\mathfrak{m}$ be the homogeneous maximal ideal of $R(X;\delta)$. Then $\kappa_0\ge\cdots\ge\kappa_r\ge\lambda_0=n-r$, where $\kappa_r=m-a_r+r$, and hence
    \[\fpt(\mathfrak{m}) = 
    \begin{cases}
        r(m-a_r+r) & \text{if $a_r<m$ and $r=n$}, \\
        rn & \text{otherwise.}
    \end{cases}\]
\end{example}

%%%%%%%%%%%%%%%%%%%%%%%%%%%%%%%%%%%%%%%%%%%%%%%%%%%%%%%%%%%%%%%%%%%%%%%%
\subsection{Antisymmetric case}
Throughout this subsection, let $\pi=[a_1,\dots,a_{2t}]\in\Pi(X)$ with block decomposition $\pi=[\beta_0,\dots,\beta_s]$, and let $\kappa:=\kappa_\pi$ and $\kappa':=\kappa'_\pi$ be the maximum and minimum of the set 
\[S_\pi=\{\kappa_i\mid0\le i\le u\}\cup\{2t-1 \mid \text{$a_{2t}=n$ and $a_{2t-1}=n-1$}\},\]
respectively.

\begin{proposition}\label{prop: (A) degree bounds for power of anticanonical module}
    Let $\omega$ be the graded canonical module of $R(X;\pi)$, $m$ be a positive integer, and $d=\deg\xi$ be the degree of a minimal generator $\xi$ of $\omega^{(-m)}$. Then 
    \[m(d_\pi(\mathbf{z})-t\kappa)\le d\le -mt\kappa',\]
    where $d_\pi(\mathbf{z})$ is the sum in Proposition \ref{prop: (A) generalized "canonical ideal"} with $z_i=\kappa-\kappa_i$ for $0\le i\le u$, and $z=\kappa-(2t-1)$ in $\mathbf{z}$.
\end{proposition}

\begin{proof}
    The proof is the same as the generic case in Proposition \ref{prop: (G) degree bounds for power of anticanonical module}, using Corollaries \ref{cor: (A) graded canonical module}, \ref{cor: power distributes over intersection}, identity (\ref{equ: (A) intersection all min primes}), and Proposition \ref{prop: (A) generalized "canonical ideal"}.
\end{proof}

%%%%%%%%%%%%%%%%%%%%%%%%%%%%%%%%%%%%%%%%%%%%%%%%%%%%%%%
\iffalse
\begin{proof}
    Suppose $a_{2t}<n$, or $a_{2t}=n$ and $a_{2t-1}<n-1$. Then $\omega=P_0^{(\kappa_0)}\cap\cdots\cap P_u^{(\kappa_u)}$. Since $\pi R(X;\pi)=P_0\cap\cdots\cap P_u$ by (\ref{equ: (A) intersection all min primes}), we have 
    \begin{equation}\label{equ: (A) special intersection ideal}
        \pi^{m\kappa}\omega^{(-m)} = P_0^{(m(\kappa-\kappa_0))}\cap\cdots\cap P_u^{(m(\kappa-\kappa_u))}.
    \end{equation}
     Since each power $m(\kappa-\kappa_i)$ is non-negative, by Proposition \ref{prop: (A) generalized "canonical ideal"} together with Corollary \ref{cor: power distributes over intersection}, the minimal generating degree of the right-hand side of (\ref{equ: (A) special intersection ideal}) is $md_\pi(\mathbf{z})$ with $z_i=\kappa-\kappa_i$ for $0\le i\le u$ in $\mathbf{z}$, while its maximal generating degree is $m\cdot t\kappa_\pi(\mathbf{z})=mt\cdot\max\{\kappa-\kappa_i\mid0\le i\le u\}=mt(\kappa-\kappa')$. Since $\pi^{m\kappa}\xi$ is a generator of (\ref{equ: (A) special intersection ideal}), and $\deg\pi=t$, it follows 
    \begin{align*}
        & md_\pi(\mathbf{z}) \le \deg(\pi^{m\kappa}\xi) \le mt(\kappa-\kappa') \\
        \Rightarrow\ & m(d_\pi(\mathbf{z})-t\kappa) \le d \le -mt\kappa'.
    \end{align*}

    The case $a_{2t}=n$ and $a_{2t-1}=n-1$ is similar.
\end{proof}
\fi
%%%%%%%%%%%%%%%%%%%%%%%%%%%%%%%%%%%%%%%%%%%%%%%%%%%%%%

\begin{theorem}\label{thm: (A) bounds for fpt}
    The $F$-pure threshold of $R(X;\pi)$ is bounded as follows:
    \[t\kappa'\le\fpt(\mathfrak{m})\le t\kappa-d_\pi(\mathbf{z}),\]
    where $d_\pi(\mathbf{z}) = \sum_{j=1}^{\kappa-\kappa'}f_\pi(j;\mathbf{z})$, and $f_\pi(j;\mathbf{z})$ is (\ref{equ: (A) function f(j), general integers}) with $z_i=\kappa-\kappa_i$ for $0\le i\le u$, and $z=\kappa-(2t-1)$ in $\mathbf{z}$.
\end{theorem}

\begin{proof}
    Let $e\ge1$ be an integer. By Theorem \ref{thm: fpt as limit} and Proposition \ref{prop: (A) degree bounds for power of anticanonical module}, the generating degrees of $\omega^{(1-p^e)}$ are bounded between $(p^e-1)(d_\pi(\mathbf{z})-t\kappa)$ and $-(p^e-1)t\kappa'$, hence 
    \[(p^e-1)t\kappa' \le\nu_e(\mathfrak{m})\le(p^e-1)(t\kappa-d_\pi(\mathbf{z})).\]
    Dividing the inequality through by $p^e$ and letting $e\to\infty$ gives the result.
\end{proof}

Like the generic case, the upper bound in Theorem \ref{thm: (A) bounds for fpt} is at most $-a(R(X;\pi))$ (see Corollary \ref{cor: (A) a-invariant pfaffian}). The proof of this is similar to Proposition \ref{prop: (G) upper fpt bound < a-inv.}.

\begin{corollary}\label{cor: (A) fpt bounds are equal}
    The bounds in Theorem \ref{thm: (A) bounds for fpt} are equal in the following cases. 
    \begin{enumerate}
        \item [(1)] If $a_{2t}<n$, or $a_{2t}=n$ and $a_{2t-1}<n-1$, then $(\kappa-\kappa')t=d_\pi(\mathbf{z})$ if and only if $\kappa'=\kappa_u$.
        \item [(2)] If $a_{2t}=n$ and $a_{2t-1}=n-1$, then $(\kappa-\kappa')t=d_\pi(\mathbf{z})$ if and only if $\kappa'=2t-1$.
    \end{enumerate}
\end{corollary}

\begin{proof}
Simplify notation by setting $d_\pi=d_\pi(\mathbf{z})$ and $f_\pi(j)=f_\pi(j;\mathbf{z})$. Since $f_\pi(j)\le t$ for all $1\le j\le\kappa-\kappa'$, one has $d_\pi\le(\kappa-\kappa')t$.
    \begin{enumerate}
        \item [(1)] Suppose $d_\pi=(\kappa-\kappa')t$. Then $f_\pi(j)=t$ for all $1\le j\le\kappa-\kappa'$. Since $e_s=2t$, and hence $\lceil e_s/2\rceil=t$ when $a_{2t}<n$, or $e_{s-1}=2t-1$, and hence $\lceil e_{s-1}/2\rceil=t$ when $a_{2t}=n$ and $a_{2t-1}<n-1$, we have $f_\pi(j)=t$ whenever $\kappa-\kappa_u\ge j$. It follows that $\kappa-\kappa_u\ge\kappa-\kappa' \Longrightarrow \kappa_u\le\kappa'$. But since $\kappa'\le\kappa_u$ by the definition of $\kappa'$, we conclude $\kappa'=\kappa_u$.

        Suppose $\kappa'=\kappa_u$. Then since $f_\pi(j)=t$ for $\kappa-\kappa_u\ge j$, where $\kappa-\kappa_u=\kappa-\kappa'$, it follows that $d_\pi=(\kappa-\kappa')t$.
        
        \item [(2)] Suppose $d_\pi=(\kappa-\kappa')t$. Then $f_\pi(j)=t$ for all $1\le j\le\kappa-\kappa'$. However, $f_\pi(j)=t$ when $z\ge j$, where $z=\kappa-(2t-1)$. Then one has $\kappa-(2t-1)=z\ge\kappa-\kappa' \Longrightarrow 2t-1\le\kappa'$. Since $\kappa'\le2t-1$ by definition, it follows $\kappa'=2t-1$. 
    
        Suppose $\kappa'=2t-1$. Then since $f_\pi(j)=t$ for $z\ge j$, where $z=\kappa-(2t-1)=\kappa-\kappa'$, it is immediate that $d_\pi=(\kappa-\kappa')t$. 
    \end{enumerate}
\end{proof}

Similar to the generic case, by Theorem \ref{thm: (A) bounds for fpt} and Corollary \ref{cor: (A) fpt bounds are equal}, $\fpt(\mathfrak{m})=t\kappa'$. The precise statement is as follows. 

\begin{corollary}
    Let $\pi\in\Pi(X)$ be such that $\kappa'_\pi=\kappa_u$ or $\kappa'_\pi=2t-1$, as stated in Corollary \ref{cor: (A) fpt bounds are equal}, and let $\mathfrak{m}$ be the maximal homogeneous ideal of $R(X;\pi)$. Then
    \[\fpt(\mathfrak{m}) = 
    \begin{cases}
        t\kappa_u & \text{if $a_{2t}<n$, or $a_{2t}=n$ and $a_{2t-1}<n-1$,} \\
        t(2t-1) & \text{if $a_{2t}=n$ and $a_{2t-1}=n-1$,}
    \end{cases}\]
    where $\kappa_u=n-a_{2t}+2t$ when $u=s$, and $\kappa_u=n-a_{2t-1}+2t-2$ when $u=s-1$.
\end{corollary}

\begin{example}
    Let $\pi=[a_1,\dots,a_{2t}]$ with block decomposition $\pi=[\beta_0,\dots,\beta_s]$. 
    \begin{enumerate}
        \item [(1)] If $a_{2t}<n$, or $a_{2t}=n$ and $a_{2t-1}<n-1$, suppose $|\chi_{i-1}|\ge|\beta_i|$ for $1\le i\le u$. Then $\kappa_0\ge\cdots\ge\kappa_u$, and hence 
        \[
            \fpt(\mathfrak{m}) = 
            \begin{cases}
            t(n-a_{2t}+2t) & \text{if $a_{2t}<n$,} \\
            t(n-a_{2t-1}+2t-2) & \text{if $a_{2t}=n$ and $a_{2t-1}<n-1$.}
            \end{cases}
        \]
        
        \item [(2)] If $a_{2t}=n$ and $a_{2t-1}=n-1$, suppose $|\chi_{i-1}|\ge|\beta_i|$ for $1\le i\le s-1$, and $|\chi_{s-1}|\ge|\beta_s|-1$. Since $2t-1=\sum_{i=0}^s|\beta_i|-1$, one has $\kappa_0\ge\cdots\ge\kappa_{s-1}\ge2t-1$, and hence 
        \[\fpt(\mathfrak{m})=t(2t-1).\]
    \end{enumerate}
\end{example}

%%%%%%%%%%%%%%%%%%%%%%%%%%%%%%%%%%%%%%%%%%%%%%%%%%%%%%%%%%%%%%%%%%%%%%%%
\subsection{Symmetric case}
Using the formula of the $a$-invariant of $R(X;\alpha)$ in Corollary \ref{cor: a-invariant, symmetric cogenerated}, we have an upper bound for the $F$-pure threshold of $R(X;\alpha)$ by \cite[Theorem 4.3]{MR3778235}: $\fpt(\mathfrak{m})\le-a(R(X;\alpha))$. In addition, when $R(X;\alpha)$ is Gorenstein, $\fpt(\mathfrak{m})=-a(R(X;\alpha))$ by \cite[Theorem 5.2]{MR3778235}. The conditions for the Gorenstein property of $R(X;\alpha)$ are stated in \cite[Corollary 2.3]{MR1287250}.

In the following discussion, we calculate the $F$-pure threshold of $R(X;\alpha)$ in a special case. 

\subsection*{The single block case}
We present a slight generalization of the formula for the $F$-pure threshold of the classical symmetric determinantal ring $R_t(X)=\Bbbk[X]/I_t(X)$ appearing in \cite{MR5035170}. 

Let $\alpha=\{a_1,\dots,a_t\}$ where $a_{i+1}=a_i+1$ for each $1\le i\le t$, i.e., $\alpha$ is a block of consecutive integers, so $r=1$ and $|\chi_1|=n-a_t$. Let $R=R(X;\alpha)$. By Corollary \ref{cor: a-invariant, symmetric cogenerated}, 
\begin{equation}\label{equ: (S) single block a-inv.}
    -a(R) = t\left(\left\lfloor\frac{n-a_t+2t}{2}\right\rfloor - \frac{(t-1)}{2}\right).
\end{equation}

If $a_t=n$, then (\ref{equ: (S) single block a-inv.}) becomes $-a(R)=\binom{t+1}{2}$. In addition, by \cite[Theorem 1.6]{MR1287250} the divisor class group of $R$ is trivial, hence $R$ is Gorenstein.  

Now, suppose $a_t<n$. Then (\ref{equ: (S) single block a-inv.}) becomes
\[-a(R) = 
    \begin{cases}
        \dfrac{t(n-a_t+t)}{2} & \text{if $n\not\equiv a_t\Mod{2}$,} \\
        \dfrac{t(n-a_t+t+1)}{2} & \text{if $n\equiv a_t\Mod{2}$.}
    \end{cases}\]
Since $\alpha$ is a single block, the only upper neighbor of $\alpha$ is $\zeta_1=\{a_1,\dots,a_{t-1},a_t+1\}$. By \cite[Theorem 1.6]{MR1287250} the divisor class group of $R$ is $\Z/2\Z$, which is generated by the class of the minimal prime $P=I(X;\zeta_1)/I(X;\alpha)$ of $(f)$, hence $R$ is $\Q$-Gorenstein. By Remark \ref{rem: (S) cogen ideal alt. def.}, $I(X;\zeta_1)$ is generated by all the $i$-minors of the first $(a_i-1)$ rows of $X$ for $i\in\{1,\dots,t+1\}\setminus\{t\}$, and all the $t$-minors of the first $(a_t+1)-1=a_t$ rows of $X$. It follows that $P$ is generated by all the $t$-minors of the first $a_t$-rows of $X$. By \cite[Corollary 2.3]{MR1287250}, $R$ is Gorenstein when $|\chi_1|+1\equiv0 \Mod{2}$, or equivalently $n\not\equiv a_t\Mod{2}$. Otherwise, the canonical module of $R$ is isomorphic to $P$, which is generated in degree $t$. One deduces the graded canonical module of $R$ is 
\[\omega = 
\begin{cases}
        R\left(\dfrac{t(n-a_t+t)}{2}\right) & \text{if $n\not\equiv a_t\Mod{2}$,}\\
        P\left(\dfrac{-t(n-a_t+t-1)}{2}\right) & \text{if $n\equiv a_t\Mod{2}$.}
\end{cases}\]
By the same proof of \cite[Proposition.(1)]{MR435063} it follows that the principal ideal $(f)$ of $R$ is $P$-primary, i.e., $\sqrt{(f)}=P$. Moreover, by \cite[Lemma 1.5]{MR1287250}, the localization $R_P$ is a discrete valuation ring with valuation $v_P$ where $v_P(f)=2$. It follows from the same proof as \cite[Proposition 2.5]{MR5035170} that $P^{(2)}=(f)$. By an application of \cite[Proposition 4.5]{MR3719471}, one obtains the $F$-pure threshold of $R(X;\alpha)$, stated as follows. 

\begin{proposition}\label{prop: (S) fpt single block}
    Let $\alpha=\{a_1,\dots,a_t\}\in H_n$ be a consecutive block of integers. Suppose that the underlying field $\Bbbk$ of $R(X;\alpha)$ is $F$-finite of characteristic $p>0$, and let $\mathfrak{m}$ be the homogeneous maximal ideal. The $F$-pure threshold of $R(X;\alpha)$ is
    \[\fpt(\mathfrak{m}) =
    \begin{cases}
        \dbinom{t+1}{2} & \text{if $a_t=n$,} \\[15pt]
        \dfrac{t(n-a_t+t)}{2} & \text{if $a_t<n$.}
    \end{cases}\]
\end{proposition}

\subsection*{Open questions}
We discuss the obstructions preventing us from applying the techniques used for the generic and antisymmetric cases to obtain bounds for the $F$-pure threshold of the symmetric case $R(X;\alpha)$ for general $\alpha\in H_n$. 

Let $\alpha=\{a_1,\dots,a_t\}\in H_n$ be a set of row indices of a doset minor, $P_1,\dots,P_r$ be the minimal primes of the principal ideal $(f)$ in $R(X;\alpha)$, and suppose $\lambda_1,\dots,\lambda_r$ are integers that satisfy the relations stated in \cite[Theorem 2.2]{MR1287250}. It follows from this theorem that the canonical module $\omega$ of $R(X;\alpha)$ is isomorphic to $I_\alpha:=P_1^{(\lambda_1)}\cap\cdots\cap P_r^{(\lambda_r)}$ without grading. 

We mentioned that the symbolic powers of the minimal primes $P_1,\dots,P_r$ of the principal ideal $(f)$ in $R(X;\alpha)$ do not necessarily equal their ordinary powers, and moreover, since $R(X;\alpha)$ is a DASL, one cannot immediately apply Proposition \ref{prop: intersection of poset ideals - generators} to $I_\alpha$. This causes difficulty in determining the minimal generating degree of $I_\alpha$, and hence the graded canonical module of $R(X;\alpha)$, which is essential to apply Theorem \ref{thm: fpt as limit}. We propose the following questions regarding this. 

\begin{question}
    Can one make a choice of the integers $\lambda_1,\dots,\lambda_r$ such that they satisfy the conditions in \cite[Theorem 2.2]{MR1287250}, and that the minimal generating degree of $I_\alpha$ equals the $a$-invariant of $R(X;\alpha)$ in Corollary \ref{cor: a-invariant, symmetric cogenerated}? 
\end{question}

\begin{question}
    Can one use the underlying combinatorial structure of $R(X;\alpha)$ as a DASL to obtain bounds for its $F$-pure threshold $\fpt(\mathfrak{m})$?
\end{question}

\begin{question}
    Let $R(X;\sigma)$ represent one of the three cogenerated determinantal rings discussed in this paper. Can one derive an explicit formula of $\fpt(\mathfrak{m})$ for $R(X;\sigma)$?
\end{question}

$\,$

$\,$

\bibliographystyle{alpha}
\bibliography{bibliography.bib}

@book {MR986492,
    AUTHOR = {Bruns, Winfried and Vetter, Udo},
     TITLE = {Determinantal rings},
    SERIES = {Monograf\'{\i}as de Matem\'{a}tica [Mathematical Monographs]},
    VOLUME = {45},
 PUBLISHER = {Instituto de Matem\'{a}tica Pura e Aplicada (IMPA), Rio de
              Janeiro},
      YEAR = {1988},
     PAGES = {viii+236},
   MRCLASS = {14M12 (13-02)},
  MRNUMBER = {986492},
MRREVIEWER = {Tadeusz J\'{o}zefiak},
       DOI = {10.1007/BFb0080378},
       URL = {https://doi.org/10.1007/BFb0080378},
}

@book {MR2298637,
    AUTHOR = {Baetica, Cornel},
     TITLE = {Combinatorics of determinantal ideals},
 PUBLISHER = {Nova Science Publishers, Inc., Hauppauge, NY},
      YEAR = {2006},
     PAGES = {x+141},
      ISBN = {1-59454-918-4},
   MRCLASS = {13C40 (13C20 13P10)},
  MRNUMBER = {2298637},
}

@book {MR680936,
    AUTHOR = {De Concini, Corrado and Eisenbud, David and Procesi, Claudio},
     TITLE = {Hodge algebras},
    SERIES = {Ast\'{e}risque},
    VOLUME = {91},
 PUBLISHER = {Soci\'{e}t\'{e} Math\'{e}matique de France, Paris},
      YEAR = {1982},
     PAGES = {87},
   MRCLASS = {13B99 (13-04 13D10 14M15)},
  MRNUMBER = {680936},
MRREVIEWER = {Melvin Hochster},
}

@article {MR494707,
    AUTHOR = {Goto, Shiro and Watanabe, Keiichi},
     TITLE = {On graded rings. {I}},
   JOURNAL = {J. Math. Soc. Japan},
  FJOURNAL = {Journal of the Mathematical Society of Japan},
    VOLUME = {30},
      YEAR = {1978},
    NUMBER = {2},
     PAGES = {179--213},
      ISSN = {0025-5645,1881-1167},
   MRCLASS = {13H10 (13D03 14B15)},
  MRNUMBER = {494707},
MRREVIEWER = {Gerald\ S.\ Garfinkel},
       DOI = {10.2969/jmsj/03020179},
       URL = {https://doi.org/10.2969/jmsj/03020179},
}

@article {MR1879498,
    AUTHOR = {B\u ae\c tic\u a, C.},
     TITLE = {Graded algebras with respect to ideals generated by maximal
              {P}faffians},
   JOURNAL = {Bull. Math. Soc. Sci. Math. Roumanie (N.S.)},
  FJOURNAL = {Bulletin Math\'ematique de la Soci\'et\'e{} des Sciences
              Math\'ematiques de Roumanie. Nouvelle S\'erie},
    VOLUME = {41(89)},
      YEAR = {1998},
    NUMBER = {2},
     PAGES = {89--99},
      ISSN = {1220-3874,2065-0264},
   MRCLASS = {13A30 (13C20 13C40)},
  MRNUMBER = {1879498},
MRREVIEWER = {Huy\ T\`ai\ H\`a},
}

@article {Baetica,
    AUTHOR = {B\u ae\c tic\u a, C.},
     TITLE = {Divisor class group and canonical class of determinantal rings defined by pfaffians},
   JOURNAL = {Bull. Math. Soc. Sci. Math. Roumanie},
    VOLUME = {39},
      YEAR = {1996},
     PAGES = {55--68},
}

@article {MR2097584,
    AUTHOR = {Takagi, Shunsuke and Watanabe, Kei-ichi},
     TITLE = {On {$F$}-pure thresholds},
   JOURNAL = {J. Algebra},
  FJOURNAL = {Journal of Algebra},
    VOLUME = {282},
      YEAR = {2004},
    NUMBER = {1},
     PAGES = {278--297},
      ISSN = {0021-8693},
   MRCLASS = {13A35},
  MRNUMBER = {2097584},
MRREVIEWER = {Oleg N. Popov},
       DOI = {10.1016/j.jalgebra.2004.07.011},
       URL = {https://doi.org/10.1016/j.jalgebra.2004.07.011},
}

@article {MR3778235,
    AUTHOR = {De Stefani, Alessandro and N\'u\~nez-Betancourt, Luis},
     TITLE = {{$F$}-thresholds of graded rings},
   JOURNAL = {Nagoya Math. J.},
  FJOURNAL = {Nagoya Mathematical Journal},
    VOLUME = {229},
      YEAR = {2018},
     PAGES = {141--168},
      ISSN = {0027-7630,2152-6842},
   MRCLASS = {13A35 (13H10 14B05)},
  MRNUMBER = {3778235},
MRREVIEWER = {Thomas\ Polstra},
       DOI = {10.1017/nmj.2016.65},
       URL = {https://doi.org/10.1017/nmj.2016.65},
}

@article {MR3719471,
    AUTHOR = {Singh, Anurag K. and Takagi, Shunsuke and Varbaro, Matteo},
     TITLE = {A {G}orenstein criterion for strongly {$F$}-regular and log
              terminal singularities},
   JOURNAL = {Int. Math. Res. Not. IMRN},
  FJOURNAL = {International Mathematics Research Notices. IMRN},
      YEAR = {2017},
    NUMBER = {21},
     PAGES = {6484--6522},
      ISSN = {1073-7928},
   MRCLASS = {13A35},
  MRNUMBER = {3719471},
MRREVIEWER = {Linquan Ma},
       DOI = {10.1093/imrn/rnw195},
       URL = {https://doi.org/10.1093/imrn/rnw195},
}

@article {MR1188581,
    AUTHOR = {Bruns, Winfried and Herzog, J\"{u}rgen},
     TITLE = {On the computation of {$a$}-invariants},
   JOURNAL = {Manuscripta Math.},
  FJOURNAL = {Manuscripta Mathematica},
    VOLUME = {77},
      YEAR = {1992},
    NUMBER = {2-3},
     PAGES = {201--213},
      ISSN = {0025-2611},
   MRCLASS = {13H10 (13F50)},
  MRNUMBER = {1188581},
MRREVIEWER = {Gert Naud\'{e}},
       DOI = {10.1007/BF02567054},
       URL = {https://doi.org/10.1007/BF02567054},
}

@article {MR1287250,
    AUTHOR = {Conca, Aldo},
     TITLE = {Divisor class group and canonical class of determinantal rings defined by ideals of minors of a symmetric matrix},
   JOURNAL = {Arch. Math. (Basel)},
  FJOURNAL = {Archiv der Mathematik},
    VOLUME = {63},
      YEAR = {1994},
    NUMBER = {3},
     PAGES = {216--224},
      ISSN = {0003-889X,1420-8938},
   MRCLASS = {13C40 (13C20 13H10)},
  MRNUMBER = {1287250},
MRREVIEWER = {David\ F.\ Anderson},
       DOI = {10.1007/BF01189823},
       URL = {https://doi.org/10.1007/BF01189823},
}

@article {MR1352542,
    AUTHOR = {De Negri, Emanuela},
     TITLE = {Divisor class group and canonical class of rings defined by ideals of {P}faffians},
   JOURNAL = {Comm. Algebra},
  FJOURNAL = {Communications in Algebra},
    VOLUME = {23},
      YEAR = {1995},
    NUMBER = {12},
     PAGES = {4415--4426},
      ISSN = {0092-7872,1532-4125},
   MRCLASS = {13C40 (13C20 13H10)},
  MRNUMBER = {1352542},
MRREVIEWER = {David\ F.\ Anderson},
       DOI = {10.1080/00927879508825473},
       URL = {https://doi.org/10.1080/00927879508825473},
}

@article {MR1902527,
    AUTHOR = {De Negri, Emanuela},
     TITLE = {Some results on {H}ilbert series and {$a$}-invariant of {P}faffian ideals},
   JOURNAL = {Math. J. Toyama Univ.},
  FJOURNAL = {Mathematics Journal of Toyama University},
    VOLUME = {24},
      YEAR = {2001},
     PAGES = {93--106},
      ISSN = {0916-6009},
   MRCLASS = {13C40 (13D40 13F50)},
  MRNUMBER = {1902527},
MRREVIEWER = {Paulo\ F.\ Machado},
}

@article {MR1369695,
    AUTHOR = {Conca, Aldo},
     TITLE = {The {$A$}-invariant of determinantal rings},
   JOURNAL = {Math. J. Toyama Univ.},
  FJOURNAL = {Mathematics Journal of Toyama University},
    VOLUME = {18},
      YEAR = {1995},
     PAGES = {47--63},
      ISSN = {0916-6009},
   MRCLASS = {13C14 (13C40)},
  MRNUMBER = {1369695},
MRREVIEWER = {Tom\'{a}s S\'{a}nchez-Giralda},
}

@article {MR435063,
    AUTHOR = {Goto, Shiro},
     TITLE = {The divisor class group of a certain {K}rull domain},
   JOURNAL = {J. Math. Kyoto Univ.},
  FJOURNAL = {Journal of Mathematics of Kyoto University},
    VOLUME = {17},
      YEAR = {1977},
    NUMBER = {1},
     PAGES = {47--50},
      ISSN = {0023-608X},
   MRCLASS = {13G05},
  MRNUMBER = {435063},
MRREVIEWER = {David\ W.\ Sharpe},
       DOI = {10.1215/kjm/1250522811},
       URL = {https://doi.org/10.1215/kjm/1250522811},
}

@article {MR1255876,
    AUTHOR = {Barile, Margherita},
     TITLE = {The {C}ohen-{M}acaulayness and the {$a$}-invariant of an algebra with straightening laws on a doset},
   JOURNAL = {Comm. Algebra},
  FJOURNAL = {Communications in Algebra},
    VOLUME = {22},
      YEAR = {1994},
    NUMBER = {2},
     PAGES = {413--430},
      ISSN = {0092-7872,1532-4125},
   MRCLASS = {13C40 (13H10 14M12)},
  MRNUMBER = {1255876},
MRREVIEWER = {J\"urgen\ Herzog},
       DOI = {10.1080/00927879408824858},
       URL = {https://doi.org/10.1080/00927879408824858},
}

@article {MR2238920,
    AUTHOR = {Ghorpade, Sudhir R. and Raghavan, K. N.},
     TITLE = {Hilbert functions of points on {S}chubert varieties in the
              symplectic {G}rassmannian},
   JOURNAL = {Trans. Amer. Math. Soc.},
  FJOURNAL = {Transactions of the American Mathematical Society},
    VOLUME = {358},
      YEAR = {2006},
    NUMBER = {12},
     PAGES = {5401--5423},
      ISSN = {0002-9947,1088-6850},
   MRCLASS = {14M15 (13D40)},
  MRNUMBER = {2238920},
MRREVIEWER = {\c Serban\ B\u arc\u anescu},
       DOI = {10.1090/S0002-9947-06-04037-2},
       URL = {https://doi.org/10.1090/S0002-9947-06-04037-2},
}

@article {MR2610290,
    AUTHOR = {Raghavan, K. N. and Upadhyay, Shyamashree},
     TITLE = {Hilbert functions of points on {S}chubert varieties in orthogonal {G}rassmannians},
   JOURNAL = {J. Algebraic Combin.},
  FJOURNAL = {Journal of Algebraic Combinatorics. An International Journal},
    VOLUME = {31},
      YEAR = {2010},
    NUMBER = {3},
     PAGES = {355--409},
      ISSN = {0925-9899,1572-9192},
   MRCLASS = {14M15 (05E15 13D40 14N15)},
  MRNUMBER = {2610290},
MRREVIEWER = {Christian\ Krattenthaler},
       DOI = {10.1007/s10801-009-0188-x},
       URL = {https://doi.org/10.1007/s10801-009-0188-x},
}

@article {MR2188129,
    AUTHOR = {Lauritzen, Niels and Raben-Pedersen, Ulf and Thomsen, Jesper
              Funch},
     TITLE = {Global {$F$}-regularity of {S}chubert varieties with
              applications to {$\mathcal{D}$}-modules},
   JOURNAL = {J. Amer. Math. Soc.},
  FJOURNAL = {Journal of the American Mathematical Society},
    VOLUME = {19},
      YEAR = {2006},
    NUMBER = {2},
     PAGES = {345--355},
      ISSN = {0894-0347},
   MRCLASS = {14B15 (13A35 14F10 14M15 32C38)},
  MRNUMBER = {2188129},
MRREVIEWER = {Manuel Blickle},
       DOI = {10.1090/S0894-0347-05-00509-6},
       URL = {https://doi.org/10.1090/S0894-0347-05-00509-6},
}

@article {MR4967075,
    AUTHOR = {Fong, Justin and Miyazaki, Mitsuhiro},
     TITLE = {The {$F$}-pure threshold of a {S}chubert cycle},
   JOURNAL = {J. Pure Appl. Algebra},
  FJOURNAL = {Journal of Pure and Applied Algebra},
    VOLUME = {229},
      YEAR = {2025},
    NUMBER = {11},
     PAGES = {Paper No. 108104},
      ISSN = {0022-4049,1873-1376},
   MRCLASS = {13A35},
  MRNUMBER = {4967075},
       DOI = {10.1016/j.jpaa.2025.108104},
       URL = {https://doi.org/10.1016/j.jpaa.2025.108104},
}

@article {MR5035170,
    AUTHOR = {Fong, Justin},
     TITLE = {{$F$}-pure threshold for the symmetric determinantal ring},
   JOURNAL = {Comm. Algebra},
  FJOURNAL = {Communications in Algebra},
    VOLUME = {54},
      YEAR = {2026},
    NUMBER = {5},
     PAGES = {2280--2284},
      ISSN = {0092-7872,1532-4125},
   MRCLASS = {99-06},
  MRNUMBER = {5035170},
       DOI = {10.1080/00927872.2025.2578687},
       URL = {https://doi.org/10.1080/00927872.2025.2578687},
}

@Misc{M2,
    author = {Grayson, Daniel R. and Stillman, Michael E.},
    title = {Macaulay2, a software system for research in algebraic geometry},
    howpublished = {Available at \url{http://www2.macaulay2.com}}
    }

\end{document}